\documentclass[reqno]{amsart}
\usepackage[utf8]{inputenc}
\usepackage{amssymb}
\usepackage{amsfonts}
\usepackage{amssymb}
\usepackage{amsmath}
\usepackage{amsthm}
\usepackage{enumitem}
\setlist[enumerate]{wide=0pt}
\setlist[enumerate,1]{label=\textup{(\arabic*)},ref=\arabic*}
\usepackage{tabularx}
\usepackage{centernot}
\usepackage{mathtools}
\usepackage{stmaryrd}
\usepackage{amsthm,amssymb}
\usepackage{etoolbox,color}
\usepackage{tikz}
\usepackage{amssymb}
\usetikzlibrary{matrix}
\usepackage{tikz-cd}
\usepackage{tikz}
\usepackage{marginnote}
\definecolor{mygray}{gray}{0.85}
\usepackage[linecolor=black, backgroundcolor=mygray,colorinlistoftodos,prependcaption,textsize=small]{todonotes}
\usepackage{xargs}  
\usepackage[colorlinks,citecolor=blue,urlcolor=blue, linkcolor=blue]{hyperref}
\usepackage[all]{hypcap}
\usepackage{tikz}
\usetikzlibrary{arrows.meta, positioning}

\renewcommand{\leq}{\leqslant}
\renewcommand{\geq}{\geqslant}

\renewcommand{\ker}{\mathrm{ker \, }}
\renewcommand{\geq}{\geqslant}

\usepackage[backgroundcolor=mygray,colorinlistoftodos,prependcaption,textsize=small]{todonotes}
\usepackage{xcolor}

\renewcommand{\leq}{\leqslant}

\newlength{\captiongap}
\makeatletter
\newcommand{\inlinecaption}[1]{\setlength{\captionindent}{0pt}\def\@captype{figure}\caption{#1}}
\makeatother

\makeatletter
\def\subsection{\@startsection{subsection}{2}%
  \z@{.5\linespacing\@plus.7\linespacing}{.3\linespacing}%
  {\bfseries\centering}}
\makeatother

\makeatletter
\def\subsubsection{\@startsection{subsubsection}{3}%
  \z@{.5\linespacing\@plus.7\linespacing}{.3\linespacing}%
  {\centering}}
\makeatother

\makeatletter
\def\myfnt{\ifx\protect\@typeset@protect\expandafter\footnote\else\expandafter\@gobble\fi}
\makeatother

\newtheorem{theorem}{Theorem}[section]

\newtheorem{lemma}[theorem]{Lemma}
\newtheorem{proposition}[theorem]{Proposition}
\newtheorem{example}[theorem]{Example}

\theoremstyle{plain}
\newtheorem{thm}[theorem]{Theorem}
\newtheorem{prop}[theorem]{Proposition}

\newtheorem{cor}[theorem]{Corollary}

\theoremstyle{definition}

\newtheorem{fact}[theorem]{Fact}
\newtheorem{definition}[theorem]{Definition}
\newtheorem{remark}[theorem]{Remark}

\newtheorem{notation}[theorem]{Notation}

\theoremstyle{plain}
\newtheorem{claim}[theorem]{Claim}

\newcommand{\restatedname}{}
\theoremstyle{plain}
\newtheorem*{restatedthm}{\restatedname}
  {\end{restatedthm}}

\usepackage{mathrsfs,graphicx,dsfont}
\usepackage[all]{xy}
\usepackage{microtype}
\theoremstyle{plain}

\theoremstyle{definition}

\title[An embedding of graphs into topological groups]{An almost full embedding of graphs into topological groups via small cancellation}

\thanks{Research of G. Paolini was  supported by project PRIN 2022 ``Models, sets and classifications", prot. 2022TECZJA, and by INdAM Project 2024 (Consolidator grant) ``Groups, Crystals and Classifications''.}

\author{Anthony Genevois}
\address{Institut Montpellierain Alexander Grothendieck, Universit\'e de Montpellier, France}
\email{anthony.genevois@umontpellier.fr}
\author{Gianluca Paolini}
\address{Department of Mathematics, University of Torino, Italy}
\email{gianluca.paolini@unito.it}
\date{\today}
\makeatletter
\@ifundefined{subjclassname@2020}{
  \@namedef{subjclassname@2020}{\textup{2020} Mathematics Subject Classification}
}{}
\makeatother
\begin{document}
\begin{abstract}
Using small cancellation theory over free products of groups, we
construct a new functor from the category of graphs to the category
of groups. It is an almost full embedding: every nontrivial
homomorphism between groups in its image is induced by a unique map
of graphs followed by conjugation by a unique element of the target
group. Moreover, unlike the restriction to simple graphs of the
functor constructed by Prze\'zdziecki \cite{Prz2010}, it sends vertex-surjective
maps to surjective homomorphisms and preserves every existing
colimit. We give two kinds of applications. The first concerns
topological groups. Passing to inverse limits, we obtain an almost
full embedding of the category of limit-onto inverse systems of
graphs into the category of topological groups and continuous
homomorphisms, whose values are prodiscrete groups. Under this
embedding epimorphisms correspond to homomorphisms with dense image
and regular monomorphisms to closed topological embeddings.
The second concerns descriptive set theory. We prove that, on countably
infinite perfect groups, the epimorphism relation is an invariantly
universal quasi-order, and that the same holds for the relation of
admitting a nontrivial homomorphism, once restricted to a suitable
isomorphism-invariant Borel class of such groups.
\end{abstract}

\maketitle

\vspace{-2\baselineskip}
\setcounter{tocdepth}{1}
\tableofcontents

\clearpage

\section{Introduction}

An anti-classification theorem asserts that the objects of a given
class, considered together with a given kind of morphism between
them, are as complicated as they could possibly be, so that no
reasonable system of invariants can describe them. Two frameworks
make such assertions precise. In category theory, one looks for a
functor from a ``complicated category'' into the category at hand which
is full and faithful, or as close to full as the target allows. The
canonical example of a ``complicated category'' is the category of
graphs (see e.g.\ the introduction of \cite{Prz2010} and the
references given there), so such a functor shows that the morphisms
of the target category obey no general structural constraint: every
phenomenon which occurs among graphs and their maps occurs in the
target as well. In descriptive set theory, one looks for a Borel
reduction: a relation defined by morphisms on a standard Borel space
of structures, such as isomorphism, embeddability or the existence
of a surjective homomorphism, is as complex as possible when every
analytic equivalence relation, or every analytic quasi-order, Borel
reduces to it. The two frameworks are often related, since a
sufficiently explicit functor which controls a given kind of morphism
usually induces a Borel reduction between the corresponding
relations. In this paper we pursue both lines of inquiry for groups,
discrete and topological. The common thread is that a useful
embedding of graphs into groups has to control not only which
homomorphisms exist, but also which of them are surjective and which
are injective. It is this control which survives the passage to
inverse limits, and which allows us to reach topological groups, as we will explain shortly.

\smallskip

For groups, fullness is too much to ask. Between any two groups
there is the trivial homomorphism, and every homomorphism can be
composed with an inner automorphism of its target (inner
automorphisms disappear if one restricts to abelian groups, but at a
price which we discuss after Theorem~\ref{intro:almost}).
Prze\'zdziecki \cite{Prz2010} proved that these are the only
obstructions: he constructed a faithful functor from graphs to groups
which is \emph{almost full}, that is, full up to trivial
homomorphisms and conjugation. His construction uses graphs of groups
and Bass--Serre theory, and its defining source is the category of
directed multigraphs, in which vertices and edges form separate sets,
and loops and parallel edges are allowed. We write $P_{\rm m}$ for
this functor, and $P=P_{\rm m}I$ for its restriction along the
inclusion $I$ of simple undirected graphs, which represents each edge
by its two oriented arcs. On simple graphs, the functor $P$ has two limitations.
First, $P(f)$ is surjective precisely when $f$ is onto both vertices
and edges, whereas in the category of graphs with graph homomorphisms as arrows the
epimorphisms are exactly the maps which are onto vertices; thus $P$
does not preserve epimorphisms. Second, although $P_{\rm m}$
preserves connected colimits of multigraphs, the inclusion $I$ need
not preserve colimits, and $P$ can fail to preserve pushouts of
simple graphs. These are features of restricting to simple graphs;
the connected-colimit theorem of
\cite[Remark~4.4]{Prz2010} concerns multigraphs.

\smallskip

On the other hand, in this paper, using small cancellation over free
products of groups, we construct an almost full functor which is
defined directly on simple graphs and which removes both limitations.
Throughout the paper, $\mathsf{Graphs}$ denotes the category of
connected simple undirected graphs with at least two vertices and
adjacency-preserving maps, and $\mathsf{Groups}$ denotes the category
of groups and group homomorphisms. Simple means that the adjacency
relation is symmetric and irreflexive, with no multiple edges; we
write $uRv$ when the vertices $u$ and $v$ are adjacent. A map of
graphs $f$ is \emph{vertex-surjective} if it is surjective on
vertices, with no condition on edges, and it is an \emph{induced
embedding} if it is injective and $uRv$ holds if and only if
$f(u)Rf(v)$ does, so that $f$ preserves both adjacency and
nonadjacency. A functor from graphs to groups \emph{preserves
infinite cardinalities} if it sends every infinite graph to a group
of the same cardinality. Finally, we write
$\operatorname{ad}_g(h)=ghg^{-1}$. Our first theorem is the following \mbox{strengthening of Prze\'zdziecki's functor~\cite{Prz2010}.}

\begin{thm}\label{intro:almost}
There is a faithful functor
$F:\mathsf{Graphs}\to\mathsf{Groups}$ preserving infinite cardinalities, such that, for all graphs
$\Gamma,\Delta$, there is a canonical bijection
\[
 \{0\}\sqcup
 \bigl(F(\Delta)\times\operatorname{Hom}_{\mathsf{Graphs}}(\Gamma,\Delta)\bigr)
 \longrightarrow
 \operatorname{Hom}_{\mathsf{Groups}}(F(\Gamma),F(\Delta)).
\]
It sends $0$ to the trivial homomorphism and sends $(g,f)$ to
$\operatorname{ad}_g\circ F(f)$.
The latter homomorphism is surjective if and only if $f$ is
vertex-surjective, and injective if and only if $f$ is an induced
embedding. Moreover, $F(\Gamma)\cong F(\Delta)$ if and only if
$\Gamma\cong\Delta$.
\end{thm}

Thus every nontrivial homomorphism between groups in the image of
$F$ is, in a unique way, a homomorphism induced by a map of graphs
followed by an inner automorphism; this is what \emph{almost full}
means, and the formal definition, which follows \cite{Prz2010}, is
recalled in Section~\ref{sec:prelim}. The group $F(\Gamma)$ is a quotient
of the free product of copies of a fixed finite alternating group,
one for each vertex of $\Gamma$, by four relators for each edge of
$\Gamma$, chosen so that the presentation satisfies a small
cancellation condition over the free product. Small cancellation
theory then allows us to recover the vertex groups, and the
adjacency relation between them, from the abstract group
$F(\Gamma)$. Our control on the homomorphisms defined on the groups
$F(\Gamma)$ is not limited to the homomorphisms between these groups:
we obtain a description of \emph{all} the homomorphisms from a group
$F(\Gamma)$ to an arbitrary group $B$
(Theorem~\ref{colim:hom-description}). Apart from the trivial one,
they correspond bijectively to the maps of graphs from $\Gamma$ to a
graph attached to $B$, whose vertices are the embeddings into $B$ of
the alternating group of which the vertex groups are copies. From this
description we derive the fact that $F$ preserves colimits
(Theorem~\ref{colim:all-colimits}), for details on all of this see Section~\ref{sec_4}.

\smallskip
 It is important to stress that inner automorphisms are
unavoidable as long as the target groups are nonabelian. They
disappear for abelian targets, but at a price.
Prze\'zdziecki's embedding $P_{\rm ab}$ of graphs into abelian groups
\cite{Prz2014} satisfies
$\operatorname{Hom}(P_{\rm ab}\Gamma,P_{\rm ab}\Delta)\cong
\mathbb Z[\operatorname{Hom}(\Gamma,\Delta)]$,
the free abelian group on the set of maps of graphs, so that
conjugations are replaced by integral linear combinations; and all
the groups $P_{\rm ab}\Gamma$ have cardinality at least the continuum,
even when the graph $\Gamma$ is finite. This loss of cardinalities is not an
accident of the construction: by G\"obel and Prze\'zdziecki
\cite[Section~3.1, Corollary~3.19]{GobelPrz2014}, no embedding of
this linearized kind into torsion-free abelian groups can send all
countable graphs to countable groups. These results indicate an obstruction to combining abelian targets
with preservation of infinite cardinalities, but do not establish a
general impossibility theorem for weaker notions of representation
by abelian groups. To the best of our knowledge, this broader problem
remains open. Here we use nonabelian targets, since our applications require preservation of infinite cardinalities.

\smallskip

The last assertions of Theorem~\ref{intro:almost} have a categorical
meaning, which will accompany us throughout the paper. Recall that
an arrow $e:X\to Y$ of a category is an \emph{epimorphism} if $ae=be$
implies $a=b$ for all arrows $a,b:Y\to Z$, and that an arrow
$m:X\to Y$ is a \emph{monomorphism} if $ma=mb$ implies $a=b$ for all
arrows $a,b:Z\to X$. A monomorphism $m$ is \emph{regular} if it is an
equalizer of some pair of arrows $a,b:Y\to Z$: this means that
$am=bm$, and that every arrow $h$ with $ah=bh$ factors uniquely
through $m$. In $\mathsf{Groups}$ the epimorphisms are the surjective
homomorphisms, the monomorphisms are the injective homomorphisms, and
every monomorphism is regular. In $\mathsf{Graphs}$ the epimorphisms
are the vertex-surjective maps and the regular monomorphisms are the
induced embeddings, but not every monomorphism is regular; see
Lemma~\ref{prop:graph-morphism-classes}. Hence
Theorem~\ref{intro:almost} says that $F$ preserves and reflects
epimorphisms, and that it sends exactly the regular monomorphisms to
monomorphisms. Moreover, every map of graphs $f:\Gamma\to\Delta$
factors as
\[
\Gamma\xrightarrow{\ e\ }\Delta[f(V\Gamma)]
             \xhookrightarrow{\ m\ }\Delta,\qquad f=me,
\]
where the middle graph is the image of $f$ with the adjacency
inherited from $\Delta$, so that it contains every edge of $\Delta$
between image vertices; here $e$ is an epimorphism and $m$ is a
regular monomorphism. We call this the \emph{induced image
factorization} of $f$; it is the analogue for graphs of the
usual factorization of a group homomorphism.

\smallskip

Our second theorem extends $F$ to inverse systems. Pro-categories
were introduced by Grothendieck \cite{Grothendieck1960} in algebraic
geometry, and they were used by Artin and Mazur in \'etale homotopy
theory \cite{ArtinMazur1969}. Marde\v{s}i\'c and Segal made inverse
systems the foundation of shape theory, and their book
\cite{MardesicSegal1982} is our reference. For a category
$\mathsf C$, let $\mathsf{Pro}\text{-}\mathsf C$ denote its ordinary
pro-category, in the sense of
\cite[Chapter~I, \S1.1]{MardesicSegal1982}; the precise definitions
are recalled in Subsection~\ref{subsec:pro-prelim}. Its objects are
the \emph{inverse systems} $\boldsymbol X=(X_i,p_{ii'},I)$ in
$\mathsf C$, indexed by an arbitrary directed set $I$, with
\emph{bonding maps} $p_{ii'}:X_{i'}\to X_i$ for $i\leq i'$; an
inverse system indexed by $\mathbb N$ is called a \emph{tower}. Its
morphisms, the \emph{pro-morphisms}, are represented by families of
arrows of $\mathsf C$ from terms of the source to the terms of the
target, the \emph{coordinate maps}, which commute with the bonding
maps after passing to sufficiently large indices of the source; two
such families represent the same pro-morphism if their coordinate
maps agree after such a passage. Two inverse systems are
\emph{pro-isomorphic} if they are isomorphic in
$\mathsf{Pro}\text{-}\mathsf C$. Every functor
$T:\mathsf C\to\mathsf D$ induces a functor
$T_{\rm pro}:\mathsf{Pro}\text{-}\mathsf C\to
\mathsf{Pro}\text{-}\mathsf D$, by applying $T$ to all terms, bonding
maps and coordinate maps.

\smallskip

For an inverse system $\boldsymbol X$ of graphs or of groups, a
\emph{thread} is a family $(x_i)_{i\in I}$, where $x_i$ is an element
of $X_i$ (a vertex, in the case of graphs), such that
$p_{ii'}(x_{i'})=x_i$ whenever $i\leq i'$; the threads form the
inverse limit $\varprojlim_iX_i$ of the underlying sets. We say that
$\boldsymbol X$ is \emph{onto} if all its bonding maps are onto, and
that it is \emph{limit-onto} if every element of every term is an
entry of some thread; for graphs, onto always refers to vertices.
Every limit-onto system is onto, and the converse holds for towers
(Lemma~\ref{lem:onto-limit-onto}) but not in general
(Remark~\ref{top:uncountable-index-obstruction}). We write
$\mathsf{Pro}^{\circ}\text{-}\mathsf C$ for the full subcategory of
$\mathsf{Pro}\text{-}\mathsf C$ whose objects are the limit-onto
inverse systems, and $\mathsf{Tow}^{\circ}\text{-}\mathsf C$ for the
full subcategory whose objects are the onto towers; we stress that
all pro-morphisms between such systems are admitted: their coordinate
maps are not required to be onto. Finally, for an inverse system of
groups, the threads form a group under coordinatewise multiplication,
and each thread $\boldsymbol g=(g_i)_{i\in I}$ defines an
automorphism $c_{\boldsymbol g}$ of the inverse system, whose
coordinate maps are the conjugations by the elements $g_i$. These
automorphisms play in $\mathsf{Pro}\text{-}\mathsf{Groups}$ the role
of the inner automorphisms.

\begin{thm}\label{intro:pro}
The functor $F$ induces an almost full faithful embedding
\[
 F_{\rm pro}:\mathsf{Pro}\text{-}\mathsf{Graphs}
       \longrightarrow\mathsf{Pro}\text{-}\mathsf{Groups}.
\]
For inverse graph systems $\boldsymbol\Gamma$ and
$\boldsymbol\Delta=(\Delta_j,q_{jj'},J)$, there is a canonical
bijection
\[
 \{0\}\sqcup\left(
   \varprojlim_{j\in J}F(\Delta_j)\times
   \operatorname{Hom}_{\mathsf{Pro}\text{-}\mathsf{Graphs}}
       (\boldsymbol\Gamma,\boldsymbol\Delta)\right)
 \longrightarrow
 \operatorname{Hom}_{\mathsf{Pro}\text{-}\mathsf{Groups}}
       (F_{\rm pro}\boldsymbol\Gamma,F_{\rm pro}\boldsymbol\Delta).
\]
It sends $0$ to the zero pro-morphism and $(\boldsymbol g,f)$ to
$c_{\boldsymbol g}\circ F_{\rm pro}(f)$. The functor is faithful,
an arrow $f$ is an isomorphism whenever $F_{\rm pro}(f)$ is, and
$F_{\rm pro}\boldsymbol\Gamma\cong F_{\rm pro}\boldsymbol\Delta$
if and only if $\boldsymbol\Gamma\cong\boldsymbol\Delta$.
After discarding zero morphisms between image objects and identifying
maps differing by some $c_{\boldsymbol g}$ in their common codomain,
it is fully faithful. An inverse system of graphs is onto if and
only if its image under $F_{\rm pro}$ is onto. The image of a
limit-onto system is limit-onto; the converse holds if the index set
has a countable cofinal subset.
Thus the functor $F_{\rm pro}$ restricts to
almost full faithful embeddings from the category 
$\mathsf{Pro}^{\circ}\text{-}\mathsf{Graphs}$ to
$\mathsf{Pro}^{\circ}\text{-}\mathsf{Groups}$ and from
$\mathsf{Tow}^{\circ}\text{-}\mathsf{Graphs}$ to
$\mathsf{Tow}^{\circ}\text{-}\mathsf{Groups}$.
\end{thm}

Inverse systems of groups are formal objects, and they become actual
groups by passing to inverse limits. Let
$\boldsymbol G=(G_i,p_{ii'},I)$ be an inverse system of groups. Give
each term $G_i$ the discrete topology, and give the group
$\varprojlim_iG_i$ of its threads the topology induced by the
product $\prod_iG_i$. Then $\varprojlim_iG_i$ is a Hausdorff
topological group, and a pro-morphism from $\boldsymbol G$ to
$\boldsymbol H=(H_j,q_{jj'},J)$ with coordinate maps
$f_j:G_{\phi(j)}\to H_j$ induces the continuous homomorphism
$(g_i)_{i\in I}\mapsto(f_j(g_{\phi(j)}))_{j\in J}$ between the
limits. In this way the topological inverse limit is a functor from
$\mathsf{Pro}\text{-}\mathsf{Groups}$ to topological groups; see
\cite[Chapter~I, \S5.1]{MardesicSegal1982}. Composing it with
$F_{\rm pro}$, we transfer Theorem~\ref{intro:pro} from formal
inverse systems to genuine topological groups: for limit-onto
systems, we obtain an almost full embedding of inverse systems of
graphs into a category of topological groups whose morphisms are
\emph{all} the continuous homomorphisms
(Theorem~\ref{intro:topological}). This is the step which turns our
categorical results into anti-classification results for topological
groups. It is also the step where the additional properties of $F$
become indispensable: as we explain after
Theorem~\ref{intro:topological}, the same passage to the limit,
applied to Prze\'zdziecki's functor, loses information.

\smallskip

The topological groups reached in this way form a classical class.
We denote by $\mathsf{TopGroups}$ the category whose objects are the
topological groups and whose morphisms are the continuous
homomorphisms. A topological group is \emph{prodiscrete} if it is
topologically isomorphic to the inverse limit of an inverse system
of discrete groups; the index set and the terms may have any
cardinality. We denote by $\mathsf{PDGroups}$ the full subcategory of
$\mathsf{TopGroups}$ whose objects are the prodiscrete groups; thus
its morphisms are all the continuous homomorphisms between
prodiscrete groups. Equivalently, the prodiscrete groups are the topological groups
which are topologically isomorphic to closed subgroups of products
of discrete groups (Proposition~\ref{top:prodiscrete-characterization}).
The category
$\mathsf{PDGroups}$ contains the discrete groups and the profinite
groups, which are its compact objects, and its Polish objects are
exactly the \emph{procountable groups}, that is, the inverse limits
of towers of countable discrete groups. We write
$\mathsf{PCGroups}$ for the full subcategory of $\mathsf{PDGroups}$
whose objects are the procountable groups. The central result of this
paper, Theorem~\ref{intro:topological} below, is an almost full
embedding into $\mathsf{TopGroups}$ all of whose values are
prodiscrete groups: it is in this sense that we embed graphs into
topological groups.

\smallskip

The difficulty in passing from inverse systems of groups to
topological groups is that the inverse limit functor may forget
information. For instance, the tower
$\mathbb Z\xleftarrow{\times2}\mathbb Z\xleftarrow{\times2}\cdots$,
all of whose bonding maps are multiplication by $2$, has trivial
inverse limit, although it is not pro-isomorphic to the trivial
tower; see
\cite[Chapter~II, \S2.3, Example~2]{MardesicSegal1982}. To exclude
this phenomenon, the terms of an inverse system must be visible from
its limit, and this is what the limit-onto condition ensures. The
next proposition makes this precise. It is not surprising, and it is
in the spirit of \cite{MardesicSegal1982}; it strengthens a result of the second author with Gao, He and Nies
\cite[Lemma~3.7]{GaoHeNiesPaolini2026}, which concerns onto towers of
countable groups and continuous homomorphisms with dense image. For us, the point of the proposition is
that it translates Theorem~\ref{intro:pro} into a theorem about
topological groups. Indeed, by Theorem~\ref{intro:pro} the functor
$F_{\rm pro}$ sends limit-onto systems of graphs to limit-onto
systems of groups; for towers, this is essentially just the fact that $F$ sends
vertex-surjective maps to surjective homomorphisms. Hence the inverse
limit functor can be applied to the image of $F_{\rm pro}$ without
any loss of information. Notice that crucially this is not the case for
Prze\'zdziecki's functor, which does not preserve epimorphisms.

\begin{prop}\label{intro:realization}
The topological inverse limit is an equivalence of categories from
$\mathsf{Pro}^{\circ}\text{-}\mathsf{Groups}$ to
$\mathsf{PDGroups}$, and it restricts to an equivalence of categories
from the full subcategory of
$\mathsf{Tow}^{\circ}\text{-}\mathsf{Groups}$ whose objects are the
onto towers of countable groups to
$\mathsf{PCGroups}$. The continuous homomorphism induced by a
pro-morphism between limit-onto systems has dense image if and only
if the coordinate homomorphisms representing the pro-morphism are
surjective.
\end{prop}

Combining Theorem~\ref{intro:pro} with
Proposition~\ref{intro:realization}, we obtain the central result of
the paper, the topological realization of $F$. Before stating it, we
stress that its source category
$\mathsf{Pro}^{\circ}\text{-}\mathsf{Graphs}$ is at least as
complicated as $\mathsf{Graphs}$. Indeed, sending a graph $\Gamma$ to
the constant inverse system with value $\Gamma$ is a fully faithful
functor from $\mathsf{Graphs}$ to
$\mathsf{Pro}\text{-}\mathsf{Graphs}$ (Lemma~\ref{lem:pro-hom}), and
constant systems are limit-onto; hence $\mathsf{Graphs}$ is a full
subcategory of $\mathsf{Pro}^{\circ}\text{-}\mathsf{Graphs}$. The
theorem is therefore, in particular, an almost full embedding of the
category of graphs into the category of topological groups. On
constant systems it reduces to Theorem~\ref{intro:almost}, the groups
$F(\Gamma)$ being discrete. Its new content concerns the inverse
systems which are not pro-isomorphic to constant ones: these are
exactly the systems whose images are nondiscrete groups, and for them
the theorem accounts for all the continuous homomorphisms. In the
statement, a \emph{closed topological
embedding} is an injective continuous homomorphism which is a
homeomorphism onto its image and whose image is closed. We also use
the fact that the induced image factorization extends to
pro-morphisms of graphs: each of them factors as an epimorphism
followed by a regular monomorphism, by applying the induced image
factorization to suitable coordinate maps
(Lemma~\ref{pro:induced-image-factorization}).

\begin{thm}\label{intro:topological}
Topological realization defines a faithful functor
$\widehat F:\mathsf{Pro}^{\circ}\text{-}\mathsf{Graphs}\to\mathsf{TopGroups}$,
with $\widehat F(\boldsymbol\Gamma)=\varprojlim_iF(\Gamma_i)$, which
is almost full and takes its values in the full subcategory
$\mathsf{PDGroups}$ of prodiscrete groups. More precisely, for any
limit-onto inverse systems of graphs
$\boldsymbol\Gamma,\boldsymbol\Delta$ there is a canonical bijection
\[
 \{0\}\sqcup\bigl(\widehat F(\boldsymbol\Delta)\times
 \operatorname{Hom}_{\mathsf{Pro}\text{-}\mathsf{Graphs}}(\boldsymbol\Gamma,\boldsymbol\Delta)\bigr)
 \longrightarrow
 \operatorname{Hom}_{\rm cont}
 (\widehat F(\boldsymbol\Gamma),\widehat F(\boldsymbol\Delta)),
\]
sending $0$ to the trivial homomorphism and $(g,f)$ to
$\operatorname{ad}_g \circ \widehat F(f)$.
A pro-morphism $f$ is an isomorphism whenever $\widehat F(f)$ is a
topological isomorphism, and the realized groups are topologically
isomorphic exactly when the graph systems are pro-isomorphic. The
map $\widehat F(f)$ has dense
image exactly when $f$ is an epimorphism of
$\mathsf{Pro}\text{-}\mathsf{Graphs}$, and it is a closed topological
embedding exactly when $f$ is a regular monomorphism of
$\mathsf{Pro}\text{-}\mathsf{Graphs}$; these two classes of arrows
may equivalently be computed in
$\mathsf{Pro}^{\circ}\text{-}\mathsf{Graphs}$. If $f=me$ is the
induced image factorization of $f$, then $\widehat F(e)$ has dense
image and $\widehat F(m)$ is a closed topological embedding onto the
closure of the image of $\widehat F(f)$. Every group
$\widehat F(\boldsymbol\Gamma)$ is centreless and topologically
perfect (its commutator subgroup is dense).
\end{thm}

Theorem~\ref{intro:topological} is an anti-classification theorem for
topological groups, in the categorical sense explained at the
beginning of this introduction. A category which contains
$\mathsf{Graphs}$ as a full subcategory is embedded almost fully into
$\mathsf{TopGroups}$, so that, up to trivial homomorphisms and
conjugation, every configuration of objects and arrows which occurs
among graphs, and more generally among limit-onto inverse systems of
graphs, is realized by topological groups and by \emph{all} the
continuous homomorphisms between them. This happens already inside
the classical class of prodiscrete groups. In particular, a system of
invariants which classified prodiscrete groups up to topological
isomorphism, or which described the continuous homomorphisms between
them, would do the same for limit-onto inverse systems of graphs.
Results of this categorical kind are complementary to the
anti-classification results of descriptive set theory. For the groups
considered here, the latter are due to Gao, He, Nies and the second
author, who proved that topological isomorphism of procountable
groups, and therefore of non-Archimedean Polish groups, that is, of
Polish groups with a neighbourhood basis of the identity consisting
of open subgroups, is a universal analytic equivalence relation
\cite[Theorems~1.5 and~1.7]{GaoHeNiesPaolini2026}: there the
complexity of the isomorphism relation is measured by Borel
reducibility, whereas Theorem~\ref{intro:topological} accounts for
all the continuous homomorphisms at once.\footnote{The same
universality result, for procountable and for non-Archimedean Polish
groups, is the main theorem of the preprint
\cite{DaiDengShiWuYang2026}, where it is presented as the answer to a
question of Gao, Nies and the second author. }

\noindent Moreover, $\widehat F$ translates the basic categorical notions
into topological ones: epimorphisms become homomorphisms with dense
image, regular monomorphisms become closed topological embeddings,
and the induced image factorization becomes the factorization
through the closure of the image. In this dictionary, dense image
cannot be replaced by surjectivity, nor closed topological embedding
by injectivity (Proposition~\ref{top:old-limit-forgets}(2)). Table~\ref{tab:categories-functors}, at the beginning of Section~\ref{sec:prelim}, collects the \mbox{categories and principal functors of the paper.}

\smallskip

We can now summarize the comparison of $F$ with Prze\'zdziecki's
functor $P$, which is carried out in detail in
Subsections~\ref{subsec:comparison} and~\ref{subsec:top-comparison}.
Both functors are faithful and almost full. The differences come from
the two limitations of $P$ on simple graphs recalled above, and they
appear at two levels.

\smallskip

The first level is that of discrete groups. Let $j$ be the map from
the path on three vertices to the triangle which is the identity on
vertices; it is the subject of Example~\ref{ex:j}, where it is drawn
(Figure~\ref{fig:j}). Then:
\begin{enumerate}[label=\textup{(\alph*)}]
\item $F$ sends epimorphisms to surjective homomorphisms, whereas $P$
does not: $j$ is an epimorphism of graphs and $F(j)$ is surjective,
but $P(j)$ is not surjective;
\item $F$ preserves every colimit which exists in $\mathsf{Graphs}$,
and $F_{\rm pro}$ preserves every connected colimit which exists in
$\mathsf{Pro}\text{-}\mathsf{Graphs}$
(Theorem~\ref{colim:all-colimits}), whereas $P$ does not preserve
the pushout of $j$ along itself; the two pushouts are compared in
Figure~\ref{fig:pushout-j}.
\end{enumerate}
The assertions on $P$ are proved in
Proposition~\ref{compare:old-surjections}, and all the rest in
Subsection~\ref{subsec:comparison}, except for the assertion on
$F_{\rm pro}$, whose proof is similar to the one for $F$ and is only
outlined there.

\smallskip

The second level, which is the most important one, is that of
topological groups. The topological realization of $P$ is defined
exactly as that of $F$: if $P_{\rm pro}$ denotes the functor induced
by $P$ on inverse systems, as $F_{\rm pro}$ is induced by $F$, then
$\widehat P=\varprojlim\circ P_{\rm pro}$, so that
$\widehat P(\boldsymbol\Gamma)=\varprojlim_iP(\Gamma_i)$ for a
limit-onto inverse system of graphs $\boldsymbol\Gamma$. On constant
systems $\widehat P$ is just $P$, and it is almost full. On the
systems which are not constant, however, $\widehat P$ loses three
basic properties which $\widehat F$ has by
Theorem~\ref{intro:topological}:
\begin{enumerate}[label=\textup{(\roman*)}]
\item $\widehat F$ detects isomorphisms: a pro-morphism $f$ is an
isomorphism whenever $\widehat F(f)$ is a topological isomorphism,
and $\widehat F(\boldsymbol\Gamma)$ and
$\widehat F(\boldsymbol\Delta)$ are topologically isomorphic only if
$\boldsymbol\Gamma$ and $\boldsymbol\Delta$ are pro-isomorphic;
\item $\widehat F$ detects constant systems: the group
$\widehat F(\boldsymbol\Gamma)$ is discrete only if
$\boldsymbol\Gamma$ is pro-isomorphic to a constant system;
\item $\widehat F$ is almost full: every nontrivial continuous
homomorphism from $\widehat F(\boldsymbol\Gamma)$ to
$\widehat F(\boldsymbol\Delta)$ is of the form
$\operatorname{ad}_g\circ\widehat F(f)$ for a pro-morphism
$f:\boldsymbol\Gamma\to\boldsymbol\Delta$; in particular, there is
no such homomorphism when there is no pro-morphism from
$\boldsymbol\Gamma$ to $\boldsymbol\Delta$.
\end{enumerate}
Proposition~\ref{top:old-limit-forgets} shows, on a single onto tower
of countable graphs, that $\widehat P$ has none of these properties,
whereas $\widehat F$ has all of them; in particular,
\emph{$\widehat P$ is not almost full}. The reason for these failures is that $P$ does not
preserve vertex-surjections: hence $P_{\rm pro}$ need not send an
onto tower of graphs to a limit-onto system of groups, so that
Proposition~\ref{intro:realization} does not apply to its image, and
the inverse limit can forget the tower.

\smallskip

We now come to the descriptive set theoretic applications of our
construction. They concern countable discrete groups. We work with
groups whose underlying set is $\omega$; these form a standard Borel
space. Following \cite{CamerloMarconeMottoRos2013}, an analytic
quasi-order on countable groups is \emph{invariantly universal} if
every analytic quasi-order is Borel bireducible with its restriction
to some Borel class of groups closed under isomorphism. This is
stronger than universality: every analytic quasi-order is realized,
up to Borel bireducibility, on an isomorphism-invariant Borel class
of groups. Recall that a group is \emph{perfect} if it equals its
commutator subgroup, and \emph{complete} if its centre is trivial and
all its automorphisms are inner. Calderoni and Motto Ros proved that
embeddability between countable groups is invariantly universal
\cite[Theorem~3.5]{CalderoniMottoRos2018}; the groups used in their
proof are perfect. For surjective homomorphisms, Gao, Li, Nies and
the second author proved that the epimorphism relation on countable
groups is a universal analytic quasi-order
\cite[Theorem~1.1]{GaoLiNiesPaolini2026}. Using $F$, we strengthen
this result to invariant universality, by proving:

\begin{thm}\label{intro:dst-epi}
On the Borel class of countably infinite perfect groups, the relation
$G\twoheadleftarrow H$ defined by the existence of a surjective
homomorphism $H\to G$ is invariantly universal with respect to
isomorphism. The same holds for the reverse orientation, defined by
the existence of a surjective homomorphism $G\to H$.
\end{thm}

It is natural to ask the same question for the existence of a
nontrivial homomorphism, but, as it is easy to see, on the class of
all countable groups this relation is not transitive, and hence it is
not a quasi-order. We show that it becomes a quasi-order, and an
invariantly universal one, on a suitable class of groups.

\begin{thm}\label{intro:dst-nontrivial}
There is an isomorphism-invariant Borel class $\mathbb K$ of
countably infinite perfect complete groups on which the existence of
a nontrivial homomorphism is an invariantly universal analytic
quasi-order with respect to isomorphism. Moreover, every nontrivial
homomorphism between members of $\mathbb K$ is injective, so that on
$\mathbb K$ this relation coincides with embeddability.
\end{thm}

The class $\mathbb K$ is obtained as follows. Let $\mathbb T$ be the
Borel family of rigid countable trees of
\cite[Section~3]{CamerloMarconeMottoRos2013}, on which induced
embeddability is a universal analytic quasi-order. In
Section~\ref{sec:dst} we define an explicit operation $J$ which
associates with every countable graph $\Gamma$, and in particular
with every tree in $\mathbb T$, a countable graph $J(\Gamma)$ in
$\mathsf{Graphs}$, in such a way that every map of graphs from
$J(\Gamma)$ to $J(\Delta)$ is an induced embedding, and that these
maps correspond bijectively to the induced embeddings of $\Gamma$
into $\Delta$ (Lemma~\ref{lem:hom-embedding-gadget}).
The class
$\mathbb K$ is the closure under isomorphism of the family of the
groups $F(J(T))$ with $T\in\mathbb T$. By
Theorem~\ref{intro:almost}, the nontrivial homomorphisms from
$F(J(\Gamma))$ to $F(J(\Delta))$ are injective and correspond, up to
inner automorphisms, to the induced embeddings of $\Gamma$ into
$\Delta$; this is how the universality of induced embeddability on
$\mathbb T$ is transferred to the existence of a nontrivial
homomorphism on~$\mathbb K$ (see the proof of Theorem~\ref{intro:dst-nontrivial} in Section~\ref{sec:dst}).

\smallskip

The paper is organized as follows. Section~\ref{sec:prelim} fixes the
graph-theoretic, categorical and descriptive set theoretic
conventions. Section~\ref{sec:anthony} contains the main
group theoretic construction of the paper. Section~\ref{sec:category}
proves the representation theorems for graphs and for inverse
systems, together with their categorical applications and the
comparison with $P$. Section~\ref{sec:topological} is devoted to
the topological realization and to its comparison with the
realization of $P$. Finally,
Section~\ref{sec:dst} proves the two invariant-universality theorems.

\smallskip\noindent
\textbf{Disclosure of AI assistance.}
The authors used ChatGPT (OpenAI) to assist with editing and proof checking.
All proofs in this paper are due to the human authors.
The authors take full responsibility for the content and correctness of the paper.

\section{Preliminaries}\label{sec:prelim}

Throughout the paper we use the following conventions. A set is
\emph{countable} if its cardinality is at most $\aleph_0$; thus finite
sets are countable, and so are finite graphs and finite groups. Graphs
are denoted by $\Gamma,\Delta,\Theta$ and groups by $G,H,K$; standard
Borel spaces are denoted by blackboard letters such as
$\mathbb X,\mathbb Y$, and categories by sans serif letters such as
$\mathsf C,\mathsf D$. The letter $F$ is reserved for the functor of
Theorem~\ref{intro:almost} and the letter $P$ for Prze\'zdziecki's
functor, while $T$ denotes an arbitrary functor, except in
Section~\ref{sec:dst}, where no arbitrary functor occurs and the
letters $S$ and $T$ denote trees. Inverse systems are
written in boldface, as in $\boldsymbol X=(X_i,p_{ii'},I)$, and
families are written with their index sets, as in $(x_i)_{i\in I}$.
Table~\ref{tab:categories-functors} collects the categories and the
principal functors used in the paper; they are defined in the
introduction and in the course of this or the following sections.

\begin{table}[ht]
\centering\small
\renewcommand{\arraystretch}{1.12}
\begin{tabularx}{\linewidth}{@{}lX@{}}
\hline
Category & Objects and arrows\\
\hline
$\mathsf{Gra}$ & Simple undirected graphs; adjacency-preserving maps.\\
$\mathsf{Graphs}$ & Connected graphs with at least two vertices; the same maps.\\
$\mathsf{mGraphs}$ & Directed multigraphs, with separate vertex and edge sets; maps preserving sources and targets.\\
$\mathsf{Groups}$ & Groups; all homomorphisms.\\
$\mathsf{Pro}\text{-}\mathsf C$ & Inverse systems in $\mathsf C$ over directed sets; pro-morphisms.\\
$\mathsf{Pro}^{\circ}\text{-}\mathsf C$ & Limit-onto systems; all pro-morphisms between them.\\
$\mathsf{Tow}^{\circ}\text{-}\mathsf C$ & Onto towers; all pro-morphisms between them.\\
$\mathsf{TopGroups}$ & Topological groups; all continuous homomorphisms.\\
$\mathsf{PDGroups}$ & Prodiscrete groups; all continuous homomorphisms.\\
$\mathsf{PCGroups}$ & Procountable groups; all continuous homomorphisms.\\
\hline
Functor & Source, target and definition\\
\hline
$F$ & $\mathsf{Graphs}\to\mathsf{Groups}$; the small cancellation construction.\\
$F_{\rm pro}$ & $\mathsf{Pro}\text{-}\mathsf{Graphs}\to\mathsf{Pro}\text{-}\mathsf{Groups}$; apply $F$ at each coordinate.\\
$\varprojlim$ & $\mathsf{Pro}^{\circ}\text{-}\mathsf{Groups}\to\mathsf{PDGroups}$; topological inverse limit, an equivalence.\\
$\widehat F$ & $\mathsf{Pro}^{\circ}\text{-}\mathsf{Graphs}\to\mathsf{TopGroups}$; the composite $\varprojlim\circ F_{\rm pro}$, with values in $\mathsf{PDGroups}$, and in $\mathsf{PCGroups}$ on onto towers of countable graphs.\\
$I,\ P_{\rm m},\ P$ & $I:\mathsf{Graphs}\to\mathsf{mGraphs}$ replaces each edge by two oriented arcs; $P_{\rm m}:\mathsf{mGraphs}\to\mathsf{Groups}$ is Prze\'zdziecki's functor and $P=P_{\rm m}I$.\\
\hline
\end{tabularx}

\vspace{\captiongap}
\caption{The categories and the principal functors used in the paper.
A full subcategory is determined by its objects: all the arrows
between them are retained.}
\label{tab:categories-functors}
\end{table}

\subsection{Graphs and combinatorics}\label{subsec:graphs-combinatorics}
A \emph{simple undirected graph} $\Gamma$ consists of a set
$V(\Gamma)$ of vertices and an irreflexive symmetric adjacency
relation, denoted by $uR_\Gamma v$. Its edges are the unordered
pairs of adjacent vertices; their set is denoted by $E(\Gamma)$.
Thus no vertex is adjacent to itself and there are no multiple edges.
We write $K_n$ for the complete graph on $n$ vertices and $P_n$ for
the path on $n$ vertices, with $n-1$ edges. For
$S\subseteq V(\Gamma)$, the \emph{induced subgraph} $\Gamma[S]$
has vertex set $S$ and precisely the edges of $\Gamma$ with both
endpoints in~$S$.

A \emph{graph homomorphism}, also called a \emph{graph-morphism} or
simply a \emph{map of graphs},
$f:\Gamma\to\Delta$ is a map $V(\Gamma)\to V(\Delta)$ preserving
adjacency: $uR_\Gamma v$ implies
$f(u)R_\Delta f(v)$. It need not reflect adjacency; reflection
means the converse implication. An \emph{induced embedding} is an
injective map preserving and reflecting adjacency. A graph
\emph{isomorphism} is a bijective induced embedding. A graph
homomorphism is \emph{vertex-surjective}, or simply
\emph{surjective}, if it is onto the vertex set. This does not
require every target edge to be the image of a source edge. We say
that it is \emph{edge-surjective}, or onto edges, if every edge of
$\Delta$ has the form $\{f(u),f(v)\}$ for an edge $\{u,v\}$ of
$\Gamma$. An injective graph homomorphism need not be an induced
embedding. Write $\mathsf{Gra}$ for the category of simple undirected
graphs and graph homomorphisms, and $\mathsf{Graphs}$ for its full
subcategory of connected graphs with at least two vertices. Both
restrictions are needed for our results. Indeed, the construction
$\Gamma\mapsto F(\Gamma)$ of Section~\ref{sec:anthony} makes sense for
every simple graph, but it sends a disjoint union of graphs to the
free product of the corresponding groups, and the homomorphisms
defined on a free product are not controlled by a single conjugating
element; and it sends the graph with one vertex to the finite simple
group $\operatorname{Alt}_{601}$, whose outer automorphisms are not
induced by maps of graphs.

A finite \emph{path} is a finite sequence of vertices in which
consecutive vertices are adjacent; repetitions are allowed. Its
\emph{length} is its number of edges, that is, the number of its
terms minus one. A path is \emph{simple} if it has no repeated
vertices, and it is \emph{closed} if its first and last vertices
coincide; a closed path is also called a \emph{loop}. Since our
graphs are simple, there are no loops of length $1$, and the loops of
length $2$ are the backtracks $(u,v,u)$ along an edge $\{u,v\}$. A
\emph{cycle} is a loop of length at least three with no repeated
vertices apart from its first and last vertex.
For a finite graph $\Delta$ we write $|\Delta|$ for the number of its
vertices; the number of its edges is $|E(\Delta)|$. These numbers
agree for a cycle and differ by one for a simple path.
A graph is \emph{connected} if any two vertices can be
joined by a finite path, and a \emph{tree} is a connected graph
without cycles. The graph distance is the length of a shortest
path; such a path is called a \emph{geodesic}. A map of graphs does
not increase distances, since it sends paths to paths of the same
length. A subgraph is
\emph{isometrically embedded} if its intrinsic graph distance
equals the ambient graph distance on its vertices. It is
\emph{convex} if it contains every geodesic joining any two of its
vertices. A \emph{clique} is a nonempty complete subgraph, and a
\emph{maximal clique} is one maximal under inclusion. A
\emph{diamond} is the graph obtained by deleting one edge from
the complete graph on four vertices, denoted by $K_4^-$.
These conventions also apply to the auxiliary graphs in
Section~\ref{sec:anthony}.

\subsection{Groups and the parameters of the construction}\label{subsec:groups-parameters}
Groups are written multiplicatively, and $1$ denotes both the
identity element and the trivial group. For a group $G$ we write
$Z(G)$ for its centre, $[G,G]$ for its commutator subgroup,
$C_G(S)$ for the centralizer of a subset $S$, and
$\operatorname{Aut}(G)$ for its automorphism group. For $g\in G$ the
notation $\operatorname{ad}_g$ means the inner automorphism
$x\mapsto gxg^{-1}$, and $\operatorname{Inn}(G)$ is the group of all
inner automorphisms of $G$. We shall often use the fact that, for
every homomorphism $\psi:G\to H$ and every $g\in G$,
\begin{equation}\label{eq:ad-commutes}
 \psi\circ\operatorname{ad}_g=\operatorname{ad}_{\psi(g)}\circ\psi .
\end{equation}
A group $G$ is \emph{centreless} if
$Z(G)=1$, \emph{perfect} if it equals its commutator subgroup, and
\emph{complete} if its centre is trivial and all its automorphisms
are inner. A homomorphism is \emph{trivial} if its image is the
trivial group; the trivial homomorphism between two given groups is
denoted by $0$. A group epimorphism means a surjective homomorphism.
We write $G*H$ for the free product of $G$ and $H$. A family
$(A_v)_{v\in V}$ of
subgroups of a group $G$ is \emph{malnormal} if
$A_u\cap gA_vg^{-1}\ne1$ implies $u=v$ and $g\in A_v$.

The construction of Section~\ref{sec:anthony} depends on an integer
$n\geq64$. For the applications we fix $n=100$, so that the vertex
groups are copies of $A=\operatorname{Alt}_{601}$, and we denote the
resulting functor by $F$. The group $A$ is finite, simple and
nonabelian; hence it is perfect and centreless, and every
homomorphism defined on $A$ is either injective or trivial. The
properties of the groups $F(\Gamma)$ which are used in the rest of
the paper are collected, for this value of $n$, in
Subsection~\ref{sec:construction-verification}.

\subsection{Descriptive set theory}

We refer to \cite{Kechris1995} and \cite{Gao2009} for the basic
notions of descriptive set theory: Polish spaces, standard Borel
spaces, Borel maps, and analytic sets and relations. Here we only
recall what it means for a relation between countable structures to
be as complex as possible, and in particular the terms which occur in
the statements of Theorems~\ref{intro:dst-epi}
and~\ref{intro:dst-nontrivial}. A \emph{quasi-order} is a
reflexive and transitive relation. Let $R$ and $S$ be binary relations on standard Borel spaces
$\mathbb X$ and $\mathbb Y$, respectively. A \emph{Borel reduction}
of $R$ to $S$ is a Borel map $f:\mathbb X\to\mathbb Y$ such that $xRx'$ if and only
if $f(x)Sf(x')$, for all $x,x'\in\mathbb X$. If such a map exists we write
$R\leq_BS$ and say that $R$ is \emph{Borel reducible} to $S$
\cite[Section~5.1]{Gao2009}. We write $R\sim_BS$, and say that $R$
and $S$ are \emph{Borel bireducible}, when $R\leq_BS$ and
$S\leq_BR$. An analytic quasi-order is \emph{universal} if every
analytic quasi-order on a standard Borel space is Borel reducible to
it, and an analytic equivalence relation is universal if every
analytic equivalence relation is Borel reducible to it. Let now $Q$
be an analytic quasi-order on a standard Borel space $\mathbb X$, and
let $E\subseteq Q$ be an analytic equivalence relation on
$\mathbb X$. A subset of $\mathbb X$ is \emph{$E$-invariant} if it is
a union of $E$-classes. Following \cite{CamerloMarconeMottoRos2013},
the pair $(Q,E)$ is \emph{invariantly universal} if, for every
analytic quasi-order $R$, there is an $E$-invariant Borel subset $B$
of $\mathbb X$ such that $R\sim_BQ\upharpoonright B$, where
$Q\upharpoonright B$ is the restriction of $Q$ to $B$. In this paper
$E$ will always be an isomorphism relation, and we then say that $Q$
is invariantly universal with respect to isomorphism.

Our relations are defined on the standard Borel spaces of countable
structures of \cite[Sections~2.4 and~3.6]{Gao2009}: the \emph{space of
graphs on $\omega$}, that is, the compact Polish space
$2^{[\omega]^2}$ of the characteristic functions of the edge sets,
where $[\omega]^2$ is the set of two-element subsets of $\omega$; and
the \emph{space of groups on $\omega$}, that is, the Borel subset of
the Polish space $\omega^{\omega\times\omega}$ formed by the
multiplication tables which satisfy the group axioms. Every countably
infinite graph or group is isomorphic to a point of the corresponding
space. Let $S_\infty$ be the Polish group of all permutations of
$\omega$, with the topology of pointwise convergence, for which the
sets $N_s=\{g\in S_\infty:s\subseteq g\}$, with $s$ a finite injective
partial map from $\omega$ to $\omega$, form a basis. It acts
continuously on the two spaces above by transport of structure (the
\emph{logic action}); its orbits are the isomorphism classes, so that
isomorphism is an analytic equivalence relation, and the stabilizer of
a structure $M$ is its automorphism group $\operatorname{Aut}(M)$,
which is a closed subgroup of $S_\infty$. When we say that a relation
between countable graphs or groups, such as embeddability or the
existence of a surjective homomorphism, is a universal or an
invariantly universal analytic quasi-order, we refer to the
corresponding relation on these spaces, or on a Borel subset of them.

Finally, in Section~\ref{sec:dst} we shall have to consider the
automorphism group $\operatorname{Aut}(M)$ of a structure $M$ on
$\omega$ as a point which depends on $M$ in a Borel way. Since
$\operatorname{Aut}(M)$ is a closed subset of $S_\infty$, this
requires a Borel structure on the set of the closed subsets of a
Polish space, which we now recall. For a Polish space $Y$, let
$\mathcal F(Y)$ be the set of closed subsets of $Y$ with the
\emph{Effros Borel structure}, that is, with the $\sigma$-algebra
generated by the sets $\{C\in\mathcal F(Y):C\cap U\neq\varnothing\}$,
for $U$ open in $Y$; it is a standard Borel space
\cite[Theorem~12.6]{Kechris1995}. A map into $\mathcal F(Y)$ which is
Borel for this structure is called \emph{Effros Borel}. We use this
notion only for $Y=S_\infty$. Since the sets $N_s$ form a countable
basis of $S_\infty$, a map $T \mapsto C_T$ from a standard Borel space
to $\mathcal F(S_\infty)$ is Effros Borel if and only if, for every
finite injective partial map $s$ from $\omega$ to $\omega$, the set
of all $T$ such that some element of $C_T$ extends $s$ is Borel.

\subsection{Categorical terminology}\label{subsec:categorical}
We use the language of categories, for which we refer to
\cite{MacLane1998} and \cite{Borceux1994}; we only fix the notation
and recall the notions which play a special role in this paper. For
objects $A,B$ of a category $\mathsf C$ we write
$\operatorname{Hom}_{\mathsf C}(A,B)$ for the set of \emph{arrows},
also called morphisms, from $A$ to $B$. A functor
$T:\mathsf C\to\mathsf D$ is \emph{faithful}, \emph{full} or
\emph{fully faithful} if the maps
$\operatorname{Hom}_{\mathsf C}(A,B)\to
\operatorname{Hom}_{\mathsf D}(T(A),T(B))$, $f\mapsto T(f)$, are
injective, surjective or bijective, respectively, for all objects
$A,B$ of $\mathsf C$. It is an \emph{equivalence of categories} if it
is fully faithful and every object of $\mathsf D$ is isomorphic to
$T(A)$ for some object $A$ of $\mathsf C$. Let $\mathcal P$ be a
property of arrows, such as being an isomorphism, a monomorphism or
an epimorphism. The functor $T$ \emph{preserves} $\mathcal P$ if
$T(f)$ has $\mathcal P$ whenever the arrow $f$ of $\mathsf C$ has
$\mathcal P$, and it \emph{reflects} $\mathcal P$ if $f$ has
$\mathcal P$ whenever $T(f)$ has $\mathcal P$. Every functor
preserves isomorphisms, and a functor which reflects them is called
\emph{conservative}; every fully faithful functor is conservative.
Reflection of isomorphisms should not be confused with the property
that $T(A)\cong T(B)$ implies $A\cong B$: an isomorphism between
$T(A)$ and $T(B)$ need not be of the form $T(f)$. Both properties
hold for the functors $F$, $F_{\rm pro}$ and $\widehat F$ of this
paper.

For groups $G,H$, the group $H$ acts on the set
$\operatorname{Hom}(G,H)$ of homomorphisms by postcomposition with
inner automorphisms, and we write
$\operatorname{Hom}(G,H)/\operatorname{Inn}(H)$ for the set of
orbits, that is, for the set of homomorphisms from $G$ to $H$ up to
conjugation in $H$; this set is denoted by
$\operatorname{Rep}(G,H)$ in \cite{Prz2010}. Following
\cite{Prz2010}, a functor $T:\mathsf{Graphs}\to\mathsf{Groups}$ is
\emph{almost full} if, for all graphs $\Gamma,\Delta$, the map
\[
 \operatorname{Hom}_{\mathsf{Graphs}}(\Gamma,\Delta)\sqcup\{0\}
 \longrightarrow
 \operatorname{Hom}(T\Gamma,T\Delta)/\operatorname{Inn}(T\Delta),
\]
which sends $f$ to the orbit of $T(f)$ and $0$ to the orbit of the
trivial homomorphism, is bijective. Thus, for an almost full functor
$T$, every nontrivial homomorphism $\varphi:T\Gamma\to T\Delta$ is of
the form $\operatorname{ad}_g\circ T(f)$, where the map of graphs $f$
is unique but $g$ is determined only up to left multiplication by
elements of the centralizer of the image of $\varphi$.
Theorem~\ref{intro:almost} proves in addition that for $F$ this
centralizer is trivial: the element $g$ is unique as well, so that
the nontrivial homomorphisms $F(\Gamma)\to F(\Delta)$ themselves, and
not only their orbits, correspond bijectively to the pairs $(g,f)$.
Almost fullness of the other functors of this paper is defined by the
same condition, in which $\Gamma,\Delta$ range over the objects of
the source category of the functor and the maps of graphs are
replaced by the arrows of that category. For a functor with values in
topological groups, such as $\widehat F$, the set
$\operatorname{Hom}(T\Gamma,T\Delta)$ is replaced by the set of
continuous homomorphisms from $T\Gamma$ to $T\Delta$. For the functor
$F_{\rm pro}$, whose values are inverse systems of groups,
homomorphisms are replaced by pro-morphisms, the trivial homomorphism
by the zero pro-morphism, and the inner automorphisms by the
automorphisms $c_{\boldsymbol g}$ of Theorem~\ref{intro:pro}.

Epimorphisms, monomorphisms, equalizers and regular monomorphisms
were defined in the introduction. A category is \emph{balanced} if
every arrow which is both a monomorphism and an epimorphism is an
isomorphism; for instance $\mathsf{Groups}$ is balanced. The
composite of a regular monomorphism with an isomorphism, on either
side, is again a regular monomorphism. The following elementary lemma
is the only general fact about these notions which we shall need; it
says that a factorization of an arrow as an epimorphism followed by a
regular monomorphism, when it exists, is essentially unique. We omit
its proof, since it is an exercise.

\begin{lemma}\label{lem:epi-regular-mono}
\smallskip\noindent
Let $e:X\to Y$ be an epimorphism and let $m:U\to V$ be a regular
monomorphism of a category $\mathsf C$.
\begin{enumerate}
\item If $a:X\to U$ and $b:Y\to V$ are arrows with $ma=be$, then
there is a unique arrow $d:Y\to U$ such that $de=a$ and $md=b$, as in
diagram~\eqref{diag:orthogonal}.
\item If $U=X$ and $m=he$ for some arrow $h:Y\to V$, then $e$ is an
isomorphism.
\item If $U=Y$ and $me=m'e'$, where $e':X\to Y'$ is an epimorphism
and $m':Y'\to V$ is a regular monomorphism, then there is a unique
isomorphism $d:Y'\to Y$ such that $de'=e$ and $md=m'$.
\end{enumerate}
\begin{equation}\label{diag:orthogonal}
\begin{tikzcd}
X \arrow[r, "e"] \arrow[d, "a"'] & Y \arrow[d, "b"] \arrow[dl, dashed, "d"'] \\
U \arrow[r, "m"'] & V
\end{tikzcd}
\end{equation}
\end{lemma}

Finally, we fix the terminology for colimits, for which we refer to
\cite{MacLane1998}. A \emph{diagram of shape $J$} in a category
$\mathsf C$ is a functor $D:J\to\mathsf C$ defined on a small
category $J$, that is, a category whose objects and arrows form sets.
A \emph{cocone} on $D$ with vertex $X$ is a family of arrows
$u_j:D(j)\to X$, one for each object $j$ of $J$, such that
$u_kD(\alpha)=u_j$ for every arrow $\alpha:j\to k$ of $J$; it is a
\emph{colimit cocone}, and its vertex is a \emph{colimit} of $D$, if
every cocone on $D$ factors through it by a unique arrow between the
vertices. The colimit of a pair of arrows $B\leftarrow A\rightarrow C$
is called a \emph{pushout}. A functor $T:\mathsf C\to\mathsf D$
\emph{preserves} the colimit of $D$ if it sends every colimit cocone
of $D$ to a colimit cocone of the diagram
$T\circ D$. We speak only of preservation of those colimits which
exist in the source category: when we say that a functor preserves
the colimits of some kind, we mean that it preserves the colimit of
every diagram of that kind which has one, and we neither claim nor
assume that such colimits exist. Indeed, the category
$\mathsf{Graphs}$ does not have all colimits. It has no initial
object, and no two of its objects have a coproduct
(Lemma~\ref{colim:only-connected}); moreover, the identity of
$K_2$ and the automorphism of $K_2$ which exchanges its two vertices
have no coequalizer, since a map of graphs cannot identify two
adjacent vertices: this is the argument given for the category of all
simple graphs in the proof of
\cite[Proposition~3.5]{McRaePlessasRafferty2012}. The category $J$ is
\emph{connected} if it is nonempty
and any two of its objects are joined by a finite zigzag of arrows,
each of which may point in either direction; a \emph{connected
colimit} is the colimit of a diagram of connected shape. For instance
pushouts are connected colimits.

\subsection{Pro-categories}\label{subsec:pro-prelim}

We use the pro-category of
\cite[Chapter~I, \S1.1, pp.~3--9]{MardesicSegal1982}, whose
definition we now recall in detail. Throughout this subsection
$\mathsf C$ denotes a fixed category; in the applications it will be
a category of graphs or of groups.

\begin{definition}\label{def:pro-category}
\smallskip\noindent
A \emph{directed set} is a nonempty partially ordered set $(I,\leq)$
in which any two elements have a common upper bound. An \emph{inverse
system} in $\mathsf C$ is a triple $\boldsymbol X=(X_i,p_{ii'},I)$,
where $I$ is a directed set, called the \emph{index set}, $X_i$ is an
object of $\mathsf C$ for every $i\in I$, and
$p_{ii'}:X_{i'}\to X_i$ is an arrow of $\mathsf C$ for all
$i\leq i'$ in $I$, such that $p_{ii}=\mathrm{id}_{X_i}$ and
$p_{ii'}p_{i'i''}=p_{ii''}$ whenever $i\leq i'\leq i''$. The objects
$X_i$ are the \emph{terms} and the arrows $p_{ii'}$ are the
\emph{bonding maps} of $\boldsymbol X$. The index sets are arbitrary
sets; they need not be countable. An inverse system indexed by
$\mathbb N$ is called an \emph{inverse sequence}, or a \emph{tower};
it is determined by its bonding maps $p_{n,n+1}$. For an object $B$
of $\mathsf C$, the \emph{constant system} $cB$ is the inverse system
indexed by a one-element set whose only term is $B$.

\smallskip\noindent
Let $\boldsymbol X=(X_i,p_{ii'},I)$ and
$\boldsymbol Y=(Y_j,q_{jj'},J)$ be inverse systems in $\mathsf C$. A
\emph{premorphism} from $\boldsymbol X$ to $\boldsymbol Y$ is a pair
$(\bar f,\phi)$, where $\phi:J\to I$ is a function and
$\bar f=(f_j)_{j\in J}$ is a family of arrows
$f_j:X_{\phi(j)}\to Y_j$ of $\mathsf C$, the \emph{coordinate maps},
such that for all $j\leq j'$ in $J$ there is an index $i\in I$ with
$i\geq\phi(j)$ and $i\geq\phi(j')$ for which
\[
 f_jp_{\phi(j)i}=q_{jj'}f_{j'}p_{\phi(j')i},
\]
that is, for which diagram~\eqref{diag:premorphism} commutes.
\begin{equation}\label{diag:premorphism}
\begin{tikzcd}
X_{\phi(j)} \arrow[d, "f_j"'] & X_i \arrow[l, "p_{\phi(j)i}"'] \arrow[r, "p_{\phi(j')i}"] & X_{\phi(j')} \arrow[d, "f_{j'}"] \\
Y_j & & Y_{j'} \arrow[ll, "q_{jj'}"]
\end{tikzcd}
\end{equation}
The function $\phi$ is not required to be increasing or cofinal. Two
premorphisms $(\bar f,\phi)$ and $(\bar f',\phi')$ from
$\boldsymbol X$ to $\boldsymbol Y$ are \emph{equivalent} if for every
$j\in J$ there is an index $i\in I$ with $i\geq\phi(j)$ and
$i\geq\phi'(j)$ for which $f_jp_{\phi(j)i}=f'_jp_{\phi'(j)i}$.
Thus equivalent premorphisms have the same coordinate maps up to
composition with bonding maps of $\boldsymbol X$.

\smallskip\noindent
Let $(\bar f,\phi)$ be a premorphism from $\boldsymbol X$ to
$\boldsymbol Y$ and let $(\bar g,\psi)$ be a premorphism from
$\boldsymbol Y$ to a third inverse system
$\boldsymbol Z=(Z_k,r_{kk'},K)$; thus $\psi:K\to J$ and
$g_k:Y_{\psi(k)}\to Z_k$. Their \emph{composite} is the premorphism
$(\bar g,\psi)(\bar f,\phi)=(\bar h,\phi\circ\psi)$ from
$\boldsymbol X$ to $\boldsymbol Z$ whose coordinate maps are the
arrows $h_k=g_kf_{\psi(k)}$, for $k\in K$.
The \emph{identity premorphism} of $\boldsymbol X$ is
$((\mathrm{id}_{X_i})_{i\in I},\mathrm{id}_I)$. The objects of
$\mathsf{Pro}\text{-}\mathsf C$ are the inverse systems in
$\mathsf C$. Its arrows from $\boldsymbol X$ to $\boldsymbol Y$,
called \emph{pro-morphisms}, are the equivalence classes of
premorphisms from $\boldsymbol X$ to $\boldsymbol Y$, and the
composite of two pro-morphisms is the class of the composite of any
two of their representatives. Two inverse systems are
\emph{pro-isomorphic} if they are isomorphic in
$\mathsf{Pro}\text{-}\mathsf C$.
\end{definition}

The composite of two pro-morphisms does not depend on the chosen
representatives, and with this composition
$\mathsf{Pro}\text{-}\mathsf C$ is a category
\cite[Chapter~I, \S1.1, pp.~6--7]{MardesicSegal1982}. Throughout the
paper we use the following convention: a letter such as $f$ denotes a
pro-morphism, that is, an equivalence class, whereas
$(\bar f,\phi)$ denotes a premorphism representing it, with
coordinate maps $f_j$. We shall never work with the definition
directly, but only through two devices, which we now describe: a
pro-morphism into a constant system is an arrow defined on some term
of its source, and an arbitrary pro-morphism is a compatible family
of pro-morphisms into constant systems.

Let $\boldsymbol X=(X_i,p_{ii'},I)$ be an inverse system in
$\mathsf C$ and let $B$ be an object of $\mathsf C$. Since the
constant system $cB$ has a single term, a premorphism from
$\boldsymbol X$ to $cB$ is just a pair $(i,a)$ consisting of an index
$i\in I$ and an arrow $a:X_i\to B$ of $\mathsf C$; the compatibility
condition of Definition~\ref{def:pro-category} is empty in this case.
We write
\[
 [i,a]:\boldsymbol X\longrightarrow cB
\]
for the pro-morphism represented by $(i,a)$. By the definition of
equivalence of premorphisms,
\begin{equation}\label{eq:single-target-pro-map}
 [i,a]=[i',a']
 \quad\Longleftrightarrow\quad
 ap_{ik}=a'p_{i'k}\quad\text{for some } k\geq i,i'.
\end{equation}
In particular $[i,a]=[k,ap_{ik}]$ for every $k\geq i$, so that any two
pro-morphisms from $\boldsymbol X$ to constant systems can be
represented at the same index. In words, a pro-morphism from
$\boldsymbol X$ to $cB$ is an arrow into $B$ defined on some term of
$\boldsymbol X$, and two such arrows are identified when they become
equal after composition with suitable bonding maps of
$\boldsymbol X$. By the definition of composition, these
pro-morphisms are composed as follows. If $b:B\to B'$ is an arrow of
$\mathsf C$, regarded as a pro-morphism from $cB$ to $cB'$, then
\begin{equation}\label{eq:postcompose}
 b\,[i,a]=[i,ba];
\end{equation}
and if $g$ is a pro-morphism from an inverse system
$\boldsymbol W=(W_\ell,s_{\ell\ell'},L)$ to $\boldsymbol X$, represented by a
premorphism $(\bar g,\psi)$ with coordinate maps
$g_i:W_{\psi(i)}\to X_i$, then
\begin{equation}\label{eq:precompose}
 [i,a]\,g=[\psi(i),ag_i].
\end{equation}
Let now $\boldsymbol Y=(Y_j,q_{jj'},J)$ be a second inverse system in
$\mathsf C$. For $j\in J$, the pro-morphism
\[
 \mathrm{pr}_j=[j,\mathrm{id}_{Y_j}]:\boldsymbol Y\longrightarrow cY_j
\]
is called the \emph{$j$-th projection} of $\boldsymbol Y$, and for a
pro-morphism $f:\boldsymbol X\to\boldsymbol Y$ the composite
$\mathrm{pr}_jf:\boldsymbol X\to cY_j$ is called the \emph{$j$-th
coordinate} of $f$. By~\eqref{eq:precompose}, if $f$ is represented
by the premorphism $(\bar f,\phi)$, then
\begin{equation}\label{eq:coordinate}
 \mathrm{pr}_jf=[\phi(j),f_j].
\end{equation}
Thus the $j$-th coordinate of $f$ is the class of its $j$-th
coordinate map $f_j:X_{\phi(j)}\to Y_j$. 

The next lemma says that a
pro-morphism is the same thing as the family of its coordinates.

\begin{lemma}\label{lem:pro-hom}
\smallskip\noindent
Let $\boldsymbol X=(X_i,p_{ii'},I)$ and
$\boldsymbol Y=(Y_j,q_{jj'},J)$ be inverse systems in $\mathsf C$.
\begin{enumerate}
\item The coordinates of a pro-morphism
$f:\boldsymbol X\to\boldsymbol Y$ satisfy
$q_{jj'}\,\mathrm{pr}_{j'}f=\mathrm{pr}_jf$ for all $j\leq j'$ in
$J$. This is an equality of pro-morphisms from $\boldsymbol X$ to
$cY_j$, in which the bonding map $q_{jj'}$ is regarded as a
pro-morphism from $cY_{j'}$ to $cY_j$: it says that the two
composites from $\boldsymbol X$ to $cY_j$ in
diagram~\eqref{diag:coordinates} coincide.
\begin{equation}\label{diag:coordinates}
\begin{tikzcd}[column sep=large]
\boldsymbol X \arrow[r, "f"] & \boldsymbol Y \arrow[r, "\mathrm{pr}_{j'}"] \arrow[dr, "\mathrm{pr}_j"'] & cY_{j'} \arrow[d, "q_{jj'}"] \\
& & cY_j
\end{tikzcd}
\end{equation}
\item Conversely, let $(u_j)_{j\in J}$ be a family of pro-morphisms
$u_j:\boldsymbol X\to cY_j$ such that $q_{jj'}u_{j'}=u_j$ for all
$j\leq j'$ in $J$. Then there is a unique pro-morphism
$f:\boldsymbol X\to\boldsymbol Y$ such that $\mathrm{pr}_jf=u_j$ for
every $j\in J$.
\item The constant-system functor
$c:\mathsf C\to\mathsf{Pro}\text{-}\mathsf C$, which sends an object
$B$ to $cB$ and an arrow $b$ to the pro-morphism represented by $b$,
is fully faithful and injective on objects.
\end{enumerate}
\end{lemma}
\begin{proof}
\smallskip\noindent
Assertions (1) and (2) express the formula
\[
\operatorname{Hom}_{\mathsf{Pro}\text{-}\mathsf C}
(\boldsymbol X,\boldsymbol Y)
=\varprojlim\nolimits_{j}\varinjlim\nolimits_{i}\operatorname{Hom}_{\mathsf C}(X_i,Y_j)
\]
of \cite[Chapter~I, \S1.1, Remark~4]{MardesicSegal1982}, in
which~\eqref{eq:single-target-pro-map} describes the direct limits;
they are verified directly from the definitions of premorphisms and
of their equivalence, by means of~\eqref{eq:postcompose}
and~\eqref{eq:coordinate}. Assertion (3) is
\cite[Chapter~I, \S1.1, Remark~7]{MardesicSegal1982}.
\end{proof}

Every functor $T:\mathsf C\to\mathsf D$ induces a functor on the
pro-categories, as follows.

\begin{fact}\label{lem:pro-functor}
\smallskip\noindent
Let $T:\mathsf{C}\to\mathsf{D}$ be a functor. There is a functor
$T_{\rm pro}:\mathsf{Pro}\text{-}\mathsf{C}\to
\mathsf{Pro}\text{-}\mathsf{D}$ which sends an inverse system
$(X_i,p_{ii'},I)$ to $(T(X_i),T(p_{ii'}),I)$, and the pro-morphism
represented by a premorphism $(\bar f,\phi)$ to the pro-morphism
represented by $((T(f_j))_{j\in J},\phi)$; it is well defined because
the conditions which define premorphisms, their equivalence and
their composition are equalities between composites of arrows, which
remain true after applying $T$. In particular
$T_{\rm pro}(cB)=cT(B)$ and $T_{\rm pro}([i,a])=[i,T(a)]$, and
$\mathrm{pr}_jT_{\rm pro}(f)=T_{\rm pro}(\mathrm{pr}_jf)$ for every
pro-morphism $f$ and every index $j$ of its target.
\end{fact}

A premorphism $(\bar f,\phi)$ is easier to handle when the two
systems have the same index set and $\phi$ is the identity. Precisely,
a \emph{level map} between inverse systems
$\boldsymbol X=(X_i,p_{ii'},I)$ and $\boldsymbol Y=(Y_i,q_{ii'},I)$
over the same index set is a family of arrows $f_i:X_i\to Y_i$ of
$\mathsf C$ such that $f_ip_{ii'}=q_{ii'}f_{i'}$ for all $i\leq i'$,
that is, such that all the squares in
diagram~\eqref{diag:level-map} commute.
\begin{equation}\label{diag:level-map}
\begin{tikzcd}
X_i \arrow[d, "f_i"'] & X_{i'} \arrow[l, "p_{ii'}"'] \arrow[d, "f_{i'}"] \\
Y_i & Y_{i'} \arrow[l, "q_{ii'}"]
\end{tikzcd}
\end{equation}
Then $((f_i)_{i\in I},\mathrm{id}_I)$ is a premorphism, and we say
that the pro-morphism which it represents is \emph{given by the level
map} $(f_i)_{i\in I}$. Not every pro-morphism is given by a level
map, but every pro-morphism becomes one after the index sets have
been changed in the following way. A subset $I'$ of a directed set
$I$ is \emph{cofinal} if every element of $I$ is below some element
of $I'$. If $N$ is a directed set and $\theta:N\to I$ is an
increasing function with cofinal image, we call the inverse system
\[
 \theta^*\boldsymbol X=(X_{\theta(\nu)},p_{\theta(\nu)\theta(\nu')},N)
\]
the \emph{reindexing} of $\boldsymbol X$ along $\theta$; its terms
and bonding maps are terms and bonding maps of $\boldsymbol X$.

\begin{fact}\label{pro:level-representation}
\smallskip\noindent
Let $\boldsymbol X=(X_i,p_{ii'},I)$ and
$\boldsymbol Y=(Y_j,q_{jj'},J)$ be inverse systems in $\mathsf C$.
\begin{enumerate}
\item If $I'$ is a cofinal subset of $I$, then the restriction of
$\boldsymbol X$ to the indices in $I'$, that is, the inverse system
$(X_i,p_{ii'},I')$ formed by the terms $X_i$ with $i\in I'$ and by the
bonding maps $p_{ii'}$ with $i\leq i'$ in $I'$, is pro-isomorphic to
$\boldsymbol X$. This restriction is the reindexing
$\theta^*\boldsymbol X$ of $\boldsymbol X$ along the inclusion
$\theta:I'\to I$.
\item Every pro-morphism is given by a level map, up to reindexing;
i.e., for every pro-morphism $f:\boldsymbol X\to\boldsymbol Y$ there
are a directed set $N$, increasing functions $\theta:N\to I$ and $\eta:N\to J$
with cofinal images, isomorphisms
$\iota_{\boldsymbol X}:\boldsymbol X\to\theta^*\boldsymbol X$ and
$\iota_{\boldsymbol Y}:\boldsymbol Y\to\eta^*\boldsymbol Y$ of
$\mathsf{Pro}\text{-}\mathsf C$, and a level map
$(f'_\nu:X_{\theta(\nu)}\to Y_{\eta(\nu)})_{\nu\in N}$, such that the
pro-morphism $f'$ given by this level map satisfies
$f'\iota_{\boldsymbol X}=\iota_{\boldsymbol Y}f$, as in
diagram~\eqref{diag:level-representation}. Moreover, the $\nu$-th
coordinates of $\iota_{\boldsymbol X}$ and of $\iota_{\boldsymbol Y}$
are $[\theta(\nu),\mathrm{id}]$ and $[\eta(\nu),\mathrm{id}]$,
respectively.
\end{enumerate}
\begin{equation}\label{diag:level-representation}
\begin{tikzcd}[column sep=large]
\boldsymbol X \arrow[r, "f"] \arrow[d, "\iota_{\boldsymbol X}"', "\cong"] & \boldsymbol Y \arrow[d, "\iota_{\boldsymbol Y}", "\cong"'] \\
\theta^*\boldsymbol X \arrow[r, "f'"'] & \eta^*\boldsymbol Y
\end{tikzcd}
\qquad\qquad
\begin{tikzcd}[column sep=6.5em]
X_{\theta(\nu)} \arrow[d, "f'_\nu"'] & X_{\theta(\nu')} \arrow[l, "p_{\theta(\nu)\theta(\nu')}"'] \arrow[d, "f'_{\nu'}"] \\
Y_{\eta(\nu)} & Y_{\eta(\nu')} \arrow[l, "q_{\eta(\nu)\eta(\nu')}"]
\end{tikzcd}
\end{equation}
\end{fact}
\begin{proof}
\smallskip\noindent
Assertion (1) is \cite[Chapter~I, \S1.1, Theorem~1,
p.~8]{MardesicSegal1982}. Assertion (2) is the reindexing theorem
\cite[Chapter~I, \S1.3, Theorem~3, pp.~12--13]{MardesicSegal1982}; the
explicit form of the new systems and of the two isomorphisms is not
part of its statement, but it can be read off from its proof and from
the proof of \cite[Chapter~I, \S1.2, Theorem~2]{MardesicSegal1982},
on which it relies. Indeed, there the new systems have the terms
$X_{\theta(\nu)}$ and $Y_{\eta(\nu)}$, with the corresponding bonding
maps of $\boldsymbol X$ and of $\boldsymbol Y$, for increasing
functions $\theta$ and $\eta$ which have cofinal images, and the two
isomorphisms are represented by premorphisms all of whose coordinate
maps are identities.
\end{proof}

We shall use Fact~\ref{pro:level-representation}(2) in the following
way: in order to prove a property of a pro-morphism $f$ which is
invariant under composition with isomorphisms, such as being an
epimorphism or a regular monomorphism, we may assume that $f$ is
given by a level map. We now fix the vocabulary for onto systems. In
the following definition $\mathsf C$ is a category of graphs or of
groups, and the \emph{elements} of an object of $\mathsf C$ are the
vertices of the graph, respectively the elements of the group.

\begin{definition}\label{def:onto-systems}
\smallskip\noindent
Let $\boldsymbol X=(X_i,p_{ii'},I)$ be an inverse system in
$\mathsf C$. A \emph{thread} of $\boldsymbol X$ is a family
$(x_i)_{i\in I}$, where $x_i$ is an element of $X_i$, such that
$p_{ii'}(x_{i'})=x_i$ whenever $i\leq i'$. The set of threads is
denoted by $\varprojlim_iX_i$, and the maps
$\pi_i:\varprojlim_{i'}X_{i'}\to X_i$ sending a thread to its
$i$-th entry are the \emph{limit projections} of $\boldsymbol X$. The
system $\boldsymbol X$ is \emph{onto} if all its bonding maps are
onto, and \emph{limit-onto} if all its limit projections are onto,
that is, if every element of every term is an entry of some thread;
for graphs, onto always refers to vertices. We write
$\mathsf{Pro}^{\circ}\text{-}\mathsf C$ for
the full subcategory of $\mathsf{Pro}\text{-}\mathsf C$ whose objects
are the limit-onto inverse systems, and
$\mathsf{Tow}^{\circ}\text{-}\mathsf C$ for the full subcategory
whose objects are the onto towers.
\end{definition}

These notions are compatible with reindexing: if $\boldsymbol X$ is
onto, or limit-onto, then so is every reindexing
$\theta^*\boldsymbol X$, because its bonding maps are bonding maps of
$\boldsymbol X$ and because every thread $(x_i)_{i\in I}$ of
$\boldsymbol X$ gives the thread $(x_{\theta(\nu)})_{\nu\in N}$ of
$\theta^*\boldsymbol X$.

\begin{lemma}\label{lem:onto-limit-onto}
\smallskip\noindent
Every limit-onto inverse system is onto. Conversely, an onto inverse
system $\boldsymbol X=(X_i,p_{ii'},I)$ is limit-onto if $I$ has a
countable cofinal subset, in particular if $\boldsymbol X$ is a
tower, and also if every $X_i$ has finitely many elements. Hence
$\mathsf{Tow}^{\circ}\text{-}\mathsf C$ is a full subcategory of
$\mathsf{Pro}^{\circ}\text{-}\mathsf C$.
\end{lemma}
\begin{proof}
\smallskip\noindent
Let $i\leq i'$. Since $\pi_i=p_{ii'}\pi_{i'}$, if $\pi_i$ is onto
then so is $p_{ii'}$. This proves the first assertion. Conversely,
suppose that all the bonding maps are onto, and fix $i_0\in I$ and
an element $a$ of $X_{i_0}$; we have to find a thread whose
$i_0$-th entry is $a$. If $I$ has a countable cofinal subset, choose
a cofinal sequence $i_0\leq i_1\leq\cdots$ in $I$ and, recursively,
elements $a_n\in X_{i_n}$ with $a_0=a$ and
$p_{i_{n-1}i_n}(a_n)=a_{n-1}$; then the elements $x_i=p_{ii_n}(a_n)$,
where $n$ is any index with $i\leq i_n$, do not depend on $n$ and
form the required thread. If every $X_i$ is finite, give each $X_i$
the discrete topology, so that the product $\prod_{i\in I}X_i$ is
compact. For a finite subset $E$ of $I$ containing $i_0$, the set
$C_E$ of all families $(x_i)_{i\in I}$ in the product such that
$x_{i_0}=a$ and $p_{ii'}(x_{i'})=x_i$ for all $i\leq i'$ in $E$ is
closed, and it is nonempty, because $E$ has an upper bound and the
bonding maps are onto. Since $C_{E\cup E'}\subseteq C_E\cap C_{E'}$,
by compactness the intersection of all the sets $C_E$ is nonempty,
and each of its points is a thread whose $i_0$-th entry is $a$.
\end{proof}

\begin{remark}\label{top:uncountable-index-obstruction}
\smallskip\noindent
Over an arbitrary directed set an onto inverse system need not be
limit-onto. Indeed, there is an onto inverse system of nonempty
countable sets, indexed by $\omega_1$, which has no thread at all, and
the free groups on these sets, with the homomorphisms induced by the
bonding maps, form an onto inverse system of nontrivial countable
groups, indexed by $\omega_1$, whose inverse limit is trivial; see
\cite{HigmanStone1954} and
\cite[Theorem~2 and Corollary~8]{Bergman2011}.
\end{remark}

\subsection{Topological groups, prodiscrete groups and procountable groups}\label{subsec:top-prelim}

A \emph{topological group} is a group equipped with a topology for
which the multiplication and the inversion are continuous. We denote
by $\mathsf{TopGroups}$ the category whose objects are the
topological groups and whose arrows are the continuous homomorphisms;
its isomorphisms are the \emph{topological isomorphisms}, that is,
the group isomorphisms which are homeomorphisms. For topological
groups $G,H$ we write $\operatorname{Hom}_{\rm cont}(G,H)$ for the
set of continuous homomorphisms from $G$ to $H$. The closure of a
subset $S$ is denoted by $\overline S$. A continuous homomorphism
$u:G\to H$ has \emph{dense image} if $\overline{u(G)}=H$. It is a
\emph{topological embedding} if it is injective and is a
homeomorphism from $G$ onto its image $u(G)$, with the topology
induced by $H$, and it is a \emph{closed topological embedding} if,
in addition, $u(G)$ is closed in $H$.

Let $\boldsymbol G=(G_i,p_{ii'},I)$ be an inverse system of groups.
Its threads form a subgroup $\varprojlim_iG_i$ of the product
$\prod_{i\in I}G_i$. We always give every term $G_i$ the discrete
topology, the product the product topology, and $\varprojlim_iG_i$
the induced topology; we call this topological group the
\emph{inverse limit} of $\boldsymbol G$. It is a Hausdorff
topological group, and it is closed in the product, because each of
the conditions $p_{ii'}(x_{i'})=x_i$ which define it involves two
coordinates only. Its topology is described by the limit projections
$\pi_i:\varprojlim_{i'}G_{i'}\to G_i$ as follows. A basic open set of
the product prescribes the entries of a family at finitely many
indices $i_1,\ldots,i_r$; if $k$ is an upper bound of these indices,
then the entry of a thread at $k$ determines its entries at
$i_1,\ldots,i_r$. Hence
\begin{equation}\label{eq:limit-topology}
 \text{the sets }\pi_k^{-1}(y),\text{ for }k\in I\text{ and }y\in G_k,
 \text{ form a basis of }\varprojlim\nolimits_iG_i,
\end{equation}
and the kernels of the limit projections are open normal subgroups
which form a neighbourhood basis of the identity. The inverse limit
is a functor from $\mathsf{Pro}\text{-}\mathsf{Groups}$ to
$\mathsf{TopGroups}$ \cite[Chapter~I, \S5.1]{MardesicSegal1982}: if a
pro-morphism $f$ from $\boldsymbol G$ to
$\boldsymbol H=(H_j,q_{jj'},J)$ is represented by the premorphism
$(\bar f,\phi)$, then
\begin{equation}\label{eq:limit-of-promorphism}
 \varprojlim f:\varprojlim\nolimits_iG_i\longrightarrow
 \varprojlim\nolimits_jH_j,\qquad
 (g_i)_{i\in I}\longmapsto(f_j(g_{\phi(j)}))_{j\in J},
\end{equation}
is a continuous homomorphism which does not depend on the
representative. In terms of the limit projections $\pi_i$ of
$\boldsymbol G$ and $\rho_j$ of $\boldsymbol H$, it is the unique map
such that $\rho_j\circ\varprojlim f=f_j\pi_{\phi(j)}$ for every
$j\in J$.

A topological group is \emph{prodiscrete} if it is topologically
isomorphic to the inverse limit of an inverse system of groups; the
index set and the terms may have any cardinality. It is
\emph{profinite} if the terms can be taken to be finite, and it is
\emph{procountable} if it is topologically isomorphic to the inverse
limit of a tower of countable groups. Recall that a \emph{tower} is an
inverse system indexed by $\mathbb N$ with its usual order, so its
bonding maps are determined by the maps $G_{n+1}\to G_n$.
We write $\mathsf{PDGroups}$
for the full subcategory of $\mathsf{TopGroups}$ whose objects are
the prodiscrete groups, and $\mathsf{PCGroups}$ for the full
subcategory whose objects are the procountable groups. Thus the
arrows of both categories are all the continuous homomorphisms
between their objects. Groups with a neighbourhood basis of the
identity consisting of open normal subgroups, such as the prodiscrete
groups, are called balanced non-Archimedean groups in
\cite{MegrelishviliShlossberg2013}, to which we refer for background.

\begin{prop}\label{top:prodiscrete-characterization}
\smallskip\noindent
A topological group is prodiscrete if and only if it is topologically
isomorphic to a closed subgroup of a product of discrete groups.
Moreover, the compact prodiscrete groups are precisely the profinite
groups, and the Polish prodiscrete groups are precisely the
procountable groups.
\end{prop}
\begin{proof}
\smallskip\noindent
We have seen that an inverse limit is a closed subgroup of the
product of its terms, which are discrete. Conversely, let $G$ be a
closed subgroup of a product $\prod_{s\in S}D_s$ of discrete groups.
For a finite subset $E$ of $S$, let $G_E$ be the image of $G$ under
the projection to $\prod_{s\in E}D_s$. The discrete groups $G_E$,
with the homomorphisms $G_{E'}\to G_E$ induced by the projections
for $E\subseteq E'$, form an inverse system indexed by the finite
subsets of $S$. The homomorphism from $G$ to the inverse limit of
this system which sends an element to the family of its restrictions
to the finite subsets of $S$ is a topological embedding, since in
both groups a basic open set prescribes finitely many coordinates.
It is onto: a thread of the system is the family of the restrictions
of a unique element $x$ of the product, and every neighbourhood of
$x$ meets $G$, so that $x\in G$ because $G$ is closed.

\smallskip\noindent
Let now $G$ be the inverse limit of an inverse system
$(G_i,p_{ii'},I)$ of groups, with limit projections $\pi_i$.
Replacing every $G_i$ by $\pi_i(G)$ changes neither the group $G$ nor
its topology, so that we may assume that every $\pi_i$ is onto. If
$G$ is compact, each discrete group $G_i=\pi_i(G)$ is compact and
hence finite, so $G$ is profinite. Conversely, an inverse limit of
finite discrete groups is compact, as a closed subspace of a compact
product.

\smallskip\noindent
Suppose now that $G$ is Polish. Each $G_i$ is countable, since the
cosets of the open subgroup $\ker\pi_i$ are pairwise disjoint
nonempty open subsets of a separable space.
By~\eqref{eq:limit-topology} the subgroups $\ker\pi_i$ form a
neighbourhood basis of the identity; since $G$ is first countable
and $I$ is directed, there is a sequence $i_0\leq i_1\leq\cdots$ in
$I$ such that the subgroups $\ker\pi_{i_n}$ still form a
neighbourhood basis of the identity. Let $\theta$ be the continuous
homomorphism from $G$ to the inverse limit of the tower of countable
groups $(G_{i_n})_{n\in\mathbb N}$ which sends $x$ to
$(\pi_{i_n}(x))_{n\in\mathbb N}$. It is injective, because $G$ is
Hausdorff, and it is a homeomorphism onto its image. To see that it
is onto, let $(y_n)_{n\in\mathbb N}$ be a thread of the tower, and
choose $g_n\in G$ with $\pi_{i_n}(g_n)=y_n$. For $i\in I$ put
$x_i=\pi_i(g_n)$, where $n$ is any index with
$\ker\pi_{i_n}\subseteq\ker\pi_i$; this does not depend on $n$,
because $g_m^{-1}g_n\in\ker\pi_{i_n}$ for $m\geq n$. Then
$(x_i)_{i\in I}$ is a thread, that is, an element $x$ of $G$, and
$\theta(x)=(y_n)_{n\in\mathbb N}$. Hence $G$ is procountable.
Conversely, the inverse limit of a tower of countable discrete groups
is a closed subspace of a countable product of countable discrete
spaces, hence it is Polish.
\end{proof}

We can now prove Proposition~\ref{intro:realization}.

\begin{proof}[Proof of Proposition~\ref{intro:realization}]
\smallskip\noindent
We first prove that the inverse limit functor from
$\mathsf{Pro}^{\circ}\text{-}\mathsf{Groups}$ to $\mathsf{PDGroups}$
is an equivalence of categories. For full faithfulness, we first
describe maps into a single discrete group (Step~1), then assemble
the coordinate maps to treat any target system (Step~2). In Step~3
we prove essential surjectivity and obtain the restricted equivalence
for procountable groups. In Step~4 we characterize the pro-morphisms
whose inverse limits have dense image.

\smallskip\noindent
Fix limit-onto inverse systems $\boldsymbol G=(G_i,p_{ii'},I)$ and
$\boldsymbol H=(H_j,q_{jj'},J)$. Write $G$ and $H$ for their
inverse limits, and $\pi_i:G\to G_i$ and $\rho_j:H\to H_j$ for
their limit projections, which are surjective by assumption.

\smallskip\noindent
\underline{\emph{Step 1: a discrete target}.} Let $B$ be a discrete group. We
claim that the map $[i,a]\mapsto a\pi_i$ is a bijection from the set
of pro-morphisms $\boldsymbol G\to cB$ onto
$\operatorname{Hom}_{\rm cont}(G,B)$. Let $a:G_i\to B$ and
$a':G_{i'}\to B$ be homomorphisms, and let $k\geq i,i'$. Since
$\pi_i=p_{ik}\pi_k$ and $\pi_{i'}=p_{i'k}\pi_k$, and since $\pi_k$ is
surjective,
\[
 a\pi_i=a'\pi_{i'}
 \quad\Longleftrightarrow\quad
 ap_{ik}\pi_k=a'p_{i'k}\pi_k
 \quad\Longleftrightarrow\quad
 ap_{ik}=a'p_{i'k}.
\]
By~\eqref{eq:single-target-pro-map} this shows that the map is well
defined and injective. To see that it is surjective, let $v:G\to B$
be a continuous homomorphism. As $B$ is discrete, the kernel of $v$
is open, and hence it contains the kernel of $\pi_i$ for some
$i\in I$. Since $\pi_i$ is surjective, it follows that $v=a\pi_i$ for
a unique homomorphism $a:G_i\to B$, namely the one which sends
$\pi_i(x)$ to $v(x)$.

\smallskip\noindent
\underline{\emph{Step 2: full faithfulness}.} A continuous homomorphism $u:G\to H$
is determined by the continuous homomorphisms $\rho_ju:G\to H_j$,
which satisfy $q_{jj'}\rho_{j'}u=\rho_ju$ for $j\leq j'$; conversely,
every family of continuous homomorphisms $v_j:G\to H_j$ such that
$q_{jj'}v_{j'}=v_j$ for all $j\leq j'$ defines the continuous
homomorphism $x\mapsto(v_j(x))_{j\in J}$ from $G$ to $H$. On the
other hand, by Lemma~\ref{lem:pro-hom} a pro-morphism
$f:\boldsymbol G\to\boldsymbol H$ is determined by its coordinates
$\mathrm{pr}_jf:\boldsymbol G\to cH_j$, and the families of
coordinates are exactly the families $(u_j)_{j\in J}$ with
$q_{jj'}u_{j'}=u_j$ for all $j\leq j'$. The bijections of Step~1, for
$B=H_j$ and $j\in J$, match these two descriptions, since they
commute with composition with $q_{jj'}$ by~\eqref{eq:postcompose}.
Hence they induce a bijection from the set of pro-morphisms
$\boldsymbol G\to\boldsymbol H$ onto
$\operatorname{Hom}_{\rm cont}(G,H)$. If $f$ is represented by
$(\bar f,\phi)$, then $\mathrm{pr}_jf=[\phi(j),f_j]$
by~\eqref{eq:coordinate}, which Step~1 sends to $f_j\pi_{\phi(j)}$;
by~\eqref{eq:limit-of-promorphism} the resulting continuous
homomorphism is $\varprojlim f$. This proves that the functor is
fully faithful.

\smallskip\noindent
\underline{\emph{Step 3: essential surjectivity}.} Given a
prodiscrete group $L$, we must exhibit a limit-onto system whose
inverse limit is topologically isomorphic to $L$. By definition we
may identify $L$ with the inverse limit of some system
$(L_i,r_{ii'},I)$ of discrete groups. Its limit projections
$\lambda_i:L\to L_i$ need not be onto. Put $K_i=\lambda_i(L)$
and restrict $r_{ii'}$ to $K_{i'}\to K_i$. These maps are onto
because $\lambda_i=r_{ii'}\lambda_{i'}$. Every thread of the original
system has its $i$-th entry in $K_i$, and every thread of the
restricted system is a thread of the original one. The two limits
also have the same topology, since prescribing a coordinate gives
the same basic open sets in both. The limit projections of the new
system are precisely the maps $\lambda_i:L\to K_i$, which are onto
by construction. This proves essential surjectivity and, together
with Step~2, the first equivalence.

\smallskip\noindent
If $L$ is procountable, we can start with a tower of countable groups,
and the restricted system is again a tower of countable groups, now
with onto bonding maps. Conversely, the limit of such a tower is
procountable by definition. Every onto tower is limit-onto by
Lemma~\ref{lem:onto-limit-onto}, so Step~2 also gives full
faithfulness on the full subcategory of onto towers of countable
groups. This proves the equivalence with $\mathsf{PCGroups}$.

\smallskip\noindent
\underline{\emph{Step 4: dense image}.} Let
$f:\boldsymbol G\to\boldsymbol H$ be represented by
$(\bar f,\phi)$, and let $u=\varprojlim f:G\to H$, so that
$\rho_ju=f_j\pi_{\phi(j)}$ for every $j\in J$, as observed
after~\eqref{eq:limit-of-promorphism}. Since $\pi_{\phi(j)}$ is
surjective, this gives
\begin{equation}\label{eq:image-coordinates}
\rho_j(u(G))=f_j\big(\pi_{\phi(j)}(G)\big)=f_j(G_{\phi(j)})
\qquad\text{for every }j\in J.
\end{equation}
By~\eqref{eq:limit-topology}, the sets $\rho_j^{-1}(y)$, for $j\in J$
and $y\in H_j$, form a basis of $H$, and each of them is nonempty since
$\rho_j$ is surjective. Now $u(G)$ is dense in $H$ if and only if it
meets every nonempty basic open set, and for $j\in J$ and $y\in H_j$ we have
\[
u(G)\cap\rho_j^{-1}(y)\neq\emptyset\iff y\in\rho_j(u(G)).
\]
Hence $u(G)$ is dense in $H$ if and only if $\rho_j(u(G))=H_j$ for
every $j\in J$, that is, by~\eqref{eq:image-coordinates}, if and only
if every coordinate map $f_j$ is surjective.
\end{proof}

\section{The main group theoretic construction}\label{sec:anthony}

\subsection{Small cancellation and small overlapping in graphs}

Our construction will be based on a well-known tool in geometric group theory, namely \emph{small cancellation theory}. In this first subsection, we record some definitions and preliminary statements that will be used in the next two subsections. 

\begin{definition}
Let $\lambda \in (0,1)$ be a real number. A \emph{$C'(\lambda)$ small cancellation graph} is a connected graph in which, for any two distinct isometrically embedded cycles $C_1$ and $C_2$, the inequality $\mathrm{length}(C_1 \cap C_2) < \lambda \min( |C_1|, |C_2|)$ holds. 
\end{definition}

The main tool in the study of small cancellation graphs is Theorem~\ref{thm:DiscSmallCancellation}, which requires the following definition before being stated. 

\begin{definition}
Let $\Gamma$ be a graph and $\gamma$ a loop. 
\begin{enumerate}
	\item A \emph{spur} is a backtrack along $\gamma$.
	\item A \emph{shell} is a subsegment $\sigma \subset \gamma$ for which there exist $\leq 3$ paths $\alpha_1, \ldots, \alpha_r$ such that $C:= \sigma \cup \alpha_1 \cup \cdots \cup \alpha_r$ defines an isometrically embedded cycle and each $\alpha_i$ is an intersection between $C$ and another isometrically embedded cycle. 
\end{enumerate}
\end{definition}

A key observation is that, given a shell in a $C'(\lambda)$ small cancellation graph, if $\lambda \leq 1/6$ then our shell is longer than half of the length of the isometrically embedded cycle it delimits. The next theorem tells us that typical loops contain shells. (It is worth mentioning that the theorem, as stated, can actually be strengthened. Indeed, it can be shown that loops with exactly two shells or spurs have a very specific structure, namely they are boundaries of \emph{ladders}. However, since we do not need this stronger statement here, we avoid introducing additional terminology and keep a weaker version of the theorem.)

\begin{thm}\label{thm:DiscSmallCancellation}
Let $\Gamma$ be a $C'(1/6)$ small cancellation graph. Every loop in $\Gamma$ either is reduced to a single vertex, or is a convex cycle, or contains at least two spurs or shells without common edges.
\end{thm}

\begin{proof}
This is an immediate consequence of \cite[Theorem~9.4]{MR1888425}, applied to a minimal disc diagram bounded by our loop in the $2$-complex obtained from $\Gamma$ by filling isometrically embedded cycles with discs. (Distinct spurs and shells of a disc diagram have no common edge in its boundary path.) 
\end{proof}

Next, let us state and prove a useful criterion in order to verify that a given graph is a small cancellation graph. In its statement, we say that a collection $\mathrm{Cy}$ of cycles verifies the condition $C'(\lambda)$ if every path contained in two distinct cycles $C_1,C_2 \in \mathrm{Cy}$ has length $< \lambda \min(|C_1|,|C_2|)$.

\begin{thm}\label{thm:CriterionSmallCan}
Let $\Gamma$ be a connected graph, $\lambda \in (0,1/8]$ a number, and $\mathrm{Cy}$ a collection of cycles. Assume that:
\begin{enumerate}
	\item filling the cycles given by $\mathrm{Cy}$ with discs makes $\Gamma$ simply connected;
	\item the cycles in $\mathrm{Cy}$ verify the condition $C'(\lambda)$. 
\end{enumerate}
Then, $\Gamma$ is $C'(\lambda)$. Moreover, $\mathrm{Cy}$ coincides with the collection of isometrically embedded (or equivalently, convex) cycles of $\Gamma$. 
\end{thm}

\begin{proof}
Let $\mathrm{c}\Gamma$ denote the $2$-complex obtained from $\Gamma$ by filling the cycles given by $\mathrm{Cy}$ with discs. The fact that the cycles in $\mathrm{Cy}$ coincide with the isometrically embedded (or equivalently, convex) cycles of $\Gamma$ is an easy application of \cite[Theorem~9.4]{MR1888425} applied to disc diagrams in $\mathrm{c}\Gamma$. 

\smallskip \noindent
Indeed, it shows that every loop of positive length that does not bound a $2$-cell must have at least two spurs or shells in $\mathrm{c}\Gamma$, without common edges. Therefore, every isometrically embedded cycle in $\Gamma$ must bound a $2$-cell in $\mathrm{c}\Gamma$. (Indeed, such a cycle has no spur, and a shell in it is longer than half of the corresponding $2$-cell, hence it is not a geodesic and so it is longer than half of the cycle; this cannot happen for two shells without common edges.) Conversely, in order to justify that the boundary of any $2$-cell $C$ is convex in $\Gamma$, assume for contradiction that there exist two vertices $x,y \in V(C)$ that are connected by some geodesic $\gamma$ not entirely contained in $C$. Let $\alpha$ denote the shortest path connecting $x$ and $y$ in $C$. Up to replacing $x$ and $y$ with closer vertices of $C$, we can assume that $\gamma$ and $\alpha$ only meet at their endpoints. Notice that $\alpha \cup \gamma$ does not contain a spur. It cannot be the boundary of a $2$-cell $Q$ either since otherwise, due to the fact that $\alpha = C \cap Q$ must have length $< |Q|/2$ as a consequence of the condition $C'(\lambda)$, $\gamma$ would be longer than $\alpha$ which is impossible since $\gamma$ is a geodesic.

\smallskip \noindent
\begin{minipage}{0.3\linewidth}
\includegraphics[width=0.95\linewidth]{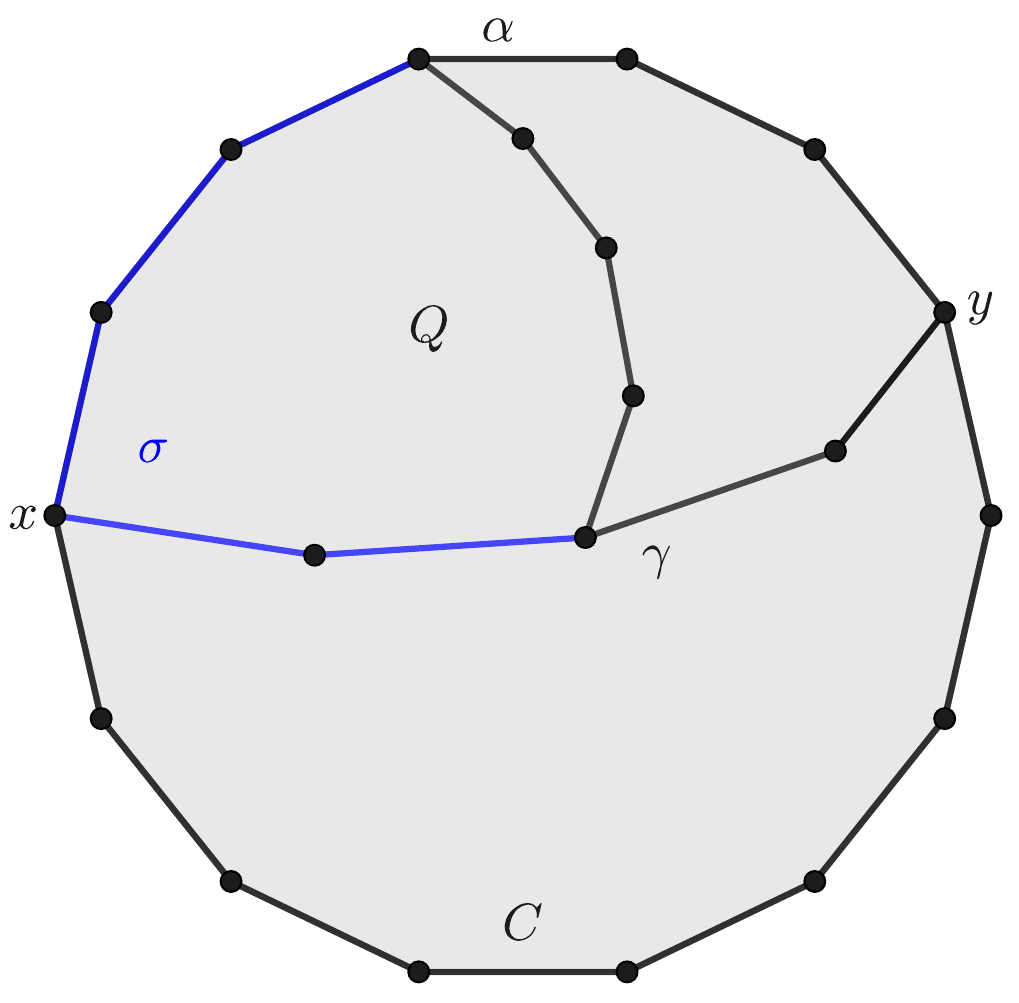}
\inlinecaption{}\label{fig:Convex}
\end{minipage}
\begin{minipage}{0.68\linewidth}
Thus, applying \cite[Theorem~9.4]{MR1888425} again, we know that $\alpha \cup \gamma$ has to contain a shell, say $\sigma$, bounded by some $2$-cell $Q$ (see Figure~\ref{fig:Convex}). Since $\sigma$ cannot be contained entirely in $\alpha$ or in $\gamma$, it overlaps both $\alpha$ and $\gamma$. Moreover, we can assume that $\sigma \cap \alpha$ and $\sigma \cap \gamma$ are connected: indeed, $\alpha \cup \gamma$ contains two shells without common edges, and if one of them contained $\alpha$ or $\gamma$, then the other one would be contained in $\gamma$ or in $\alpha$. Notice that, as a consequence of the condition $C'(\lambda)$, the length of $\sigma \cap \alpha$ is $<\lambda |Q|$ and the length of $\sigma$ is $>(1-3\lambda)|Q|$. Thus, the path $\beta:= (\sigma \cap \alpha) \cup (Q \backslash \sigma)$, which has the same endpoints as $\sigma \cap \gamma$, satisfies $$\begin{array}{lcl} \mathrm{length}(\beta) & = & \mathrm{length}(\sigma \cap \alpha) + \left( |Q| - \mathrm{length}(\sigma) \right) \\ \\ & < & 4 \lambda |Q| \leq |Q|/2, \end{array}$$
\end{minipage}

\smallskip \noindent
whereas $\sigma \cap \gamma$ has length $>(1-4\lambda)|Q| \geq |Q|/2$. This contradicts the fact that $\gamma$ is a geodesic, since it is possible to find a shorter path by bypassing the $2$-cell $Q$. This proves our claim. 

\smallskip \noindent
Then, because cycles in $\mathrm{Cy}$ verify the condition $C'(\lambda)$, and because the intersection of two distinct convex cycles is connected, it follows that $\Gamma$ is $C'(\lambda)$. 
\end{proof}

For the study of small cancellation free products, introduced in the next subsection, we introduce a generalisation of small cancellation graphs, which we call \emph{small overlapping graphs}. Our motivation is to allow triangles in our graphs while keeping all the good properties of small cancellation graphs. 

\begin{definition}\label{def:SmallOverlap}
Let $\lambda \in (0,1)$ be a real number. An \emph{$O'(\lambda)$ small overlapping graph} $\Gamma$ is a connected graph such that:
\begin{enumerate}
	\item $\Gamma$ is \emph{diamond-free}, i.e.\ $\Gamma$ does not contain an induced copy of $K_4^-$;
	\item for any two distinct isometrically embedded cycles $C_1$ and $C_2$ of length $\geq 4$, the inequality $|C_1 \cap C_2| < \lambda \min( |C_1|, |C_2|)$ holds. 
\end{enumerate} 
Here, $|C_1 \cap C_2|$ denotes the number of common vertices of $C_1$ and $C_2$, counted with weights: a common vertex $x$ has weight $m_x/2$, where $m_x \in \{0,1,2\}$ is the number of maximal cliques of $\Gamma$ that contain both an edge of $C_1$ and an edge of $C_2$ incident to $x$.
\end{definition}

In the sequel, we will refer to a \emph{long cycle} as a cycle of length $\geq 4$. Our goal with the next theorem will be to justify that long isometrically embedded cycles in small overlapping graphs behave like isometrically embedded cycles in small cancellation graphs. We start by introducing some terminology. 

\begin{definition}
Let $\Gamma$ be a graph, $\lambda$ a number, and $\gamma$ a loop. 
\begin{enumerate}
	\item A \emph{spike} is two consecutive edges of $\gamma$ that span a triangle in $\Gamma$.
	\item A \emph{$\lambda$-bud} is a subsegment $\sigma \subset \gamma$ contained in $C \cap \gamma$ for some isometrically embedded long cycle $C$ with $|\sigma| > (1-3 \lambda) |C|$. 
\end{enumerate}
\end{definition}

Our key tool in the study of small overlapping graphs is the following analogue of Theorem~\ref{thm:DiscSmallCancellation}. 

\begin{thm}\label{thm:OverlappingSpurShell}
Let $\Gamma$ be an $O'(\lambda)$ small overlapping graph with $\lambda \leq 1/6$. Every loop in $\Gamma$ either is reduced to a single vertex, or is a convex cycle, or contains at least two spurs or spikes or $\lambda$-buds, where distinct $\lambda$-buds have no common edge.
\end{thm}

We will deduce Theorem~\ref{thm:OverlappingSpurShell} from Theorem~\ref{thm:DiscSmallCancellation}. For this, define the \emph{clique-graph} $\mathrm{c}\Gamma$ of a given graph $\Gamma$ as the graph whose vertex-set is $V(\Gamma) \sqcup \{ \text{maximal cliques of } \Gamma\}$ and whose edges connect a vertex $x$ and a maximal clique $C$ whenever $x \in V(C)$. 

\begin{prop}\label{prop:CliqueSmallCancel}
The clique-graph of an $O'(\lambda)$ small overlapping graph is a $C'(\lambda)$ small cancellation graph. 
\end{prop}

\begin{proof}
First of all, notice that, due to the fact that $\Gamma$ is diamond-free, every edge of $\Gamma$ belongs to a unique maximal clique. As a consequence, every path $\pi = (x_1, \ldots, x_n)$ in $\Gamma$ gives rise to a uniquely defined path $\mathrm{c}\pi := (x_1,C_1, \ldots, x_{n-1}, C_{n-1}, x_n)$ in $\mathrm{c}\Gamma$ where each $C_i$ denotes the unique maximal clique of $\Gamma$ containing the edge $\{x_i,x_{i+1}\}$. 

\begin{claim}\label{claim:IsomEmbIncX}
For every isometrically embedded cycle $\gamma$ in $\mathrm{c}\Gamma$, there exists an isometrically embedded cycle $\alpha$ in $\Gamma$ such that $\gamma = \mathrm{c}\alpha$.
\end{claim}

\smallskip\noindent
We can describe $\gamma$ as a sequence $(x_0,C_0, \ldots,x_{n-1},C_{n-1})$ where $x_0, \ldots, x_{n-1}$ are vertices of $\Gamma$ and $C_0, \ldots, C_{n-1}$ maximal cliques of $\Gamma$. Notice that $\alpha:= (x_0, \ldots, x_{n-1})$ defines a path in $\Gamma$ and that $\gamma$ coincides with $\mathrm{c} \alpha$. Since the obvious map $\Gamma \to \mathrm{c}\Gamma$ clearly multiplies distance by $2$, the fact that $\gamma$ is isometrically embedded in $\mathrm{c}\Gamma$ implies that $\alpha$ must be isometrically embedded in $\Gamma$. This proves Claim~\ref{claim:IsomEmbIncX}.

\smallskip\noindent
Let $\gamma_1$ and $\gamma_2$ be two distinct isometrically embedded cycles in $\mathrm{c}\Gamma$. According to Claim~\ref{claim:IsomEmbIncX}, we can write $\gamma_1= \mathrm{c}\alpha_1$ and $\gamma_2= \mathrm{c}\alpha_2$ for two isometrically embedded cycles $\alpha_1$ and $\alpha_2$ in $\Gamma$. Let $A_1, \ldots, A_k$ denote the connected components of $\alpha_1 \cap \alpha_2$. An edge in $\mathrm{c}\alpha_1 \cap \mathrm{c}\alpha_2$ corresponds to a pair $(x,Q)$ where $x \in V(\alpha_1 \cap \alpha_2)$ is a vertex and where $Q$ is a maximal clique containing $x$ and some edges of $\alpha_1$ and $\alpha_2$. Thus, counting the vertices with weights as in Definition~\ref{def:SmallOverlap}, we have
$$\begin{array}{lcl} \mathrm{length}(\mathrm{c}\alpha_1 \cap \mathrm{c}\alpha_2) & \leq & \displaystyle 2 \sum\limits_{i=1}^k |A_i| = 2 |\alpha_1 \cap \alpha_2| \\ \\ & < &  2 \lambda \min( |\alpha_1|, |\alpha_2|) = \lambda \min( | \mathrm{c}\alpha_1|, |\mathrm{c}\alpha_2|). \end{array}$$
Thus, our isometrically embedded cycles in $\mathrm{c}\Gamma$ satisfy the condition $C'(\lambda)$, as desired.  
\end{proof}

\begin{proof}[Proof of Theorem~\ref{thm:OverlappingSpurShell}.]
Let $\gamma$ be a loop in $\Gamma$, which we write as $(x_0, \ldots, x_n)$. According to Proposition~\ref{prop:CliqueSmallCancel}, the clique-graph $\mathrm{c}\Gamma$ is $C'(\lambda)$, so we can apply Theorem~\ref{thm:DiscSmallCancellation} to the loop 
$$\mathrm{c}\gamma= (x_0, Q_0, x_1,Q_1, \ldots, x_{n-1},Q_{n-1},x_n)$$
in $\mathrm{c}\Gamma$, where each $Q_i$ denotes the unique maximal clique containing both $x_i$ and $x_{i+1}$. So we know that $\mathrm{c}\gamma$ either is a single vertex, or is a convex cycle, or contains $\geq 2$ spurs or shells. Clearly, if $\mathrm{c}\gamma$ is a single vertex, then so is $\gamma$. And, if $\mathrm{c}\gamma$ is a convex cycle, then, because the canonical map $\Gamma \to \mathrm{c}\Gamma$ defined by $x \mapsto \{x\}$ multiplies distances by $2$, $\gamma$ must be a convex cycle as well. So we can assume that $\mathrm{c}\gamma$ contains $\geq 2$ spurs or shells. In order to conclude the proof of our theorem, it then suffices to verify that a spur in $\mathrm{c}\gamma$ corresponds to a spur or a spike in $\gamma$ and that a shell in $\mathrm{c}\gamma$ corresponds to a $\lambda$-bud in $\gamma$.

\smallskip\noindent
If $\mathrm{c}\gamma$ contains a spur, then there is an index $i$ such that $Q_i=Q_{i+1}$. This amounts to saying that $x_i,x_{i+1},x_{i+2}$ all belong to the same maximal clique, namely $Q_i=Q_{i+1}$. Thus, $x_i$ and $x_{i+2}$ are equal or adjacent, producing a spur or a spike in $\gamma$ respectively. Next, assume that $\mathrm{c}\gamma$ contains a shell $\sigma$. In other words, there exist $\leq 3$ paths $\alpha_1, \ldots, \alpha_r$ such that $C:= \sigma \cup \alpha_1 \cup \cdots \cup \alpha_r$ defines an isometrically embedded cycle and each $\alpha_i$ is an intersection between $C$ and another isometrically embedded cycle. We can describe $C$ as $\mathrm{c}K$ for some cycle $K$ in $\Gamma$. Because the canonical embedding $\Gamma \to \mathrm{c}\Gamma$ multiplies distances by $2$, $K$ must be isometrically embedded. 
\begin{figure}[h!]
\begin{center}
\includegraphics[width=0.7\linewidth]{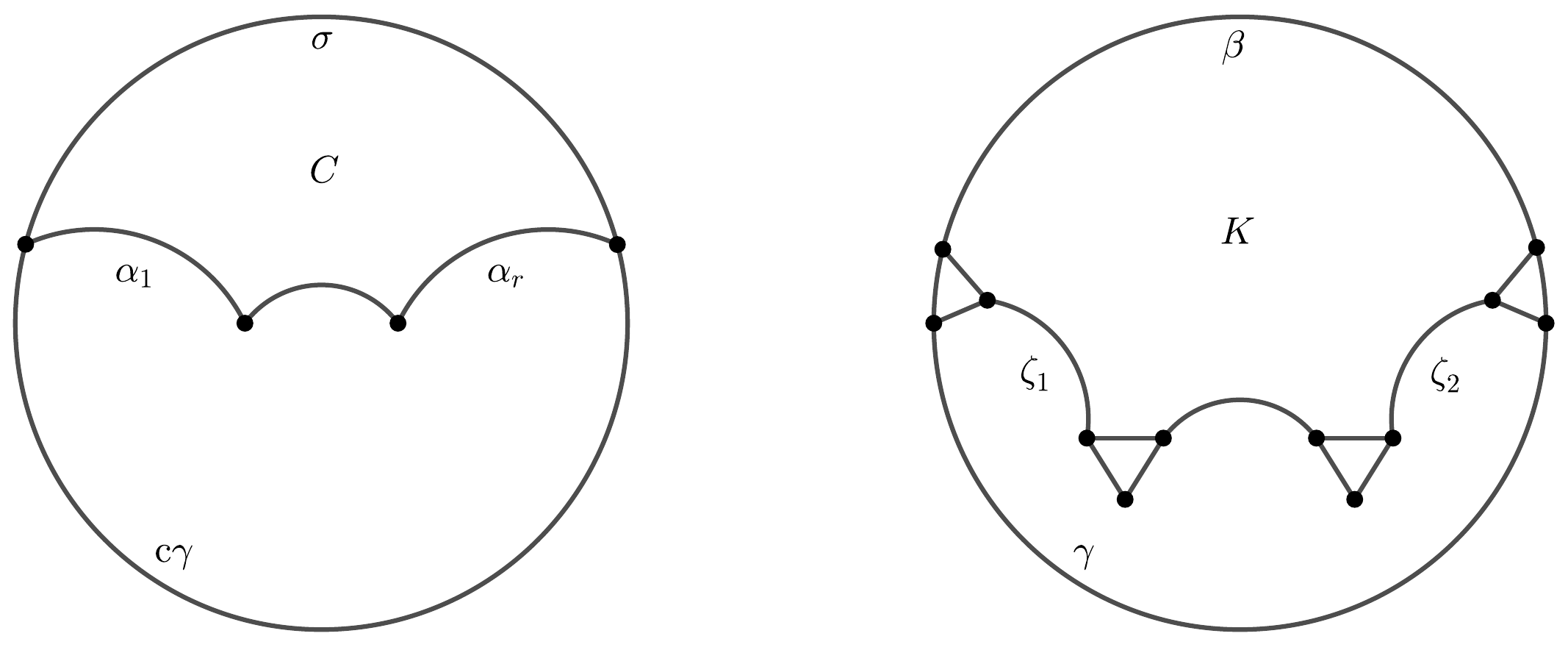}
\caption{Configuration from the proof of Theorem~\ref{thm:OverlappingSpurShell}.}
\label{CancelOver}
\end{center}
\end{figure}

\noindent
We can decompose $K$ as a union of subsegments $\beta \cup \zeta_1 \cup \cdots \cup \zeta_r$ such that $\mathrm{c}\beta \subset \sigma$, $\mathrm{c}\zeta_i \subset \alpha_i$ for each $i$, and the last and first endpoints of two (cyclically) consecutive subsegments in this decomposition are either equal or adjacent. See Figure~\ref{CancelOver}. We have
$$|K|=|C|/2 \text{ and } |\mathrm{length}(\sigma)- 2 \mathrm{length}(\beta)| \leq 2,$$
hence $2 \mathrm{length}(\beta) \geq \mathrm{length}(\sigma)-2$. But, as a consequence of the condition $C'(\lambda)$ satisfied by $\mathrm{c}\Gamma$, we know that
$$|C| = \mathrm{length}(\sigma) + \sum\limits_{i=1}^r \mathrm{length}(\alpha_i) < \mathrm{length}(\sigma) +3 \lambda |C|,$$
hence $\mathrm{length}(\sigma) > (1- 3 \lambda) |C|$. Therefore, we have
$$2 \mathrm{length}(\beta) > (1- 3 \lambda) |C| -2 = 2(1- 3 \lambda) |K|-2,$$
hence $|\beta| > (1- 3 \lambda)|K|$, proving that $\beta$ is a $\lambda$-bud, as desired. Finally, since distinct shells of $\mathrm{c}\gamma$ have no common edge, the same holds for the corresponding $\lambda$-buds of $\gamma$. 
\end{proof}

We conclude this subsection by stating and proving for small overlapping graphs an analogue of the criterion provided by Theorem~\ref{thm:CriterionSmallCan}. 

\begin{thm}\label{thm:CriterionOverlap}
Let $\Gamma$ be a connected graph with at least two vertices, $\mathrm{Cl}$ a collection of cliques of size $\geq 2$, $\mathrm{Cy}$ a collection of cycles of length $\geq 4$, and $\lambda \in (0,1/24]$ a number. Assume that:
\begin{enumerate}[label=\textup{(\roman*)}]
	\item filling the cliques in $\mathrm{Cl}$ with simplices and the cycles in $\mathrm{Cy}$ with discs makes $\Gamma$ simply connected;
	\item every edge of $\Gamma$ belongs to a clique of $\mathrm{Cl}$;
	\item the intersection between two distinct cliques of $\mathrm{Cl}$ has $\leq 1$ vertices;
	\item the cycles in $\mathrm{Cy}$ verify the condition $O'(\lambda)$;
	\item the intersection between a cycle in $\mathrm{Cy}$ and a clique in $\mathrm{Cl}$ is empty, a single vertex, or a single edge.
\end{enumerate}
Then, $\Gamma$ is $O'(\lambda)$. Moreover, $\mathrm{Cl}$ coincides with the collection of maximal cliques of $\Gamma$ and $\mathrm{Cy}$ with the collection of long convex cycles of $\Gamma$. 
\end{thm}

\noindent
In the assumption (iv), we mean that, for any two distinct cycles $C_1,C_2 \in \mathrm{Cy}$, every connected component $A$ of $C_1 \cap C_2$ satisfies $|A| < \lambda \min(|C_1|,|C_2|)$, where the vertices of $A$ are counted with weights as in Definition~\ref{def:SmallOverlap}, with the cliques of $\mathrm{Cl}$ in place of the maximal cliques of $\Gamma$.

\begin{proof}
An observation that we will often use during the proof is that, as a consequence of our assumptions (ii) and (iii), every edge of $\Gamma$ belongs to a unique clique from $\mathrm{Cl}$.

\smallskip\noindent
Let $\mathrm{b}\Gamma$ denote the graph whose vertex-set is $V(\Gamma) \sqcup \mathrm{Cl}$ and whose edges connect a vertex $x \in V(\Gamma)$ to a clique $C \in \mathrm{Cl}$ whenever $x \in V(C)$. To every path $\pi =(x_1, x_2, x_3, \ldots)$ in $\Gamma$, we associate the path $\mathrm{b}\pi := (x_1, C_1, x_2, C_2, x_3, \ldots)$ where each $C_i$ denotes the unique clique from $\mathrm{Cl}$ containing both $x_i$ and $x_{i+1}$. We endow our graph $\mathrm{b}\Gamma$ with the collection of cycles $\mathrm{bCy}:= \{ \mathrm{b}C \mid C \in \mathrm{Cy} \}$. Our first goal is to prove that $\mathrm{b}\Gamma$ and $\mathrm{bCy}$ verify the assumptions of Theorem~\ref{thm:CriterionSmallCan}. 

\begin{claim}\label{claim:CliqueGraphCprime}
The cycles in $\mathrm{bCy}$ verify the condition $C'(\lambda)$. 
\end{claim}

\smallskip\noindent
Let $C_1,C_2 \in \mathrm{Cy}$ be two distinct cycles. Let $A_1, \ldots, A_k$ denote the connected components of $C_1 \cap C_2$. An edge in $\mathrm{b}C_1 \cap \mathrm{b}C_2$ corresponds to a pair $(x,Q)$ where $x \in V(C_1 \cap C_2)$ is a vertex and where $Q \in \mathrm{Cl}$ is a clique containing $x$ and some edges of $C_1$ and $C_2$. Thus, the vertices of $\Gamma$ that lie on a given path contained in $\mathrm{b}C_1 \cap \mathrm{b}C_2$ all belong to the same $A_i$ (two consecutive such vertices being adjacent in both $C_1$ and $C_2$, as a consequence of our assumption (v)), and the length of this path is
$$\leq 2 |A_i| <  2 \lambda \min( |C_1|, |C_2|) = \lambda \min( | \mathrm{b}C_1|, |\mathrm{b}C_2|).$$
This proves Claim~\ref{claim:CliqueGraphCprime}. 

\begin{claim}\label{claim:BsimplyConnected}
Filling the cycles in $\mathrm{bCy}$ with discs makes $\mathrm{b}\Gamma$ simply connected.
\end{claim}

\smallskip\noindent
Let $\Gamma^+$ denote the cell complex obtained from $\Gamma$ by filling the cliques in $\mathrm{Cl}$ with simplices and the cycles in $\mathrm{Cy}$ with discs. Similarly, let $\mathrm{b}\Gamma^+$ denote the cell complex obtained from $\mathrm{b}\Gamma$ by filling the cycles in $\mathrm{bCy}$ with discs. We know that $\Gamma^+$ is simply connected, and we want to deduce that $\mathrm{b}\Gamma^+$ is simply connected as well. 

\smallskip\noindent
So let $\gamma$ be a loop in $\mathrm{b}\Gamma$. We can describe $\gamma$ as a sequence $(x_0,C_0, \ldots, x_{n-1},C_{n-1})$ where $x_0, \ldots, x_{n-1} \in V(\Gamma)$ are vertices, where $C_0, \ldots, C_{n-1} \in \mathrm{Cl}$ are cliques, and where $x_i \in V(C_i \cap C_{i-1})$ for every $i$ mod $n$. Up to removing backtracks from $\gamma$, we can assume that $x_i \neq x_{i+1}$ for every $i$ mod $n$ (if $\gamma$ thus reduces to a single vertex, there is nothing to prove). Notice that $\alpha:=(x_0, \ldots, x_{n-1})$ defines a loop in $\Gamma$ and that $\mathrm{b}\alpha=\gamma$. But we know that $\Gamma^+$ is simply connected, so $\alpha$ can be reduced to a single vertex by applying the following elementary operations:
\begin{enumerate}
	\item adding or removing a backtrack;
	\item getting around a triangle contained in a clique from $\mathrm{Cl}$, i.e.\ replacing two adjacent vertices $(a,b)$ with $(a,c,b)$ where $c$ is such that the triangle $\{a,b,c\}$ is contained in a clique from $\mathrm{Cl}$;
	\item getting around a cycle from $\mathrm{Cy}$, i.e.\ replacing two adjacent vertices $(a,b)$ with $(a,x_1, \ldots, x_n,b)$ where $\{a,x_1,\ldots, x_n,b\} \in \mathrm{Cy}$.
\end{enumerate}
\smallskip\noindent
Thus, in order to conclude that $\gamma$ is homotopically trivial in $\mathrm{b}\Gamma^+$, it suffices to verify that, given an arbitrary loop $\beta$, if $\beta'$ is obtained from $\beta$ by applying one of the elementary operations above, then $\mathrm{b}\beta$ and $\mathrm{b}\beta'$ are homotopically equivalent in $\mathrm{b}\Gamma^+$. 

\smallskip\noindent
Describe our loop $\beta$ as a sequence of vertices $(y_0, \ldots, y_{m-1})$. For every $i$ mod $m$, we denote by $Q_i$ the clique from $\mathrm{Cl}$ containing $y_i$ and $y_{i+1}$. Thus, 
$$\mathrm{b}\beta = (y_0,Q_0, y_1, Q_1, \ldots, y_{m-1}, Q_{m-1}).$$ 
We distinguish three cases, depending on which elementary operation is used in order to get $\beta'$ from $\beta$.

\smallskip\noindent
First, assume that $\beta'$ is obtained from $\beta$ by removing a backtrack. In other words, there exists some $i$ mod $m$ such that $y_{i-1}= y_{i+1}$ and 
$$\beta'= (y_0, \ldots, y_{i-2},y_{i-1}, y_{i+2}, y_{i+3}, \ldots,y_{m-1}).$$
Then, 
$$\mathrm{b}\beta' = (y_0, Q_0, \ldots, y_{i-2},Q_{i-2}, y_{i-1},Q_{i+1},y_{i+2},Q_{i+2}, y_{i+3}, Q_{i+3}, \ldots, y_{m-1}, Q_{m-1})$$
where $y_{i-1}=y_{i+1}$ and $Q_{i-1}=Q_i$. Therefore, $\mathrm{b}\beta'$ can be obtained from $\mathrm{b}\beta$ by removing successively two backtracks, which implies that $\mathrm{b}\beta'$ is homotopically equivalent to $\mathrm{b}\beta$ in $\mathrm{b}\Gamma^+$, as desired. 

\smallskip\noindent
Symmetrically, if $\beta'$ is obtained from $\beta$ by adding a backtrack, then $\mathrm{b}\beta'$ can be obtained from $\mathrm{b}\beta$ by adding two backtracks, which implies that $\mathrm{b}\beta'$ is homotopically equivalent to $\mathrm{b}\beta$ in $\mathrm{b}\Gamma^+$.

\smallskip\noindent
Next, assume that $\beta'$ is obtained from $\beta$ by getting around some triangle contained in a clique from $\mathrm{Cl}$. In other words, there exist a clique $K \in \mathrm{Cl}$, a vertex $z \in V(K)$, and an index $i$ mod $m$ such that $\beta' = (y_0, \ldots, y_i,z,y_{i+1}, \ldots, y_{m-1})$. Notice that $K=Q_i$, since they are both cliques from $\mathrm{Cl}$ containing the edge $\{y_i,y_{i+1}\}$. Then,
$$\mathrm{b}\beta' = (y_0, Q_0, \ldots, y_{i-1}, Q_{i-1}, y_i, K, z, K, y_{i+1}, Q_{i+1}, \ldots, y_{m-1}, Q_{m-1}).$$
Thus, $\mathrm{b}\beta'$ can be obtained from $\mathrm{b}\beta$ by adding a backtrack, which implies that $\mathrm{b}\beta'$ is homotopically equivalent to $\mathrm{b}\beta$ in $\mathrm{b}\Gamma^+$, as desired. 

\smallskip\noindent
Finally, assume that $\beta'$ is obtained from $\beta$ by getting around some cycle from $\mathrm{Cy}$. In other words, there exist an index $i$ mod $m$ and a cycle $C=(z_1=y_i,z_2, \ldots, z_{r-1},z_r=y_{i+1}) \in \mathrm{Cy}$ such that
$$\beta' = (y_0, \ldots, y_{i-1}, z_1, \ldots, z_r, y_{i+2}, \ldots, y_{m-1}).$$
For every $1 \leq j \leq r-1$, let $K_j$ denote the clique of $\mathrm{Cl}$ containing the edge $\{z_j,z_{j+1}\}$. Then, $\mathrm{b}\beta'$ can be described as
\[
\begin{aligned}
\bigl(y_0, Q_0, \ldots, y_{i-1},Q_{i-1}, z_1, K_1, \ldots,
&z_{r-1},K_{r-1}, z_r,\\
&Q_{i+1}, y_{i+2},Q_{i+2}, \ldots, y_{m-1},Q_{m-1}\bigr).
\end{aligned}
\]
Thus, $\mathrm{b}\beta'$ is obtained from $\mathrm{b}\beta$ by replacing the subpath $(y_i,Q_i,y_{i+1})$ with the path $(z_1,K_1, \ldots, z_{r-1},K_{r-1},z_r)$. Since the union of these two paths coincides with $\mathrm{b}C \in \mathrm{bCy}$, we conclude that $\mathrm{b}\beta'$ is homotopically equivalent to $\mathrm{b}\beta$ in $\mathrm{b}\Gamma^+$, as desired. The proof of Claim~\ref{claim:BsimplyConnected} is complete. 

\smallskip\noindent
Thus, Theorem~\ref{thm:CriterionSmallCan} applies. It shows that $\mathrm{b}\Gamma$ is a $C'(\lambda)$ small cancellation graph and that $\mathrm{bCy}$ coincides with the collection of convex cycles of $\mathrm{b}\Gamma$. Now, we are ready to prove that:

\begin{claim}\label{claim:IsomEmbCycles}
Let $C$ be an isometrically embedded cycle in $\Gamma$. Either $C$ is a triangle contained in some clique in $\mathrm{Cl}$ or it belongs to $\mathrm{Cy}$. 
\end{claim}

 \smallskip\noindent
Since $\mathrm{b}\Gamma$ is $C'(1/6)$, we know from Theorem~\ref{thm:DiscSmallCancellation} that either $\mathrm{b}C$ is a convex cycle of $\mathrm{b}\Gamma$ or it contains a spur or a shell. In the former case, necessarily $\mathrm{b}C\in\mathrm{bCy}$, hence $C\in\mathrm{Cy}$ as desired. In the latter case, we distinguish the two possibilities. 

\smallskip\noindent
Two consecutive edges along $\mathrm{b}C$ correspond to a sequence of vertices of the form either $(x,Q,y)$ for some adjacent vertices $x,y \in V(C)$ and some clique $Q \in \mathrm{Cl}$ containing both $x$ and $y$ or $(Q_1,x,Q_2)$ for some vertex $x \in V(\Gamma)$ and some cliques $Q_1,Q_2 \in \mathrm{Cl}$ containing two neighbours of $x$ in $C$. Thus, if $\mathrm{b}C$ contains a spur, the latter case occurs with $Q_1=Q_2$, i.e.\ $C$ contains two consecutive edges of some clique $Q \in \mathrm{Cl}$. Since $C$ is isometrically embedded, necessarily $C$ is a triangle contained in~$Q$. 

\smallskip\noindent
Now, assume that $\mathrm{b}C$ contains a shell, say $\sigma$. Let $Q \in \mathrm{Cy}$ denote the cycle of length $\geq 4$ such that $\sigma$ is contained in $\mathrm{b}Q$.  Formally, $\sigma$ is an alternating sequence of vertices of $Q \cap C$ and cliques of $\mathrm{Cl}$. By removing the cliques from this sequence, we get a path $\alpha$ contained in $Q \cap C$. Notice that 
$$\mathrm{length}(\sigma) = 2 \mathrm{length}(\alpha) +\epsilon \text{ where } \epsilon \in \{0,1,2\}.$$
Consequently, we have
$$\begin{array}{lcl} \mathrm{length}(\alpha) & \geq & \displaystyle \frac{1}{2} \mathrm{length}(\sigma) - \frac{3}{2} > \frac{1-3\lambda}{2} | \mathrm{b}Q| - \frac{3}{2} = (1- 3 \lambda ) |Q| - \frac{3}{2} \\ \\ & \geq & \displaystyle \frac{7}{8} |Q| - \frac{3}{2} \geq \frac{1}{2} |Q| + \frac{3}{2} \left( \frac{|Q|}{4}-1 \right) \geq \frac{1}{2} |Q|. \end{array}$$
 Thus, we have found that $Q$ shares a path of length $>|Q|/2$ with $C$. Since $C$ is isometrically embedded and since $Q$ is convex (indeed, $\mathrm{b}Q$ is convex in $\mathrm{b}\Gamma$ and the distance in $\mathrm{b}\Gamma$ between two vertices of $\Gamma$ is twice their distance in $\Gamma$), the only possibility is that $C=Q \in \mathrm{Cy}$. This concludes the proof of Claim~\ref{claim:IsomEmbCycles}.

\smallskip\noindent
By combining Claim~\ref{claim:IsomEmbCycles} with our assumption (iii), it is clear that $\Gamma$ is diamond-free. And, by combining Claim~\ref{claim:IsomEmbCycles} with our assumption (iv), it is clear that the isometrically embedded cycles of length $\geq 4$ in $\Gamma$ satisfy the second condition of Definition~\ref{def:SmallOverlap} (notice that the intersection of two such cycles is connected, since the corresponding cycles of $\mathrm{b}\Gamma$ are convex, and that $\mathrm{Cl}$ coincides with the collection of maximal cliques of $\Gamma$, as we will see below). Thus, $\Gamma$ is an $O'(\lambda)$ small overlapping graph. It remains to describe its maximal cliques and its convex cycles. First of all, notice that:

\begin{claim}\label{claim:MaxCliques}
Every clique of $\Gamma$ is contained in some clique of $\mathrm{Cl}$.
\end{claim}

\smallskip\noindent
Let $C$ be a clique in $\Gamma$. If $C$ is a single vertex or an edge, then the desired conclusion follows from our assumption (ii), since $\Gamma$ is connected and has at least two vertices. Otherwise, $C$ contains at least a triangle, say $T$. As a consequence of Claim~\ref{claim:IsomEmbCycles}, $T$ is contained in some clique $Q \in \mathrm{Cl}$. If $C=T$, then $C$ is contained in $Q$ and we are done. Otherwise, fix an arbitrary vertex $x \in V(C)$ that does not belong to $T$. Then, $x$ belongs to a triangle $T'$ that shares an edge with $T$. Again according to Claim~\ref{claim:IsomEmbCycles}, $T'$ is contained in some clique $Q' \in \mathrm{Cl}$. Since $Q \cap Q'$ contains the common edge of $T$ and $T'$, it follows from our assumption (iii) that $Q'=Q$, hence $x \in V(Q)$. Since our argument applies to all the vertices of $C$ not contained in $T$, we conclude that $C$ is contained in the clique $Q$ of $\mathrm{Cl}$. The proof of Claim~\ref{claim:MaxCliques} is complete. 

\smallskip\noindent
Our previous claim shows easily that $\mathrm{Cl}$ coincides with the collection of maximal cliques of $\Gamma$. Indeed, let $C\in \mathrm{Cl}$ be a clique. Fix a maximal clique $Q$ in $\Gamma$ containing $C$. According to Claim~\ref{claim:MaxCliques}, $Q$ is contained in some clique $Q^+ \in \mathrm{Cl}$. Since $|C \cap Q^+| \geq |C| \geq 2$, our assumption (iii) implies that $C=Q^+$. It follows that $C=Q$, i.e.\ $C$ is maximal in $\Gamma$. Conversely, let $C$ be a maximal clique in $\Gamma$. According to Claim~\ref{claim:MaxCliques}, $C$ must be contained in some clique $Q \in \mathrm{Cl}$. By maximality of $C$, necessarily $C=Q$, hence $C \in \mathrm{Cl}$. 

\smallskip\noindent
Next, let us verify that $\mathrm{Cy}$ coincides with the collection of isometrically embedded cycles of length $\geq 4$ in $\Gamma$. We already know from Claim~\ref{claim:IsomEmbCycles} that every isometrically embedded cycle of length $\geq 4$ in $\Gamma$ belongs to $\mathrm{Cy}$. Conversely, let $C \in \mathrm{Cy}$ be a cycle. If $C$ is not isometrically embedded, then it can be decomposed as a union of two arcs $A_1$ and $A_2$ satisfying $|A_2| \leq |A_1|$, intersecting only at their endpoints, such that the endpoints of $A_2$ can be connected in $\Gamma$ by a segment $A_3$ of length $<\mathrm{length}(A_2)$. Notice that the two edges of $C$ containing an endpoint of $A_3$ cannot belong to a triangle, as a consequence of our assumption (v), so $\mathrm{b}A_1$ and $\mathrm{b}A_2$ intersect only at their endpoints. In other words, $\mathrm{b}C$ can be decomposed as the union of $\mathrm{b}A_1$ and $\mathrm{b}A_2$, which intersect only at their endpoints, and the endpoints of $\mathrm{b}A_2$ can be connected in $\mathrm{b}\Gamma$ by the segment $\mathrm{b}A_3$, whose length is $2\, \mathrm{length}(A_3)< 2\, \mathrm{length}(A_2) = \mathrm{length}(\mathrm{b}A_2)$. This shows that $\mathrm{b}C$ is not isometrically embedded in $\mathrm{b}\Gamma$, which is a contradiction since we already know that all the cycles in $\mathrm{bCy}$ are isometrically embedded. Finally, the cycles in $\mathrm{Cy}$ are convex in $\Gamma$, as already observed in the proof of Claim~\ref{claim:IsomEmbCycles}; since convex cycles are isometrically embedded, we conclude that $\mathrm{Cy}$ coincides with the collection of long convex cycles of $\Gamma$. 
\end{proof}

\subsection{Small cancellation quotients of free products}

We refer to \cite[Chapter~V.9]{MR1812024} for the definition of small cancellation free products. Roughly speaking, a $C'(\lambda)$ small cancellation free product is a quotient $(\ast_{i \in I} G_i) / \langle\langle \mathcal{R} \rangle\rangle$ of a free product $\ast_{i \in I} G_i$ where $\mathcal{R}$ is a collection of (cyclically reduced) relations such that, for any common subword (a \emph{piece}) $w$ common to two distinct (cyclic permutations of) relations $r_1$ and $r_2$, the inequality $|w|< \lambda \min (|r_1|,|r_2|)$ holds. More precisely, the pieces are defined with respect to the symmetrized closure of $\mathcal{R}$ (which contains, in particular, the cyclic permutations of the relators from $\mathcal{R}$ and of their inverses), and a piece may begin or end with a part of a syllable. In the sequel, the free factors $G_i$ are always assumed to be nontrivial.

The word problem in small cancellation free products is solved by \cite[Theorem~V.9.3]{MR1812024}, and it implies that:

\begin{cor}\label{cor:InterFactor}
Fix a $\lambda \leq 1/6$. In a $C'(\lambda)$ small cancellation free product, free factors embed and they pairwise intersect trivially.
\end{cor}

As another consequence of the solution to the word problem, once combined with Theorem~\ref{thm:CriterionOverlap}:

\begin{cor}\label{cor:LabelClique}
Fix a $\lambda \leq 1/24$ and let $G= (\ast_{i \in I} G_i) /  \langle\langle \mathcal{R} \rangle\rangle$ be a $C'(\lambda)$ small cancellation free product. Assume that the relations in $\mathcal{R}$ have length $\geq 4$. The Cayley graph
$$\mathrm{Cayl}(G):= \mathrm{Cayl} \left( G, \bigcup\limits_{i \in I} G_i \right)$$
is an $O'(\lambda)$ small overlapping graph. Moreover, the maximal cliques in $\mathrm{Cayl}(G)$ are given by the cosets of the $G_i$ and the long convex cycles are given by the relations from~$\mathcal{R}$. 
\end{cor}

\begin{proof}
It suffices to apply Theorem~\ref{thm:CriterionOverlap} to $\mathrm{Cayl}(G)$ with $\mathrm{Cl}$ the collection of the cliques given by the cosets of the $G_i$ and with $\mathrm{Cy}$ the collection of the cycles given by the relations from $\mathcal{R}$. Indeed, the assumptions (i) and (ii) are clear, (iii) follows from Corollary~\ref{cor:InterFactor}, and (iv) follows from the condition $C'(\lambda)$: a connected component of the intersection of two distinct such cycles, with its vertices counted as above, is not larger than the length of the corresponding piece in the sense of \cite[Chapter~V.9]{MR1812024}, where a piece may begin or end with a part of a syllable. Finally, (v) amounts to saying that, given a relator $r \in \mathcal{R}$, no subword of a cyclic permutation of $r$ of length between $2$ and $|r|-2$ represents in $G$ an element of a free factor, which follows from \cite[Theorem~V.9.3]{MR1812024}. 
\end{proof}

We now collect the properties of small cancellation free products that we will need in the next subsection. In each statement, we do not try to find the optimal small cancellation constant $\lambda$ for our assertions to hold. Indeed, since the parameters of our construction from the next subsection can be chosen so that our small cancellation free products satisfy the condition $C'(\lambda)$ for an arbitrarily small $\lambda$, we choose sufficiently small constants in our statements below in order to get short and simple proofs.

\smallskip
We start by describing finite subgroups in small cancellation free products.

\begin{thm}[\cite{MR771819}]\label{thm:EllipticSub}
Let $G = \left( \ast_{i \in I} G_i \right) / \langle\langle \mathcal{R} \rangle\rangle$ be a $C'(1/6)$ small cancellation free product. Assume that 
\begin{enumerate}
	\item no relator from $\mathcal{R}$ is a proper power, and
	\item no relator from $\mathcal{R}$ is conjugate to its inverse in $\ast_{i \in I} G_i$.
\end{enumerate}
Then, every finite subgroup of $G$ is contained in a conjugate of $G_i$ for some $i \in I$. 
\end{thm}

Next, we show that the free factors in a small cancellation free product define a malnormal collection of subgroups.

\begin{thm}\label{thm:SmallNotConj}
Let $G = \left( \ast_{i \in I} G_i \right) / \langle\langle \mathcal{R} \rangle\rangle$ be a $C'(1/30)$ small cancellation free product. Assume that each relation from $\mathcal{R}$ has length $> 5$ and that no relator from $\mathcal{R}$ is conjugate to its inverse in $\ast_{i \in I} G_i$. The collection $\{G_i \mid i \in I\}$ is malnormal in $G$.
\end{thm}

\begin{proof}
Let $i,j \in I$ and $a \in G$ such that $aG_ia^{-1} \cap G_j \neq \{1\}$. Our goal is to show that $i=j$ and $a \in G_i$. 

\smallskip\noindent
Without loss of generality, we can assume that $a$ has minimal length in $G_jaG_i$. Because $aG_ia^{-1} \cap G_j$ contains a nontrivial element, there exist nontrivial elements $g \in G_i$ and $h \in G_j$ such that the equality $aga^{-1}h=1$ holds in $G$. If we show that $a$ is trivial, then we are done. Indeed, if $a$ is trivial, then $G_i \cap G_j \neq \{1\}$, which implies that $i=j$ according to Corollary~\ref{cor:InterFactor}. From now on, we assume that $a$ has positive length.

\smallskip\noindent
\begin{minipage}{0.25\linewidth}
\includegraphics[width=0.95\linewidth]{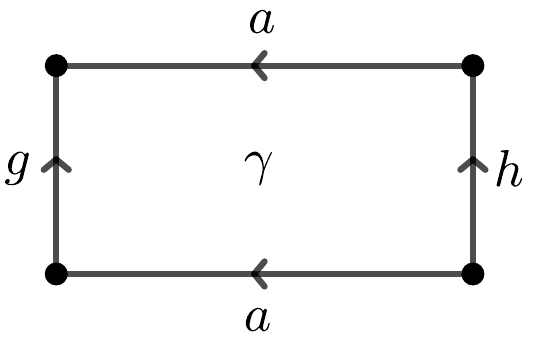}
\inlinecaption{}\label{fig:MalnormalOne}
\end{minipage}
\begin{minipage}{0.73\linewidth}
The equality $aga^{-1}h=1$ yields a loop $\gamma$ in $\mathrm{Cayl}(G):= \mathrm{Cayl}(G, \bigcup_{i \in I} G_i)$, which can be decomposed as a concatenation $\alpha_1 e_1 \alpha_2 e_2$ where $\alpha_1,\alpha_2$ are two geodesics labelled by $a,a^{-1}$ respectively, where $e_1$ is an edge labelled by $g$, and where $e_2$ is an edge labelled by $h$. See Figure~\ref{fig:MalnormalOne}. 
\end{minipage}

\smallskip\noindent
Notice that $\gamma$ cannot be an isometrically embedded cycle, since otherwise $aga^{-1}h$ would be a cyclic permutation of a relator from $\mathcal{R}$, which is impossible since $a$ is a long piece in $aga^{-1}h$ (it is indeed a piece because this relator, which contains both $a$ and $a^{-1}$, is not conjugate to its inverse). Therefore, according to Theorem~\ref{thm:OverlappingSpurShell}, $\gamma$ must have a spur, a spike, or a bud. Such a subpath cannot be entirely contained in $\alpha_1$ nor in $\alpha_2$, since $\alpha_1$ and $\alpha_2$ are geodesics. Consequently, if $\gamma$ contains a spur, this means that $e_1$ or $e_2$ coincides with an adjacent edge in $\alpha_1$ or $\alpha_2$ (see Figure~\ref{fig:MalnormalTwo}). 
\begin{center}
\begin{minipage}{\linewidth}
\centering
\includegraphics[width=0.7\linewidth]{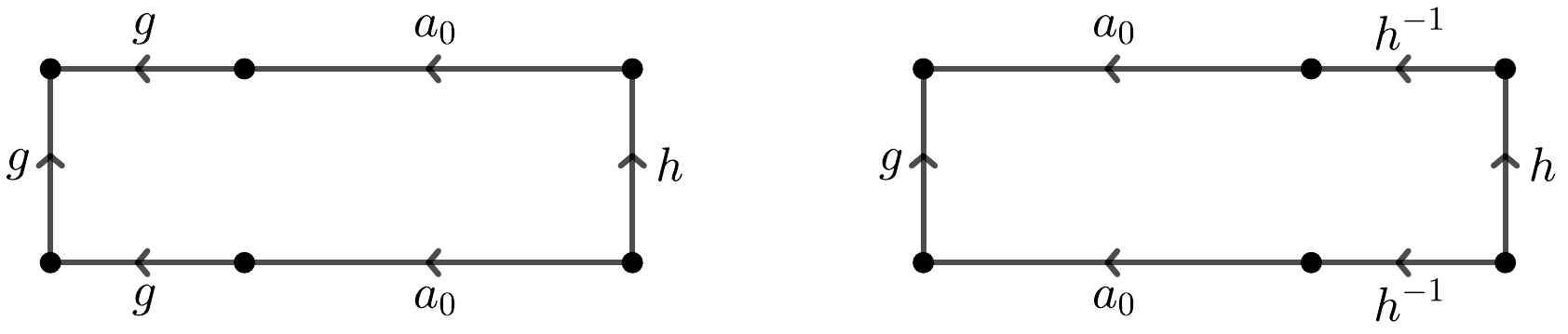}
\inlinecaption{The two possibilities for a spur in $\gamma$.}\label{fig:MalnormalTwo}
\end{minipage}
\end{center}

\smallskip\noindent
In both cases, we find a shorter element $a_0$ in $G_jaG_i$, contradicting our assumption on $a$. Therefore, $\gamma$ cannot contain a spur. So it must contain a spike or a bud, say $\sigma \subset \gamma$. Let $C$ denote the convex cycle containing $\sigma$. First, assume that $C$ has length $\geq 4$. If $C$ contains both $e_1$ and $e_2$, then, by convexity, $\gamma$ must coincide with $C$. But we already saw that $\gamma$ cannot be an isometrically embedded cycle, so this is not possible. Consequently, $C$ contains exactly one of $e_1$ and $e_2$. The two cases being symmetric, assume that $C$ contains $e_1$ but not $e_2$ (see Figure~\ref{fig:Mal}). 

\smallskip \noindent
\begin{minipage}{0.3\linewidth}
\includegraphics[width=0.95\linewidth]{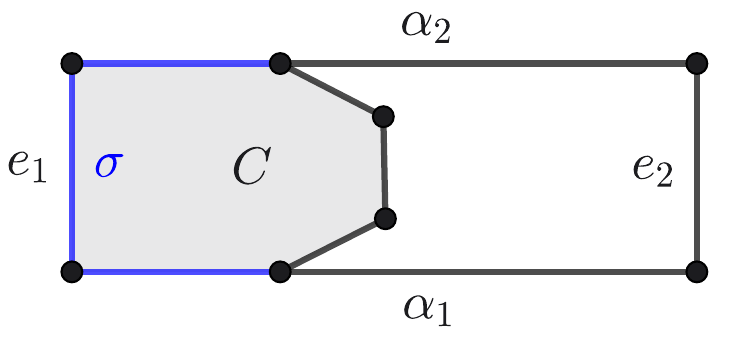}
\inlinecaption{}\label{fig:Mal}
\end{minipage}
\begin{minipage}{0.68\linewidth}
Notice that the shorter path among $\sigma \cap \alpha_1$ and $\sigma \cap \alpha_2$ is labelled by a piece in the relator labelling $C$ (namely, some suffix of $a$ or its inverse, which is a piece because no relator is conjugate to its inverse), hence 
$$\min( m_1, m_2) < \lambda |C|, \text{ where } m_i:= \mathrm{length}(\sigma \cap \alpha_i).$$
On the other hand, we know that $|\sigma| > (1- 3 \lambda) |C|$. 
\end{minipage}

\smallskip \noindent
By combining these two observations, we deduce that
$$\begin{array}{lcl} (1-3 \lambda) |C| & < & |\sigma| = m_1 + m_2+2 \\ \\ & = & \max\left( m_1, m_2 \right) + \min \left( m_1, m_2 \right) +2 \\ \\ & < & \max \left( m_1, m_2 \right) +\lambda |C| +2, \end{array}$$
which implies that $\max(m_1, m_2) >(1-4\lambda) |C| -2 \geq |C|/2$, but this is impossible since $\alpha_1$ and $\alpha_2$ are geodesics. Therefore, $C$ must be a triangle (see Figure~\ref{fig:MalnormalThree}). 

\smallskip\noindent
\begin{minipage}{0.25\linewidth}
\includegraphics[width=0.95\linewidth]{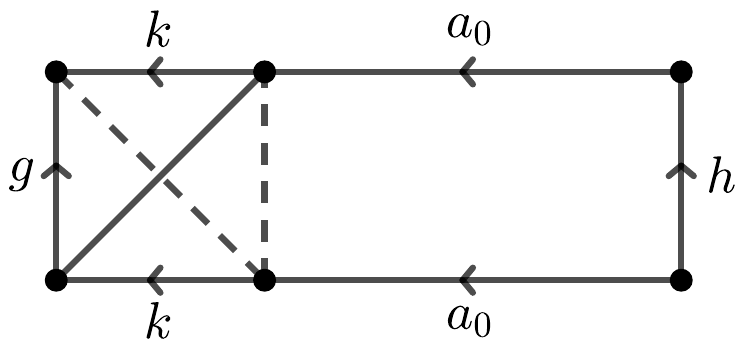}
\inlinecaption{}\label{fig:MalnormalThree}
\end{minipage}
\begin{minipage}{0.73\linewidth}
Since the edges of a triangle are all labelled by the same factor (Corollary~\ref{cor:LabelClique}), this implies that the last edge (resp.\ first edge) of $\alpha_1$ or $\alpha_2$ is labelled by $G_i$ (resp.\ $G_j$). But this contradicts the minimality of the length of $a$ in $G_jaG_i$. 
\end{minipage}

\smallskip\noindent
This concludes the proof of our theorem.
\end{proof}

As an immediate consequence of Theorem~\ref{thm:SmallNotConj}, we deduce that:

\begin{cor}\label{cor:SmallNotConj}
Let $G = \left( \ast_{i \in I} G_i \right) / \langle\langle \mathcal{R} \rangle\rangle$ be a $C'(1/30)$ small cancellation free product. Assume that each relation from $\mathcal{R}$ has length $> 5$ and that no relator from $\mathcal{R}$ is conjugate to its inverse in $\ast_{i \in I} G_i$. For all distinct $i,j \in I$, $G_i$ and $G_j$ are not conjugate in $G$. 
\end{cor}

Now, we show that, under reasonable assumptions, two conjugates of free factors in a small cancellation free product generate a free product unless they can be simultaneously conjugate to two factors that are used to write a long piece of a relator. Here and below, we write $B^g:=gBg^{-1}$ and $s^g:=gsg^{-1}$. 

\begin{thm}\label{thm:WhenFreeProd}
Let $G= \left( \ast_{i \in I} G_i \right) / \langle\langle \mathcal{R} \rangle\rangle$ be a $C'(1/42)$ small cancellation free product. Assume that 
\begin{enumerate}
	\item each relator in $\mathcal{R}$ has length $\geq 7$, and
	\item no cyclic permutation of a relator from $\mathcal{R}$ contains a subword of three syllables of the form $srs^{-1}$. 
\end{enumerate}
Let $A,B$ be two factors and $g \in G$. If $\langle A, B^g \rangle \neq A \ast B^g$, then $g \in AB$ and either $A=B$ or there is a relator from $\mathcal{R}$ with more than half of its syllables in $A \cup B$. 
\end{thm}

\begin{proof}
Without loss of generality, we assume that $g$ has minimal length in $AgB$. 

\smallskip\noindent
\begin{minipage}{0.35\linewidth}
\includegraphics[width=0.95\linewidth]{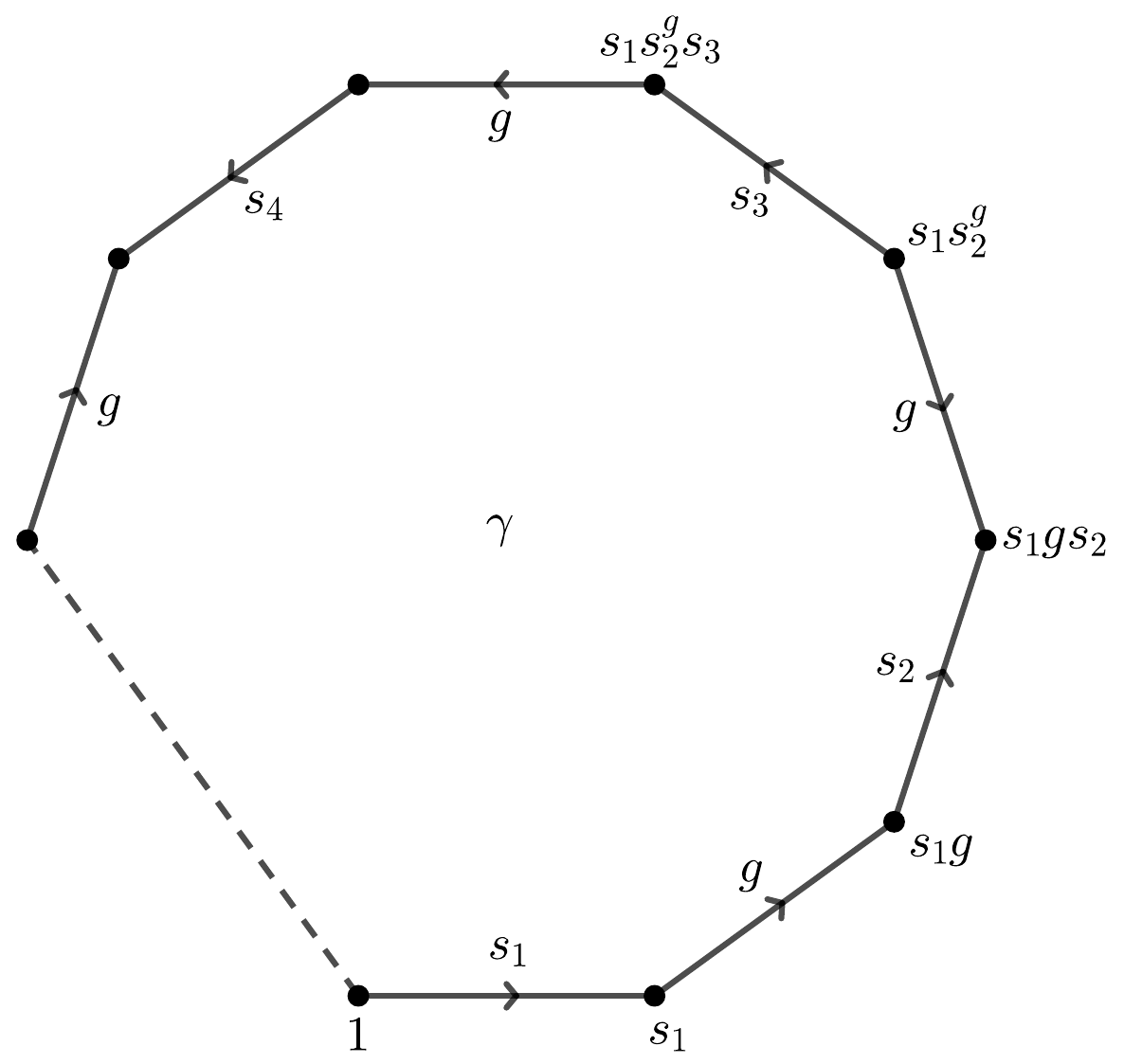}
\inlinecaption{}\label{fig:FreeOne}
\end{minipage}
\begin{minipage}{0.63\linewidth}
Because $\langle A, B^g \rangle \neq A \ast B^g$, there exists a cyclically reduced relation in $G$ of the form $s_1 s_2^g s_3 s_4^g  \cdots =1$ where $s_1,s_3, \ldots \in A$ and $s_2,s_4, \ldots \in B$. Choosing a geodesic representative of $g$, this yields a path $\gamma$ in $\mathrm{Cayl}(G):= \mathrm{Cayl}(G, \bigcup_{i \in I} G_i)$ (see Figure~\ref{fig:FreeOne}). According to Theorem~\ref{thm:OverlappingSpurShell}, either $\gamma$ is a convex cycle or it must contain a spur, or a spike, or a bud. 
\end{minipage}

\smallskip\noindent
Our first goal is to show that $g$ is necessarily trivial. For contradiction, assume that $g$ has positive length. Then $\gamma$ cannot be a convex cycle: otherwise, by Corollary~\ref{cor:LabelClique}, its label would be a cyclic permutation of a relator, or of its inverse, containing the subword $ts_2t^{-1}$, where $t$ denotes the last syllable of $g$, which contradicts our second assumption. 

\smallskip\noindent
If $\gamma$ contains a spur, then either a subpath of $\gamma$ labelled by $g$ contains a spur or an edge labelled by some $s_i$ actually coincides with an adjacent edge of a subpath labelled by $g$. The former case is impossible, since, by construction, a subpath of $\gamma$ labelled by $g$ is geodesic; and, in the latter case, it follows that the first syllable of (our representative of) $g$ belongs to $A$ or its last syllable belongs to $B$, which is impossible since we chose $g$ of minimal length in $AgB$. 

\smallskip\noindent
So $\gamma$ must contain a spike or a bud, say $\sigma \subset \gamma$. Let $C$ denote the convex cycle containing $\sigma$. Because a subpath of $\gamma$ labelled by $g$ is geodesic, $\sigma$ cannot be contained in such a subpath, which amounts to saying that $\sigma$ contains an edge $e$ labelled by $s_i$ for some $i$. 

\smallskip\noindent
If $C$ is a triangle, then $e$ has an adjacent edge labelled by the same factor $A$ or $B$, but again this implies that the first syllable of $g$ belongs to $A$ or its last syllable belongs to $B$, contradicting the minimality of $g$ in $AgB$. So $C$ must have length $\geq 7$. Notice that the syllables labelling the two edges adjacent to an edge labelled by $s_j$ for some $j$ are inverse of each other, so they cannot both belong to $C$ since otherwise the relation labelling $C$ would contain a subword of the form $ss_js^{-1}$ (in a cyclic permutation). Therefore, $\sigma$ minus at most two edges is contained in a subpath labelled by $g$. But such a subpath is geodesic, hence
$$|\sigma|-3 = \mathrm{length}(\sigma) -2 \leq |C|/2.$$
But we know that
$$|\sigma | >  \left( 1- \frac{3}{42} \right) |C| = \frac{13}{14} |C|.$$
Therefore, 
$$\frac{|C|}{2}+3 > \frac{13}{14} |C|, \text{ i.e.\ } |C|<7,$$
a contradiction. 

\smallskip\noindent
Thus, we have proved that $g$ is trivial, as desired. It remains to verify that either $A=B$ or there is a relator from $\mathcal{R}$ with more than half of its syllables in $A \cup B$. But this is rather clear. Indeed, a first possibility is that $\gamma$ is an isometrically embedded cycle. Then, either it is a triangle, in which case $A=B$, or it is a long cycle labelled by a relator all of whose syllables are in $A\cup B$. The second possibility is that either $\gamma$ contains a spur or a spike, which implies that, for some $i$, $s_i$ and $s_{i+1}$ belong to the same factor, i.e.\ $A=B$; or $\gamma$ contains a bud of length $\geq 4$, in which case the convex cycle containing this cell is labelled by a relator with more than half of its syllables with the same labels as edges in $\gamma$, i.e.\ in $A \cup B$. 
\end{proof}

Our previous statement justifies the idea that free factors in small cancellation free products typically do not interact with each other. In the same vein, we prove the following observation:

\begin{thm}\label{thm:ProperSubProd}
Let $G= ( \ast_{i \in I} G_i ) / \langle \langle \mathcal{R} \rangle\rangle$ be a $C'(1/24)$ small cancellation free product. Assume that 
\begin{enumerate}
	\item no relator from $\mathcal{R}$ belongs to $G_iG_j$ for some $i,j \in I$;
	\item and that every relator from $\mathcal{R}$ involves only two free factors.
\end{enumerate}
Then, for every $i \in I$, $G_i \cap \langle G_j, \ j \neq i \rangle =\{1\}$ in $G$. 
\end{thm}

\begin{proof}
If $G_i \cap \langle G_j, \ j \neq i \rangle \neq \{1\}$ in $G$ for some $i$, then we can find a nontrivial element $s \in G_i$ and a word $w$ whose syllables belong to $\bigcup_{j \neq i} G_j$ such that $sw=1$ in $G$. Once $s$ is fixed, we choose $w$ as short as possible. Such a word yields a loop $\gamma$ in $\mathrm{Cayl}(G):= \mathrm{Cayl}(G, \bigcup_{i \in I} G_i)$, which decomposes as the concatenation of an edge $\epsilon$ labelled by $s$ and a path $\gamma_0$ labelled by $w$. Notice that, because we chose $w$ of minimal length, $\gamma_0$ cannot contain a spur, a spike, or a bud (for a bud, we use our second assumption: the rest of the convex cycle that contains the bud is labelled in the same two free factors, so bypassing it yields a shorter word that still has no syllable in $G_i$). Moreover, a spur or a spike of $\gamma$ cannot contain $\epsilon$, according to Corollaries~\ref{cor:InterFactor} and~\ref{cor:LabelClique}, and at most one of two buds without common edges can contain $\epsilon$. It follows from Theorem~\ref{thm:OverlappingSpurShell} that $\gamma$ must be a convex cycle. We conclude from Corollary~\ref{cor:LabelClique} that $sw$ is a cyclic permutation of some relator from $\mathcal{R}$ or of its inverse, which is impossible. 
\end{proof}

Finally, we prove that, in a small cancellation free product, a nontrivial relation of minimal length necessarily comes from a relator. 

\begin{thm}\label{thm:ShortestRelation}
Let $G= ( \ast_{i \in I} G_i ) / \langle \langle \mathcal{R} \rangle\rangle$ be a $C'(1/24)$ small cancellation free product. Denote by $\ell$ the smallest length of a relator from $\mathcal{R}$. For every cyclically reduced word $w \in \ast_{i \in I} G_i$ of positive length $\leq \ell$, if $w=1$ in $G$ then $w$ is a cyclic permutation of some relator from $\mathcal{R}$ or of its inverse. 
\end{thm}

\begin{proof}
If $w=1$ in $G$, then there is a loop $\gamma$ in $\mathrm{Cayl}(G):= \mathrm{Cayl}(G, \bigcup_{i \in I} G_i)$ labelled by $w$. Because $w$ is cyclically reduced, $\gamma$ does not contain a spur nor a spike. If $\gamma$ contains two buds $\beta_1$ and $\beta_2$ without common edges, coming from two (possibly equal) convex cycles of length $\geq 4$, say $C_1$ and $C_2$, then, setting $\lambda:=1/24$,
$$\begin{array}{lcl} \ell & \geq & \mathrm{length}(\gamma) \geq \mathrm{length}(\beta_1) + \mathrm{length}(\beta_2) = |\beta_1| + |\beta_2| -2 \\ \\ & > & (1-3 \lambda) |C_1| + (1-3 \lambda) |C_2| - 2  \geq (2 - 6\lambda) \ell -2, \end{array}$$
as justified by Corollary~\ref{cor:LabelClique} and the definition of $\ell$, hence $\ell < 2/(1-6\lambda) <3$, which is impossible (recall from \cite[Chapter~V.9]{MR1812024} that the relators of a $C'(\lambda)$ small cancellation free product have length $>1/\lambda$). Thus, it follows from Theorem~\ref{thm:OverlappingSpurShell} that $\gamma$ is a convex cycle, and the desired conclusion follows from Corollary~\ref{cor:LabelClique}. 
\end{proof}

\subsection{The group of a graph and its homomorphisms}

We are now ready to describe how we associate a group $F(\Gamma)$ to a given graph $\Gamma$. First, fix an integer $n \geq 64$. In the alternating group $\mathrm{Alt}:= \mathrm{Alt}_{6n+1}$, we fix the two $n$-tuples
$$\bar{\mu} : = (\mu_1, \ldots, \mu_n) \text{ where } \mu_i:= (1 \cdots 2i-1) \text{ for } 2 \leq i \leq n \text{ and } \mu_1:= (1 \cdots 6n+1)$$
and 
$$\bar{\nu}:= (\nu_1, \ldots, \nu_n) \text{ where } \nu_i:= (3i \ 3i+1 \ 3i+2) \text{ for } 1 \leq i \leq n.$$
Now, given a graph $\Gamma$, define the group 
$$F(\Gamma): = \left\langle \mathrm{Alt}_u, \ u \in V(\Gamma) \mid \begin{array}{l} w \left( \bar{\mu}_u, \bar{\nu}_v \right)=w \left( \bar{\nu}_v,\bar{\mu}_u \right) =1 \\ w \left(\bar{\nu}_u, \bar{\mu}_v \right)  = w \left( \bar{\mu}_v, \bar{\nu}_u \right)=1 \end{array},   \ \{u,v\} \in E(\Gamma) \right\rangle$$
where we use the word
$$w\left( \bar{a}, \bar{b} \right):= a_1b_1 a_2b_2 \cdots a_nb_n$$
for any two $n$-tuples $\bar{a}:=(a_1, \ldots, a_n)$ and $\bar{b}:=(b_1, \ldots, b_n)$. 

\smallskip
Observe that the group thus defined is a small cancellation free product.

\begin{fact}\label{fact:SCconstant}
The group $F(\Gamma)$ is a $C'(\frac{3}{2n-1})$ small cancellation quotient of $\ast_{u \in V(\Gamma)} \mathrm{Alt}_u$. 
\end{fact}

\begin{proof}
Notice that no syllable appearing in $w \left( \bar{\mu}_u, \bar{\nu}_v \right)$ or $w \left( \bar{\nu}_v,\bar{\mu}_u \right)$ appears in $w \left(\bar{\nu}_u, \bar{\mu}_v \right)$ or $w \left( \bar{\mu}_v, \bar{\nu}_u \right)$. Moreover, given two $n$-tuples $\bar{a}$ and $\bar{b}$ with $2n$ pairwise distinct elements, common pieces of $w(\bar{a},\bar{b})$ and $w(\bar{b},\bar{a})$ have length $\leq 3$. More precisely, the $4n$ elements $\mu_i^{\pm 1}, \nu_i^{\pm 1}$ ($1 \leq i \leq n$) of $\mathrm{Alt}$ are pairwise distinct, and it follows from the definition of our relators that two consecutive syllables of a cyclic permutation of a relator or of its inverse never appear consecutively elsewhere, neither in the same word nor in a cyclic permutation of another relator or of its inverse (including the relators coming from another edge). Consequently, a piece contains at most one syllable in addition to its first and last syllables, which may be only parts of syllables of our relators \cite[Chapter~V.9]{MR1812024}, and so every piece has length $\leq 3$. Since our relations have length $2n$, the desired conclusion follows. 
\end{proof}

Let us record a few elementary observations regarding the group presentations just defined:
\begin{itemize}
	\item our group $F(\Gamma)$ is a $C'(1/42)$ small cancellation quotient of $\ast_{u \in V(\Gamma)} \mathrm{Alt}_u$, as shown by Fact~\ref{fact:SCconstant};
	\item all the relators of our presentation have length $2n \geq 7$, in particular no relator belongs to $\mathrm{Alt}_u\mathrm{Alt}_v$ for some $u,v \in V(\Gamma)$;
	\item no relator is a proper power, which is implied by the fact that the $\mu_i$ have pairwise distinct orders;
	\item no relator is conjugate to its inverse in $\ast_{u \in V(\Gamma)} \mathrm{Alt}_u$, which amounts to saying that no relator is a cyclic permutation of its inverse and which is implied by the fact that the $\mu_i$ have pairwise distinct orders;
	\item no cyclic permutation of a relator contains a subword of three syllables of the form $srs^{-1}$;
	\item and finally, every relator involves only two free factors.
\end{itemize}
As a consequence, all the statements proved for small cancellation free products in the previous subsection hold for our groups. 

\smallskip 
Our goal now is to show that morphisms $F(\Gamma) \to F(\Delta)$ between two of our groups and morphisms $\Gamma \to \Delta$ between the corresponding graphs are closely related. We start by justifying that every graph-morphism $\Gamma \to \Delta$ naturally induces a group-morphism $F(\Gamma) \to F(\Delta)$.

\begin{prop}
For all graphs $\Gamma,\Delta$ and every graph-morphism $\lambda : \Gamma \to \Delta$, the map
$$\sigma_u \mapsto \sigma_{\lambda(u)} \text{ for } u \in V(\Gamma) \text{ and } \sigma \in \mathrm{Alt}$$
induces a group-morphism $F(\lambda) : F(\Gamma) \to F(\Delta)$. 
\end{prop}

\begin{proof}
It suffices to verify that our map sends relators of $F(\Gamma)$ to relations in $F(\Delta)$, i.e.\ that 
$$w \left( \bar{\mu}_{\lambda(u)}, \bar{\nu}_{\lambda(v)} \right)=w \left( \bar{\nu}_{\lambda(v)},\bar{\mu}_{\lambda(u)} \right) =1$$
and 
$$w \left(\bar{\nu}_{\lambda(u)}, \bar{\mu}_{\lambda(v)} \right)  = w \left( \bar{\mu}_{\lambda(v)}, \bar{\nu}_{\lambda(u)} \right)=1$$
in $F(\Delta)$ for all $\{u,v\} \in E(\Gamma)$. But this is clear from the definition of $F(\Delta)$ and from the fact that $\lambda$ is a graph-morphism. 
\end{proof}

A more delicate observation is that, conversely, every nontrivial group-morphism $F(\Gamma) \to F(\Delta)$ is induced by a graph-morphism $\Gamma \to \Delta$ essentially in a unique way. This is the content of our next statement, which constitutes the main result of this section. 

\begin{thm}\label{thm:Big}
Let $\Gamma$ and $\Delta$ be two connected graphs. Assume that $\Gamma$ contains at least two vertices. For every nontrivial group-morphism $\varphi : F(\Gamma ) \to F(\Delta)$, there exist an element $g \in F(\Delta)$ and a graph-morphism $\hat{\varphi} : \Gamma \to \Delta$ such that $\varphi = \mathrm{ad}_g \circ F(\hat{\varphi})$. Moreover, $\varphi$ is surjective if and only if $\hat{\varphi}$ is surjective. 
\end{thm}

The rest of the section is dedicated to the proof of this theorem. As a first step, we show how to recover a graph $\Gamma$ from the corresponding group $F(\Gamma)$. For this, define $\Lambda_{\Gamma}$ as the graph 
\begin{enumerate}
	\item whose vertices are the conjugacy classes of the subgroups of $F(\Gamma)$ isomorphic to the alternating group $\mathrm{Alt}$;
	\item and whose edges connect two distinct conjugacy classes whenever they admit representatives, say $H_1$ and $H_2$, satisfying $\langle H_1, H_2 \rangle \neq H_1 \ast H_2$. 
\end{enumerate}

Here, $\langle A,B \rangle \neq A \ast B$ means that the canonical morphism $A \ast B \to \langle A, B \rangle$ that sends identically $A$ to $A$ and $B$ to $B$ is not an isomorphism (or equivalently, not injective). 

\begin{lemma}\label{lem:AlgGraph}
The map
$$\left\{ \begin{array}{ccc} V(\Gamma) & \to & V(\Lambda_{\Gamma}) \\ u & \mapsto & [\mathrm{Alt}_u] \end{array} \right.$$
induces a graph-isomorphism $\Gamma \to \Lambda_{\Gamma}$. 
\end{lemma}

\begin{proof}
Let $\Xi : V(\Gamma) \to V(\Lambda_{\Gamma})$ denote our map. We know from Theorem~\ref{thm:SmallNotConj} that $\mathrm{Alt}_u$ and $\mathrm{Alt}_v$ are conjugate in $F(\Gamma)$ if and only if $u=v$, so $\Xi$ is injective. Then, it follows from Theorem~\ref{thm:EllipticSub} that every subgroup in $F(\Gamma)$ isomorphic to $\mathrm{Alt}$ must be a conjugate of $\mathrm{Alt}_u$ for some $u \in V(\Gamma)$, so $\Xi$ is surjective. Finally, notice that, given two vertices $u,v \in V(\Gamma)$, the two conjugacy classes $[\mathrm{Alt}_u]$ and $[\mathrm{Alt}_v]$ are adjacent in $\Lambda_{\Gamma}$ if and only if $\mathrm{Alt}_u, \mathrm{Alt}_v$ are not conjugate and there exists some $g \in F(\Gamma)$ such that $\langle \mathrm{Alt}_u,\mathrm{Alt}_v^g \rangle \neq \mathrm{Alt}_u \ast \mathrm{Alt}_v^g$, which amounts to saying, according to Theorem~\ref{thm:WhenFreeProd} and Corollary~\ref{cor:SmallNotConj}, that $u$ and $v$ are adjacent in $\Gamma$. Thus, $\Xi$ preserves adjacency and non-adjacency. 
\end{proof}

\begin{proof}[Proof of Theorem~\ref{thm:Big}.]
The first step is to verify that 

\begin{claim}\label{claim:Amorphism}
The map
$$\left\{ \begin{array}{ccc} V(\Lambda_{\Gamma}) & \to & V(\Lambda_{\Delta}) \\ \left[ H \right] & \mapsto & \left[ \varphi(H) \right] \end{array} \right.$$
induces a graph-morphism $\Lambda_{\Gamma} \to \Lambda_{\Delta}$. 
\end{claim}

 \smallskip\noindent
We start by noticing that our map, say $\Xi$, is well defined, i.e.\ $\varphi$ sends a subgroup isomorphic to $\mathrm{Alt}$ to a subgroup isomorphic to $\mathrm{Alt}$. Otherwise, there would exist some $u \in V(\Gamma)$ such that $\varphi(\mathrm{Alt}_u)=\{1\}$. Because $\Gamma$ is connected and contains at least two vertices, $u$ has some neighbour $v$. We have
$$1= \varphi(w(\bar{\mu}_u,\bar{\nu}_v))= \varphi \left(  \nu_{v,1} \cdots \nu_{v,n} \right) \text{ where } \nu_{v,1} \cdots \nu_{v,n} \neq 1 \text{ in } \mathrm{Alt}_v.$$
It follows that $\varphi(\mathrm{Alt}_v)=\{1\}$ as well. By applying the same argument, we deduce step by step that $\varphi(\mathrm{Alt}_w)=\{1\}$ for every $w \in V(\Gamma)$, hence $\varphi$ is trivial. Thus, we have proved that $\Xi$ is well defined.

\smallskip\noindent
It remains to verify that $\Xi$ preserves adjacency. So consider an edge in $\Lambda_{\Gamma}$, say between $[\mathrm{Alt}_u]$ and $[\mathrm{Alt}_v]$ for some adjacent $u,v \in V(\Gamma)$. We have the commutative diagram

\[
\xymatrix{
\mathrm{Alt}_u \ast \mathrm{Alt}_v \ar[rr] \ar[dd]^\varphi & & \langle \mathrm{Alt}_u, \mathrm{Alt}_v \rangle \ar[dd]^\varphi  \\ \\ \varphi( \mathrm{Alt}_u ) \ast \varphi(\mathrm{Alt}_v) \ar[rr] & & \langle \varphi(\mathrm{Alt}_u), \varphi(\mathrm{Alt}_v) \rangle
}
\]

\smallskip\noindent
We know that the top horizontal arrow is not an isomorphism, by definition of adjacency in $\Lambda_{\Gamma}$. Consequently, since the left vertical arrow is an isomorphism, the bottom horizontal arrow cannot be an isomorphism either, i.e.\ $\langle \varphi(\mathrm{Alt}_u) , \varphi(\mathrm{Alt}_v) \rangle \neq \varphi(\mathrm{Alt}_u)  \ast \varphi(\mathrm{Alt}_v)$. Notice that we have proved the following observation, which we record for future use:

\begin{fact}\label{fact:NotFreeProd}
If $\langle \mathrm{Alt}_u,\mathrm{Alt}_v \rangle \neq \mathrm{Alt}_u \ast \mathrm{Alt}_v$, then $\langle \varphi(\mathrm{Alt}_u) , \varphi(\mathrm{Alt}_v) \rangle \neq \varphi(\mathrm{Alt}_u) \ast \varphi(\mathrm{Alt}_v)$.
\end{fact}

\smallskip\noindent
It follows from Theorem~\ref{thm:WhenFreeProd} that either $[\varphi(\mathrm{Alt}_u)]$ and $[\varphi(\mathrm{Alt}_v)]$ are adjacent in $\Lambda_{\Delta}$ or $\varphi(\mathrm{Alt}_u) = \varphi(\mathrm{Alt}_v)$. But, as a consequence of Fact~\ref{fact:EveryTrivial} below, the latter case cannot occur. This concludes the proof of Claim~\ref{claim:Amorphism}. 

\begin{fact}\label{fact:EveryTrivial}
Every morphism 
$$\left\langle \mathrm{Alt}_u, \mathrm{Alt}_v \mid \begin{array}{l} w \left( \bar{\mu}_u, \bar{\nu}_v \right)=w \left( \bar{\nu}_v,\bar{\mu}_u \right) =1 \\ w \left(\bar{\nu}_u, \bar{\mu}_v \right)  = w \left( \bar{\mu}_v, \bar{\nu}_u \right)=1 \end{array} \right\rangle \to \mathrm{Alt}$$
is trivial. 
\end{fact}

\smallskip\noindent
If there exists such a morphism $\eta$ that is nontrivial, then $\eta$ has to send $\mathrm{Alt}_u$ and $\mathrm{Alt}_v$ both isomorphically to $\mathrm{Alt}$. So we have the equality
$$w \left( \eta(\bar{\mu}_u), \eta( \bar{\nu}_v) \right)= 1 \text{ in } \mathrm{Alt}.$$
Recall that every isomorphism $\mathrm{Alt}(X) \to \mathrm{Alt}(Y)$ is induced by a bijection $X \to Y$. As a consequence, the $\eta(\mu_{u,i})$ for $2 \leq i \leq n$ are cycles of length $2i-1$ with nested supports, $\eta(\mu_{u,1})$ is a cycle of full support, and the $\eta(\nu_{v,i})$ for $1 \leq i \leq n$ are $3$-cycles with pairwise disjoint supports. Notice that the $\eta(\nu_{v,i})$ for $1 \leq i \leq n$ all fix pointwise some subset $I \subset \{1, \ldots, 6n+1 \}$ of size $\geq (6n+1)-3n = 3n+1$. Similarly, the $\eta(\mu_{u,i})$ for $2 \leq i \leq n$ all fix pointwise some subset $J \subset \{1, \ldots, 6n+1\}$ of size $\geq (6n+1)-(2n+1)= 4n$.  Since 
$$|I \cap J| \geq |I| + |J| - (6n+1) \geq (3n+1) + 4n - (6n+1)= n,$$
we know that $I \cap J$ is nonempty, i.e.\ there exists $p \in \{1, \ldots, 6n+1\}$ that is fixed by all the $\eta(\mu_{u,i})$ for $2 \leq i \leq n$ and by all the $\eta(\nu_{v,i})$ for $1 \leq i \leq n$. As a consequence,
$$p= w( \eta(\bar{\mu}_u), \eta( \bar{\nu}_v) )\cdot p =   \eta(\mu_{u,1}) \eta(\nu_{v,1}) \cdots \eta(\mu_{u,n}) \eta(\nu_{v,n}) \cdot p = \eta(\mu_{u,1}) \cdot p \neq p,$$
a contradiction. This proves Fact~\ref{fact:EveryTrivial}. 

\smallskip\noindent
By combining Claim~\ref{claim:Amorphism} with Lemma~\ref{lem:AlgGraph}, one gets a graph-morphism $\hat{\varphi} : \Gamma \to \Delta$ defined by
$$u \mapsto v \text{ such that } [\mathrm{Alt}_v]= [ \varphi(\mathrm{Alt}_u)].$$
Thus, for every $u \in V(\Gamma)$, we know that $ \varphi(\mathrm{Alt}_u)$ is conjugate to $\mathrm{Alt}_{\hat{\varphi}(u)}$ in $F(\Delta)$, say $\varphi(\mathrm{Alt}_u)= g_u \mathrm{Alt}_{\hat{\varphi}(u)} g_u^{-1}$ for some $g_u \in F(\Delta)$. 

\begin{claim}\label{claim:HatConj}
For every edge $\{u,v\} \in E(\Gamma)$, there exist $a_u \in \mathrm{Alt}_{\hat{\varphi}(u)}$ and $a_v \in \mathrm{Alt}_{\hat{\varphi}(v)}$ such that $g_ua_u=g_va_v$ and
$$\varphi(\sigma_x)= (g_xa_x) \cdot \sigma_{\hat{\varphi}(x)} \cdot (g_xa_x)^{-1}$$
for $x \in \{u,v\}$ and $\sigma \in \mathrm{Alt}$. 
\end{claim}

\smallskip\noindent
We know from Fact~\ref{fact:NotFreeProd} that
$$\langle g_u \mathrm{Alt}_{\hat{\varphi}(u)} g_u^{-1}, g_v \mathrm{Alt}_{\hat{\varphi}(v)} g_v^{-1} \rangle = \langle \varphi (\mathrm{Alt}_u), \varphi(\mathrm{Alt}_v) \rangle $$
differs from 
$$\varphi(\mathrm{Alt}_u) \ast \varphi(\mathrm{Alt}_v) = g_u \mathrm{Alt}_{\hat{\varphi}(u)} g_u^{-1} \ast g_v \mathrm{Alt}_{\hat{\varphi}(v)} g_v^{-1},$$
hence $g_v^{-1}g_u \in \mathrm{Alt}_{\hat{\varphi}(v)} \mathrm{Alt}_{\hat{\varphi}(u)}$ according to Theorem~\ref{thm:WhenFreeProd}. Thus, there exist $a_u \in \mathrm{Alt}_{\hat{\varphi}(u)}$ and $a_v \in \mathrm{Alt}_{\hat{\varphi}(v)}$ such that $g_ua_u=g_va_v$. In order to shorten the notation, let $g$ denote this common element. We have 
$$w \left( g^{-1} \varphi( \bar{\mu}_u) g, g^{-1} \varphi ( \bar{\nu}_v ) g\right) = 1 \text{ in } \langle \mathrm{Alt}_{\hat{\varphi}(u)}, \mathrm{Alt}_{\hat{\varphi}(v)} \rangle,$$
which implies, according to Theorem~\ref{thm:ShortestRelation}, that the word $w \left( g^{-1} \varphi( \bar{\mu}_u) g, g^{-1} \varphi ( \bar{\nu}_v ) g\right)$ is a cyclic permutation of a relator or of the inverse of a relator. Such a relator has to be 
$$w\left( \bar{\mu}_{\hat{\varphi}(u)}, \bar{\nu}_{\hat{\varphi}(v)} \right), \text{ or } w\left( \bar{\mu}_{\hat{\varphi}(v)}, \bar{\nu}_{\hat{\varphi}(u)} \right), \text{ or } w\left(\bar{\nu}_{\hat{\varphi}(u)},  \bar{\mu}_{\hat{\varphi}(v)} \right), \text{ or } w\left(\bar{\nu}_{\hat{\varphi}(v)},  \bar{\mu}_{\hat{\varphi}(u)} \right)$$
By comparing the sequences of the orders of the consecutive syllables in all the words involved, we find that the syllables of the word $w \left( g^{-1} \varphi( \bar{\mu}_u) g, g^{-1} \varphi ( \bar{\nu}_v ) g\right)$ that belong to $\mathrm{Alt}_{\hat{\varphi}(u)}$ must be, in this order, $\mu_{\hat{\varphi}(u),1}, \ldots, \mu_{\hat{\varphi}(u),n}$, hence
$$\varphi(\mu_{u,i})= (g_ua_u) \cdot \mu_{\hat{\varphi}(u),i} \cdot (g_ua_u)^{-1}$$
for every $i \in \{1, \ldots, n\}$. Because $\mu_{\hat{\varphi}(u),1}$ and $\mu_{\hat{\varphi}(u),2}$ generate $\mathrm{Alt}_{\hat{\varphi}(u)}$, the desired conclusion follows, namely
$$\varphi(\sigma_u)= (g_ua_u) \cdot \sigma_{\hat{\varphi}(u)} \cdot (g_ua_u)^{-1}$$
for every $\sigma \in \mathrm{Alt}$. Symmetrically, by exchanging the roles played by $u$ and $v$, we also obtain that
$$\varphi(\sigma_v)= (g_va_v) \cdot \sigma_{\hat{\varphi}(v)} \cdot (g_va_v)^{-1}$$
for every $\sigma \in \mathrm{Alt}$. The proof of Claim~\ref{claim:HatConj} is complete. 

\smallskip\noindent
A priori, the element $a_u \in \mathrm{Alt}_{\hat{\varphi}(u)}$ given by Claim~\ref{claim:HatConj} depends on the edge $\{u,v\}$ under consideration. Let us justify that this is not the case. Given a vertex $u \in V(\Gamma)$ that belongs to two edges $\{u,v\},\{u,w\} \in E(\Gamma)$, let $a_u,a_u' \in \mathrm{Alt}_{\hat{\varphi}(u)}$ denote the elements given by Claim~\ref{claim:HatConj} for $\{u,v\}$ and $\{u,w\}$ respectively. We have
$$(g_ua_u) \cdot \sigma_{\hat{\varphi}(u)} \cdot (g_ua_u)^{-1} = \varphi(\sigma_{u}) = (g_ua_u') \cdot \sigma_{\hat{\varphi}(u)} \cdot (g_ua_u')^{-1} $$
for every $\sigma \in \mathrm{Alt}$. This implies that $a_u'a_u^{-1}$ belongs to the centre of $\mathrm{Alt}_{\hat{\varphi}(u)}$, which is trivial. Hence $a_u=a_u'$, as claimed. 

\smallskip\noindent
Thus, for every vertex $u \in V(\Gamma)$, we have two elements $g_u \in F(\Delta)$ and $a_u \in \mathrm{Alt}_{\hat{\varphi}(u)}$ such that
$$\varphi(\sigma_u) = (g_ua_u) \cdot \sigma_{\hat{\varphi}(u)} \cdot (g_ua_u)^{-1} \text{ for every } \sigma \in \mathrm{Alt}.$$
Moreover, for every edge $\{u,v\} \in E(\Gamma)$, we have $g_ua_u=g_va_v$. Thus, all the $g_ua_u$ for $u \in V(\Gamma)$ define the same element of $F(\Delta)$, say $g$, and we have 
$$\varphi(\sigma_u) = g \cdot \sigma_{\hat{\varphi}(u)} \cdot g^{-1} \text{ for every } \sigma \in \mathrm{Alt},$$
which precisely means that $\varphi = \mathrm{ad}_g \circ F(\hat{\varphi})$, as desired. 

\smallskip\noindent
Finally, let us turn to the surjectivity of $\varphi$ and $\hat{\varphi}$.  We have
$$\varphi(F(\Gamma)) = \varphi \left( \langle \mathrm{Alt}_u, u \in V(\Gamma) \rangle \right) = \left\langle \mathrm{Alt}_{\hat{\varphi}(u)}, u \in V(\Gamma) \right\rangle^g . $$
We conclude from Theorem~\ref{thm:ProperSubProd} that $\varphi$ is surjective (i.e.\ $\varphi(F(\Gamma))= F(\Delta)$) if and only if $\hat{\varphi}$ is surjective (i.e.\ $\hat{\varphi}(V(\Gamma)) = V(\Delta)$). 
\end{proof}

\subsection{Additional properties of the construction}\label{Sec3_additional_properties}

\label{sec:construction-verification}
We use the presentation above with $n=100$ and write
$A_v=\mathrm{Alt}_v$. The same presentation defines $F(\Gamma)$
for arbitrary simple graphs, including disconnected graphs, with
$F(\varnothing)=1$, the trivial group; this extension is used only for
induced subgraphs. 

\begin{claim}\label{add:structural}
For every nonempty simple graph $\Gamma$, every finite subgroup of
$F(\Gamma)$ is contained in a conjugate of a vertex group, and the
family $(A_v)_{v\in V(\Gamma)}$ is malnormal: if
$A_u\cap gA_vg^{-1}\ne1$, then $u=v$ and $g\in A_v$.
\end{claim}

\begin{proof}
This is a consequence of Theorems~\ref{thm:EllipticSub} and~\ref{thm:SmallNotConj}, which apply as mentioned in the previous subsection. 
\end{proof}

\begin{claim}\label{add:support}
For every simple graph $\Gamma$ and $S\subseteq V(\Gamma)$, the
canonical map $F(\Gamma[S])\to F(\Gamma)$ is injective; we identify
$F(\Gamma[S])$ with its image $\langle A_s:s\in S\rangle$.
Moreover, $A_v\cap F(\Gamma[S])=1$ whenever $v\notin S$.
\end{claim}

\begin{proof}
Let $g \in \mathrm{ker}(F(\Gamma[S]) \to F(\Gamma))$. Up to replacing $g$ with a conjugate, we can represent $g$ as a cyclically reduced word $w$ with syllables in $\mathrm{Alt}_s$ for $s \in S$. Because $g$ is trivial in $F(\Gamma)$, $w$ labels a loop $\gamma$ in the Cayley graph of $F(\Gamma)$. According to Corollary~\ref{cor:LabelClique} and Theorem~\ref{thm:OverlappingSpurShell}, either $\gamma$ is a single vertex or an isometrically embedded cycle, which amounts to saying that $w$ is empty or a relator of $F(\Gamma)$, in which case $g$ is clearly trivial in $F(\Gamma[S])$; or $\gamma$ contains a spur, or a spike, or a bud. Notice that, because $w$ is cyclically reduced, $\gamma$ cannot contain a spur or a spike. If $\gamma$ contains a bud, then it can be shortened by bypassing the convex cycle that contains the bud, which amounts to saying that $w$ can be shortened by applying a relator of $F(\Gamma)$ that contains at least half of its syllables in $w$. Since such a relator is also a relator for $F(\Gamma[S])$ (its syllables belong to the vertex groups of two adjacent vertices of $\Gamma$, which must both lie in $S$), it follows that $w$ can be shortened in $F(\Gamma[S])$ as well. After finitely many iterations, we conclude that $g$ must be trivial in $F(\Gamma[S])$. This concludes the proof of the first assertion of our claim. The second assertion is Theorem~\ref{thm:ProperSubProd}. 
\end{proof}

\begin{lemma}\label{add:normal-form}
For $\Gamma,\Delta\in\mathsf{Graphs}$, the expression
$\varphi=\operatorname{ad}_gF(f)$ in Theorem~\ref{thm:Big} is
unique. It is injective if and only if $f$ is an induced embedding,
and surjective if and only if $f$ is vertex-surjective.
Every nontrivial homomorphism between such groups has image with
trivial centralizer in its target.
\end{lemma}

\begin{proof}
Let $\varphi : F(\Gamma) \to F(\Delta)$ be a nontrivial morphism. From the decomposition $\varphi = \mathrm{ad}_g \circ F(f)$, we know that the image of $\varphi$ is $g \langle \mathrm{Alt}_u \mid u \in V( f(\Gamma)) \rangle g^{-1}$. If $z$ centralizes this image, then it follows from the malnormality given by Claim~\ref{add:structural} that we must have $z \in g \mathrm{Alt}_u g^{-1}$ for an arbitrary $u \in V( f(\Gamma))$. But the centre of $\mathrm{Alt}_u$ is trivial, so $z$ must be trivial. 

\smallskip\noindent
This proves the last part of the lemma. The assertion regarding the surjectivity is given by Theorem~\ref{thm:Big}. If $f$ is an induced embedding, then $F(f)$ is injective by Claim~\ref{add:support}. If $f$ identifies two vertices (resp.\ sends two non-adjacent vertices to adjacent ones), then $F(f)$ is not injective as a consequence of  Corollary~\ref{cor:InterFactor} (resp.\ Claim~\ref{add:support}). Thus, $\varphi$ is injective if and only if $f$ is an induced embedding, as desired.

\medskip \noindent
Finally, assume that $h \in F(\Delta)$ and $k : \Gamma \to \Delta$ are such that $\varphi$ also decomposes as $\mathrm{ad}_h \circ F(k)$. For every $u \in V(\Gamma)$, we have
$$g \mathrm{Alt}_{f(u)} g^{-1}= \varphi( \mathrm{Alt}_u) = h \mathrm{Alt}_{k(u)} h^{-1}.$$
As a consequence of the malnormality provided by Claim~\ref{add:structural}, it follows that $f(u)=k(u)$ and $h^{-1}g \in \mathrm{Alt}_{f(u)}$ for every $u \in V(\Gamma)$. This already implies that $f=k$. Since, given an arbitrary $u \in V(\Gamma)$, we also have
$$g \sigma_{f(u)} g^{-1}= \varphi(\sigma_u) = h \sigma_{k(u)} h^{-1}$$
for every $\sigma \in \mathrm{Alt}$, it follows that $h^{-1}g$ has to belong to the centre of $\mathrm{Alt}_{f(u)}$, which is trivial, hence $g=h$, as desired. 
\end{proof}

\begin{lemma}\label{group:finite-normal}\label{add:no-finite-image}
For $\Gamma\in\mathsf{Graphs}$, the group $F(\Gamma)$ is infinite,
perfect and centreless, and has no nontrivial finite normal subgroup.
Every homomorphism $F(\Gamma)\to A$ is trivial. If $\Gamma$ is
infinite, then $|F(\Gamma)|=|V(\Gamma)|$.
\end{lemma}

\begin{proof}
We know from Theorem~\ref{thm:EllipticSub} that every finite subgroup of $F(\Gamma)$ is contained, up to conjugacy, in an $\mathrm{Alt}_u$ for some $u \in V(\Gamma)$. Consequently, $F(\Gamma)$ is finite if and only if it coincides with $\mathrm{Alt}_u$ for some $u \in V(\Gamma)$. But we also know from Claims~\ref{add:structural} and~\ref{add:support} that, given two distinct vertices $u,v \in V(\Gamma)$, $\mathrm{Alt}_u$ and $\mathrm{Alt}_v$ are two nontrivial subgroups with trivial intersection. Therefore, $F(\Gamma)$ cannot be finite.

\smallskip\noindent
In fact, we can compute its cardinality. If $\Gamma$ is finite, then $F(\Gamma)$ is an infinite finitely presented group, so it is countably infinite. Otherwise, if $\Gamma$ is infinite, $|F(\Gamma)| \geq |V(\Gamma)|$ because the $\mathrm{Alt}_u \backslash \{1\}$ for $u \in V(\Gamma)$ are pairwise disjoint according to Claim~\ref{add:structural}. Since $F(\Gamma)$ is generated by the $\mathrm{Alt}_u$ ($u \in V(\Gamma)$), we also have
$$|F(\Gamma)| \leq \Big| \bigcup\limits_{k \in \mathbb{N}} \Big( \bigcup\limits_{u \in V(\Gamma)} \mathrm{Alt}_u \Big)^k \Big| =|V(\Gamma)|,$$
hence $|F(\Gamma)|= |V(\Gamma)|$ as claimed. 

\smallskip\noindent
The fact that $F(\Gamma)$ is perfect follows from the fact that this group is generated by perfect subgroups, namely the $\mathrm{Alt}_u$ for $u \in V(\Gamma)$.  

\smallskip\noindent
Now, let $z \in F(\Gamma)$ be a central element. Given an arbitrary vertex $u \in V(\Gamma)$, we have $z\mathrm{Alt}_u z^{-1}= \mathrm{Alt}_u$, so it follows from the malnormality provided by Claim~\ref{add:structural} that $z$ belongs to $\mathrm{Alt}_u$. But the centre of $\mathrm{Alt}_u$ is trivial, so $z$ must be trivial. We conclude, as desired, that the centre of $F(\Gamma)$ is trivial.

\smallskip\noindent
Next, let $N \lhd F(\Gamma)$ be a finite normal subgroup. As a consequence of Theorem~\ref{thm:EllipticSub}, $N$ is contained in $\mathrm{Alt}_u$ for some $u \in V(\Gamma)$. Given an element $g \notin \mathrm{Alt}_u$, we have
$$N = N \cap gNg^{-1} \subseteq \mathrm{Alt}_u \cap g \mathrm{Alt}_u g^{-1}= \{1\},$$
where the last equality is justified by Claim~\ref{add:structural}. Thus, $N$ must be trivial. 

\smallskip\noindent
Finally, the fact that every homomorphism $F(\Gamma) \to A$ is trivial follows by Fact~\ref{fact:EveryTrivial}.
\end{proof}

\section{Applications to category theory}\label{sec_4}

\label{sec:category}

\subsection{The functor and image factorizations}

We first fix the notation for the groups $F(\Gamma)$ and recall what
we need from Section~\ref{sec:anthony}. Let $\Gamma$ be a graph. The
group $F(\Gamma)$ is generated by subgroups $A_v$, for
$v\in V(\Gamma)$, each of which is a copy of the alternating group
$A=\operatorname{Alt}_{601}$; we call them the \emph{vertex groups},
and for $a\in A$ we write $a_v$ for the copy of $a$ in $A_v$. The
defining relations of $F(\Gamma)$ are the relations of the groups
$A_v$ together with four relators for each edge $\{u,v\}$ of
$\Gamma$, which are words in the elements of $A_u$ and $A_v$. For a
map of graphs $f:\Gamma\to\Delta$, the homomorphism
$F(f):F(\Gamma)\to F(\Delta)$ is defined on the generators by
\begin{equation}\label{eq:F-on-maps}
 F(f)(a_v)=a_{f(v)}\qquad(v\in V(\Gamma),\ a\in A);
\end{equation}
it is well defined because $f$ sends edges to edges, and hence the
four relators of an edge of $\Gamma$ to the four relators of an edge
of $\Delta$. For a set $S$ of vertices of $\Delta$ we write
$A_S=\langle A_v:v\in S\rangle$ for the subgroup of $F(\Delta)$
generated by the vertex groups at the vertices in $S$.
By~\eqref{eq:F-on-maps}, and since $F(\Gamma)$ is generated by its
vertex groups,

\begin{equation}\label{eq:image-of-F}
 F(f)(F(\Gamma))=A_{f(V(\Gamma))}.
\end{equation}
By Claim~\ref{add:support}, the subgroup $A_S$ is the isomorphic
image of $F(\Delta[S])$ under the homomorphism induced by the
inclusion of the induced subgraph $\Delta[S]$, and
$A_v\cap A_S=1$ for every vertex $v\notin S$. Since the vertex groups
are nontrivial, it follows that, for all $S,T\subseteq V(\Delta)$,
\begin{equation}\label{eq:support-inclusion}
 A_S\subseteq A_T\quad\Longleftrightarrow\quad S\subseteq T.
\end{equation}
We now prove Theorem~\ref{intro:almost}.

\begin{proof}[Proof of Theorem~\ref{intro:almost}]
\smallskip\noindent
By~\eqref{eq:F-on-maps} we have $F(\mathrm{id}_\Gamma)=\mathrm{id}$
and $F(f'f)=F(f')F(f)$ on the generators, so that $F$ is a functor.
Let $\Gamma$ and $\Delta$ be graphs in $\mathsf{Graphs}$. A
homomorphism of the form $\operatorname{ad}_gF(f)$ is not trivial,
because $F(f)$ maps each vertex group $A_v$ isomorphically onto
$A_{f(v)}$. By Theorem~\ref{thm:Big}, every nontrivial homomorphism
$F(\Gamma)\to F(\Delta)$ is of the form $\operatorname{ad}_gF(f)$,
and by Lemma~\ref{add:normal-form} the pair $(g,f)$ is unique. Hence
the map of the statement is a bijection. Since
$\operatorname{ad}_g$ is an automorphism of $F(\Delta)$, the
criteria for surjectivity and injectivity are those of
Lemma~\ref{add:normal-form}. The functor is faithful, since $F(f)$
corresponds to the pair $(1,f)$.

\smallskip\noindent
Suppose that $\varphi:F(\Gamma)\to F(\Delta)$ is an isomorphism. It
is not trivial, so that $\varphi=\operatorname{ad}_gF(f)$ for a map
of graphs $f$. By the two criteria, $f$ is a vertex-surjective
induced embedding, that is, an isomorphism of graphs. Conversely, if
$\Gamma\cong\Delta$ then $F(\Gamma)\cong F(\Delta)$, because $F$ is a
functor. Finally, $|F(\Gamma)|=|V(\Gamma)|$ for every infinite graph
$\Gamma$, by Lemma~\ref{add:no-finite-image}.
\end{proof}

We next describe the epimorphisms, the monomorphisms and the regular
monomorphisms of the category $\mathsf{Graphs}$; this is
Lemma~\ref{prop:graph-morphism-classes} below. Its proof uses an
auxiliary graph, the double of a graph along a set of vertices, which
is needed again later: in the proof of
Lemma~\ref{pro:epi-image-criterion}, in the statement of
Lemma~\ref{pro:induced-image-factorization}(2), and in the proof of
Theorem~\ref{intro:topological} (the reduction to level maps and
Steps~2 and~3). We therefore define it first.

\begin{figure}[ht]
\centering
\begin{tikzpicture}[vertex/.style={circle,fill,inner sep=1.4pt}]
\node[vertex,label={left:$0$}] (a0) at (0,-0.65) {};
\node[vertex,label={right:$1$}] (a1) at (1.3,-0.65) {};
\node[vertex,label={right:$2$}] (a2) at (1.3,0.65) {};
\node[vertex,label={left:$3$}] (a3) at (0,0.65) {};
\draw (a0)--(a1)--(a2)--(a3)--(a0);
\draw[dashed,rounded corners=5pt] (-0.5,-0.95) rectangle (1.8,-0.35);
\node at (-0.8,-0.65) {$S$};
\node at (0.65,-2) {$\Delta$};
\draw[->] (2.6,0.2) -- node[above] {$\iota^{\Delta,S}_0$} (4.2,0.2);
\draw[->] (2.6,-0.2) -- node[below] {$\iota^{\Delta,S}_1$} (4.2,-0.2);
\node[vertex,label={left:$0$}] (b0) at (5.4,0) {};
\node[vertex,label={right:$1$}] (b1) at (6.7,0) {};
\node[vertex,label={right:$2_0$}] (b2) at (6.7,1.3) {};
\node[vertex,label={left:$3_0$}] (b3) at (5.4,1.3) {};
\node[vertex,label={right:$2_1$}] (c2) at (6.7,-1.3) {};
\node[vertex,label={left:$3_1$}] (c3) at (5.4,-1.3) {};
\draw (b0)--(b1)--(b2)--(b3)--(b0);
\draw (b1)--(c2)--(c3)--(b0);
\draw[dashed,rounded corners=5pt] (4.9,-0.3) rectangle (7.2,0.3);
\node at (7.5,0) {$S$};
\node at (6.05,-2) {$\mathrm D(\Delta,S)$};
\end{tikzpicture}
\caption{The double $\mathrm D(\Delta,S)$ of
Definition~\ref{def:double}, when $\Delta$ is a cycle with four
vertices $0,1,2,3$ and $S=\{0,1\}$. The vertices of $S$, enclosed by
the dashed line, and the edge $\{0,1\}$ are common to the two copies
of $\Delta$; for $v\notin S$, the vertex
$\iota^{\Delta,S}_\varepsilon(v)$ is labelled $v_\varepsilon$.}
\label{fig:double}
\end{figure}
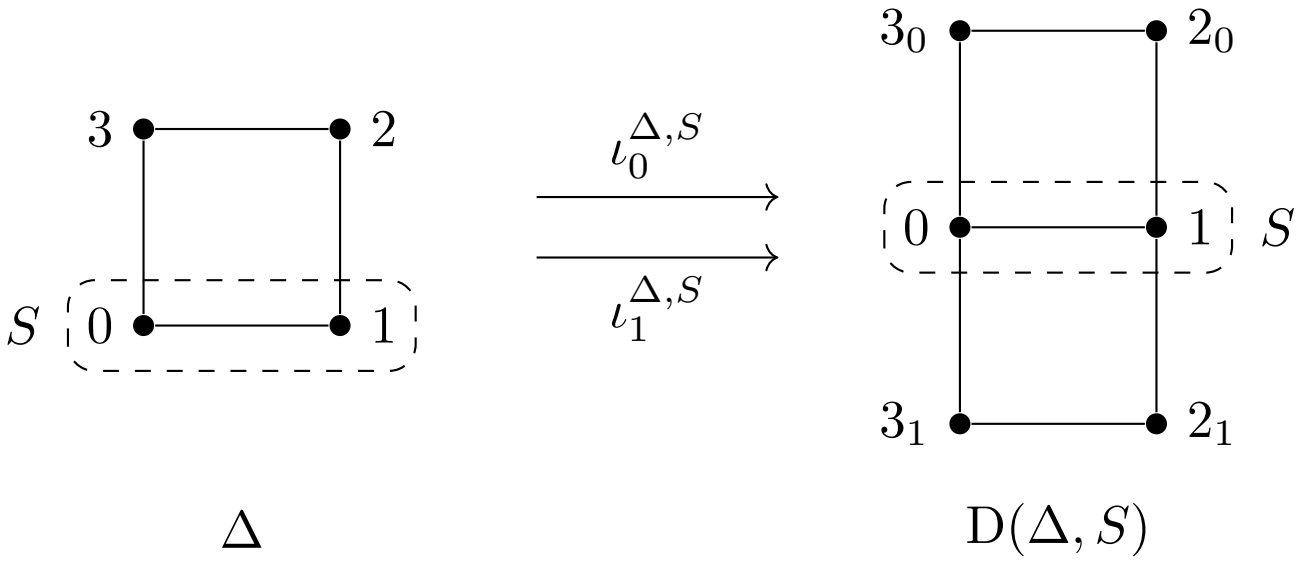

\begin{definition}\label{def:double}
\smallskip\noindent
Let $\Delta$ be a graph in $\mathsf{Graphs}$ and let $S$ be a nonempty
set of vertices of $\Delta$. The \emph{double of $\Delta$ along $S$}
is the graph $\mathrm D(\Delta,S)$ obtained from two disjoint copies
of $\Delta$ by identifying the two copies of each vertex in $S$; its
edges are the edges of the two copies. It is a simple connected
graph, so that it belongs to $\mathsf{Graphs}$, and the inclusions of
the two copies are maps of graphs
$\iota^{\Delta,S}_0,\iota^{\Delta,S}_1:\Delta\to\mathrm D(\Delta,S)$
such that
\begin{equation}\label{eq:double}
 \iota^{\Delta,S}_0(v)=\iota^{\Delta,S}_1(v)
 \quad\Longleftrightarrow\quad v\in S.
\end{equation}
Hence a map of graphs $h:\Theta\to\Delta$ satisfies
$\iota^{\Delta,S}_0h=\iota^{\Delta,S}_1h$ if and only if all its
values lie in $S$. An example is drawn in Figure~\ref{fig:double}.
\end{definition}

\begin{remark}\label{rem:double-map}
\smallskip\noindent
We record for later use that the construction of the double is
compatible with maps of graphs. Let $\Delta$ and $S$ be as in
Definition~\ref{def:double}, and let $\Delta'$ be a graph in
$\mathsf{Graphs}$. If $q:\Delta'\to\Delta$ is a map of graphs and
$S'$ is a nonempty set of vertices of $\Delta'$ with
$q(S')\subseteq S$, then $q$ induces a unique map of graphs
\begin{equation}\label{eq:double-map}
 \mathrm D(q):\mathrm D(\Delta',S')\longrightarrow\mathrm D(\Delta,S)
 \quad\text{with}\quad
 \mathrm D(q)\,\iota^{\Delta',S'}_\varepsilon
 =\iota^{\Delta,S}_\varepsilon\,q
 \quad(\varepsilon=0,1).
\end{equation}
Indeed, every vertex of $\mathrm D(\Delta',S')$ belongs to one of the
two copies of $\Delta'$, and the prescribed maps agree on $S'$
because $q(S')\subseteq S$. By uniqueness,
$\mathrm D(\mathrm{id})=\mathrm{id}$ and
$\mathrm D(qq')=\mathrm D(q)\mathrm D(q')$ for composable maps of pairs.
\end{remark}

We say that a map of graphs $f:\Gamma\to\Delta$ is \emph{injective on
edges} if the map $\{u,v\}\mapsto\{f(u),f(v)\}$ from $E(\Gamma)$ to
$E(\Delta)$ is injective.

\begin{lemma}\label{prop:graph-morphism-classes}
\smallskip\noindent
In $\mathsf{Graphs}$ the epimorphisms are the vertex-surjective maps,
the monomorphisms are the maps which are injective on edges, and the
regular monomorphisms are the induced embeddings. Every map of graphs
$f:\Gamma\to\Delta$ factors as $f=me$, where
$e:\Gamma\to\Delta[f(V(\Gamma))]$ is the vertex-surjective map
defined by $f$ and $m:\Delta[f(V(\Gamma))]\to\Delta$ is the inclusion
of the induced subgraph; up to a unique isomorphism, this is the only
factorization of $f$ as an epimorphism followed by a regular
monomorphism.
\end{lemma}
\begin{proof}
\smallskip\noindent
For graphs without isolated vertices, the epimorphisms and the
monomorphisms were identified by Fawcett \cite[Theorem~2 and the
preceding paragraph, pp.~740--741]{Fawcett1977}. His arguments apply
to the category $\mathsf{Graphs}$ without changes, and the assertions
on the monomorphisms and on the factorization are easy to verify, the
uniqueness of the factorization being a special case of
Lemma~\ref{lem:epi-regular-mono}(3); we omit the details. We give the
proof only of the assertions on the epimorphisms and on the regular
monomorphisms. It uses the doubles of Definition~\ref{def:double},
which are illustrated in Figure~\ref{fig:double}, and their
property~\eqref{eq:double}.

\smallskip\noindent
\underline{\emph{Epimorphisms}.} A vertex-surjective map is an
epimorphism, because a map of graphs is determined by its values on
the vertices. Conversely, let $f:\Gamma\to\Delta$ be an epimorphism,
and let $S=f(V(\Gamma))$. Then
$\iota^{\Delta,S}_0f=\iota^{\Delta,S}_1f$, hence
$\iota^{\Delta,S}_0=\iota^{\Delta,S}_1$, and $S=V(\Delta)$
by~\eqref{eq:double}.

\smallskip\noindent
\underline{\emph{Regular monomorphisms}.} Let $f:\Gamma\to\Delta$ be
an induced embedding, and let $S=f(V(\Gamma))$. Then
$\iota^{\Delta,S}_0f=\iota^{\Delta,S}_1f$. If $h:\Theta\to\Delta$ is
a map of graphs with $\iota^{\Delta,S}_0h=\iota^{\Delta,S}_1h$, then
all the values of $h$ lie in $S$, so that $h=fh'$ for a unique map
$h'$ from $V(\Theta)$ to $V(\Gamma)$, and $h'$ is a map of graphs
because $f$ reflects adjacency. Thus $f$ is an equalizer of
$\iota^{\Delta,S}_0$ and $\iota^{\Delta,S}_1$, that is, a regular
monomorphism. Conversely, let $f$ be a regular monomorphism, and let
$f=me$ be the factorization of the statement. Since $e$ is an
epimorphism, it is an isomorphism by
Lemma~\ref{lem:epi-regular-mono}(2); hence $f$ is an induced
embedding, as $m$ is.
\end{proof}

\subsection{Inverse systems}

In this subsection we extend $F$ to inverse systems and prove
Theorem~\ref{intro:pro}. We use the notation and the results of
Subsection~\ref{subsec:pro-prelim}. In particular, by
Fact~\ref{lem:pro-functor} the functor $F_{\rm pro}$ sends an inverse
system of graphs $\boldsymbol\Delta=(\Delta_j,q_{jj'},J)$ to the
inverse system of groups
$F_{\rm pro}\boldsymbol\Delta=(F(\Delta_j),F(q_{jj'}),J)$. The
notation $\varprojlim_{j\in J}F(\Delta_j)$ stands for the inverse
limit of this system, which is an actual group and not an inverse
system: its elements are the threads
$\boldsymbol g=(g_j)_{j\in J}$, with $g_j\in F(\Delta_j)$ and
$F(q_{jj'})(g_{j'})=g_j$ for all $j\leq j'$, and they are multiplied
coordinatewise. For a thread $\boldsymbol g$, the inner automorphisms
$\operatorname{ad}_{g_j}$ of the groups $F(\Delta_j)$ form a level
map from $F_{\rm pro}\boldsymbol\Delta$ to itself: indeed
$F(q_{jj'})\operatorname{ad}_{g_{j'}}
=\operatorname{ad}_{g_j}F(q_{jj'})$ for all $j\leq j'$,
by~\eqref{eq:ad-commutes} and because $F(q_{jj'})(g_{j'})=g_j$. We
write
\[
 c_{\boldsymbol g}:F_{\rm pro}\boldsymbol\Delta\longrightarrow
 F_{\rm pro}\boldsymbol\Delta
\]
for the pro-morphism which it gives. Since
$c_{\boldsymbol g}c_{\boldsymbol h}=c_{\boldsymbol g\boldsymbol h}$,
and $c_{\boldsymbol 1}$ is the identity for the thread
$\boldsymbol 1$ of the identity elements, $c_{\boldsymbol g}$ is an
\emph{automorphism} of $F_{\rm pro}\boldsymbol\Delta$ in the category
$\mathsf{Pro}\text{-}\mathsf{Groups}$, with inverse
$c_{\boldsymbol g^{-1}}$. Finally, for inverse systems of
groups $\boldsymbol G$ and $\boldsymbol H$, the \emph{zero
pro-morphism} $0:\boldsymbol G\to\boldsymbol H$ is the pro-morphism
all of whose coordinates are represented by trivial homomorphisms;
its composite with any pro-morphism, on either side, is again zero.

\begin{proof}[Proof of Theorem~\ref{intro:pro}]
\smallskip\noindent
Throughout the proof, $\boldsymbol\Gamma=(\Gamma_i,p_{ii'},I)$ and
$\boldsymbol\Delta=(\Delta_j,q_{jj'},J)$ are inverse systems of
graphs, so that
$F_{\rm pro}\boldsymbol\Gamma=(F(\Gamma_i),F(p_{ii'}),I)$ and
$F_{\rm pro}\boldsymbol\Delta=(F(\Delta_j),F(q_{jj'}),J)$. The letters
$u,v$ denote pro-morphisms of groups and the letters $f,e,s$ denote
pro-morphisms of graphs. 

\smallskip\noindent
\underline{\emph{Step 1: pro-morphisms into a single term}.} Fix $j\in J$.
We claim that the map
$(g,s)\mapsto\operatorname{ad}_g\,F_{\rm pro}(s)$ is a bijection from
the set of the pairs formed by an element $g\in F(\Delta_j)$ and a
pro-morphism of graphs $s:\boldsymbol\Gamma\to c\Delta_j$ onto the
set of the nonzero pro-morphisms from $F_{\rm pro}\boldsymbol\Gamma$
to the constant system $cF(\Delta_j)$; here $\operatorname{ad}_g$ is
regarded as a pro-morphism from $cF(\Delta_j)$ to itself. To prove
the surjectivity, let $w:F_{\rm pro}\boldsymbol\Gamma\to cF(\Delta_j)$ be a
pro-morphism. By Subsection~\ref{subsec:pro-prelim}, $w=[i,h]$ for some
index $i\in I$ and some homomorphism $h:F(\Gamma_i)\to F(\Delta_j)$.
By Theorem~\ref{intro:almost}, either $h$ is trivial, and then $w=0$,
or $h=\operatorname{ad}_gF(a)$ for an element $g\in F(\Delta_j)$ and
a map of graphs $a:\Gamma_i\to\Delta_j$. In the second case, by Fact~\ref{lem:pro-functor} and by~\eqref{eq:postcompose}, we have
\begin{equation}\label{eq:one-coordinate}
 w=[i,\operatorname{ad}_gF(a)]=\operatorname{ad}_g\,F_{\rm pro}(s),
 \qquad\text{where } s=[i,a]:\boldsymbol\Gamma\longrightarrow c\Delta_j,
\end{equation}
which is the required form. To prove the injectivity, and that the
pro-morphisms of this form are not zero, let
$g,g'\in F(\Delta_j)$ and let $a:\Gamma_i\to\Delta_j$ and
$a':\Gamma_{i'}\to\Delta_j$ be maps of graphs.
By~\eqref{eq:single-target-pro-map}, the equality
$[i,\operatorname{ad}_gF(a)]=[i',\operatorname{ad}_{g'}F(a')]$ holds
if and only if there is $k\geq i,i'$ such that
\[
 \operatorname{ad}_gF(ap_{ik})=\operatorname{ad}_{g'}F(a'p_{i'k}).
\]
Both sides are homomorphisms from $F(\Gamma_k)$ to $F(\Delta_j)$ of
the form considered in Theorem~\ref{intro:almost}, and by the
uniqueness of the pair in that theorem they are equal if and only if
$g=g'$ and $ap_{ik}=a'p_{i'k}$. Hence
\[
 [i,\operatorname{ad}_gF(a)]=[i',\operatorname{ad}_{g'}F(a')]
 \quad\Longleftrightarrow\quad
 g=g'\ \text{ and }\ [i,a]=[i',a'].
\]
Similarly, $[i,\operatorname{ad}_gF(a)]=[i',0]$ would mean that
$\operatorname{ad}_gF(ap_{ik})$ is trivial for some $k$, which is
impossible by Theorem~\ref{intro:almost}. This proves the claim.

\smallskip\noindent
\underline{\emph{Step 2: the bijection}.} Let
$u:F_{\rm pro}\boldsymbol\Gamma\to F_{\rm pro}\boldsymbol\Delta$ be a
pro-morphism, and for $j\in J$ let $u_j=\mathrm{pr}_ju$ be its $j$-th
coordinate. By Lemma~\ref{lem:pro-hom}(1) we have
$F(q_{jj'})u_{j'}=u_j$ for all $j\leq j'$. Let $j\leq j'$. If
$u_{j'}=0$, then $u_j=0$. If
$u_{j'}=\operatorname{ad}_{g'}F_{\rm pro}(s')$ is of the
form~\eqref{eq:one-coordinate}, with $g'\in F(\Delta_{j'})$ and
$s':\boldsymbol\Gamma\to c\Delta_{j'}$, then
by~\eqref{eq:ad-commutes}
\begin{equation}\label{eq:coordinate-transition}
 u_j=F(q_{jj'})\operatorname{ad}_{g'}F_{\rm pro}(s')
    =\operatorname{ad}_{F(q_{jj'})(g')}\,F_{\rm pro}(q_{jj'}s'),
\end{equation}
which is again of the form~\eqref{eq:one-coordinate}, and in
particular is not zero. Since any two indices of $J$ have a common
upper bound, either all the coordinates of $u$ are zero, and then
$u=0$ by Lemma~\ref{lem:pro-hom}(2), or none of them is. In the
second case, by Step~1 we can write
$u_j=\operatorname{ad}_{g_j}F_{\rm pro}(s_j)$ for every $j\in J$,
with uniquely determined $g_j\in F(\Delta_j)$ and
$s_j:\boldsymbol\Gamma\to c\Delta_j$.
Comparing~\eqref{eq:coordinate-transition} with this expression of
$u_j$, the uniqueness in Step~1 gives, for all $j\leq j'$,
\[
 F(q_{jj'})(g_{j'})=g_j\qquad\text{and}\qquad q_{jj'}s_{j'}=s_j .
\]
The first family of equalities says that
$\boldsymbol g=(g_j)_{j\in J}$ is a thread, that is, an element of
$\varprojlim_jF(\Delta_j)$. By Lemma~\ref{lem:pro-hom}(2), the second
one says that there is a unique pro-morphism
$f:\boldsymbol\Gamma\to\boldsymbol\Delta$ with $\mathrm{pr}_jf=s_j$
for every $j$. We claim that $u=c_{\boldsymbol g}F_{\rm pro}(f)$.
Indeed, $\mathrm{pr}_jc_{\boldsymbol g}
=\operatorname{ad}_{g_j}\mathrm{pr}_j$ by~\eqref{eq:coordinate}
and~\eqref{eq:postcompose}, and
$\mathrm{pr}_jF_{\rm pro}(f)=F_{\rm pro}(\mathrm{pr}_jf)$ by
Fact~\ref{lem:pro-functor}, so that
\begin{equation}\label{eq:coordinates-of-normal-form}
 \mathrm{pr}_j\bigl(c_{\boldsymbol g}F_{\rm pro}(f)\bigr)
 =\operatorname{ad}_{g_j}F_{\rm pro}(\mathrm{pr}_jf)
 =\operatorname{ad}_{g_j}F_{\rm pro}(s_j)=u_j
\end{equation}
for every $j\in J$, and the claim follows from
Lemma~\ref{lem:pro-hom}(2). Conversely, let $\boldsymbol g$ be any
thread and let $f:\boldsymbol\Gamma\to\boldsymbol\Delta$ be any
pro-morphism. The first equality
in~\eqref{eq:coordinates-of-normal-form} shows that the coordinates
of $c_{\boldsymbol g}F_{\rm pro}(f)$ are of the
form~\eqref{eq:one-coordinate}. By Step~1 they are not zero, and they
determine all the elements $g_j$ and all the coordinates
$\mathrm{pr}_jf$, hence $\boldsymbol g$ and, by
Lemma~\ref{lem:pro-hom}(2), $f$. Therefore the map of the statement
is a bijection.

\smallskip\noindent
\underline{\emph{Step 3: faithfulness and isomorphisms}.} The pro-morphism
$F_{\rm pro}(f)=c_{\boldsymbol 1}F_{\rm pro}(f)$ corresponds to the
pair $(\boldsymbol 1,f)$ under the bijection of Step~2, where
$\boldsymbol 1$ is the trivial thread. Hence $f\mapsto F_{\rm pro}(f)$
is injective, that is, $F_{\rm pro}$ is faithful. By the same
bijection, the nonzero pro-morphisms
$F_{\rm pro}\boldsymbol\Gamma\to F_{\rm pro}\boldsymbol\Delta$ are
the pro-morphisms $c_{\boldsymbol g}F_{\rm pro}(f)$, and two of them
differ by an automorphism $c_{\boldsymbol h}$ of
$F_{\rm pro}\boldsymbol\Delta$ if and only if they have the same $f$.
Thus $f\mapsto F_{\rm pro}(f)$ becomes a bijection after the zero
pro-morphism has been discarded and pro-morphisms which differ by
some $c_{\boldsymbol h}$ have been identified; this is the meaning of
the assertion that $F_{\rm pro}$ is almost full.

\smallskip\noindent
We next compute the composite of two pro-morphisms of this form. Let
$\boldsymbol\Theta=(\Theta_k,r_{kk'},K)$ be a third inverse system of
graphs, let $e:\boldsymbol\Delta\to\boldsymbol\Theta$ be a
pro-morphism represented by a premorphism $(\bar e,\psi)$, with
coordinate maps $e_k:\Delta_{\psi(k)}\to\Theta_k$, and let
$\boldsymbol h$ be a thread of $F_{\rm pro}\boldsymbol\Theta$. Let
$\hat e=\varprojlim F_{\rm pro}(e)$ be the homomorphism from
$\varprojlim_jF(\Delta_j)$ to $\varprojlim_kF(\Theta_k)$ induced by
$F_{\rm pro}(e)$; by~\eqref{eq:limit-of-promorphism} it sends a
thread $\boldsymbol g$ to the thread
$(F(e_k)(g_{\psi(k)}))_{k\in K}$. The pro-morphism
$F_{\rm pro}(e)c_{\boldsymbol g}$ is represented by the premorphism
with coordinate maps $F(e_k)\operatorname{ad}_{g_{\psi(k)}}$, which
by~\eqref{eq:ad-commutes} are equal to
$\operatorname{ad}_{F(e_k)(g_{\psi(k)})}F(e_k)$, the coordinate maps
of a premorphism representing $c_{\hat e(\boldsymbol g)}F_{\rm pro}(e)$.
Hence $F_{\rm pro}(e)c_{\boldsymbol g}
=c_{\hat e(\boldsymbol g)}F_{\rm pro}(e)$, and therefore
\begin{equation}\label{eq:pro-composition}
 \bigl(c_{\boldsymbol h}F_{\rm pro}(e)\bigr)
 \bigl(c_{\boldsymbol g}F_{\rm pro}(f)\bigr)
 =c_{\boldsymbol h\,\hat e(\boldsymbol g)}\,F_{\rm pro}(ef).
\end{equation}

\smallskip\noindent
Now suppose that
$u:F_{\rm pro}\boldsymbol\Gamma\to F_{\rm pro}\boldsymbol\Delta$ is
an isomorphism, with inverse $v$. An identity pro-morphism is not
zero, since it corresponds to the pair
$(\boldsymbol 1,\mathrm{id})$; as $vu$ and $uv$ are identities,
neither $u$ nor $v$ is zero. Write $u=c_{\boldsymbol g}F_{\rm pro}(f)$
and $v=c_{\boldsymbol h}F_{\rm pro}(e)$, with
$f:\boldsymbol\Gamma\to\boldsymbol\Delta$ and
$e:\boldsymbol\Delta\to\boldsymbol\Gamma$.
By~\eqref{eq:pro-composition}, the pro-morphism of graphs
corresponding to $vu=\mathrm{id}$ is $ef$, and the one corresponding
to $uv=\mathrm{id}$ is $fe$. By the uniqueness in Step~2,
$ef=\mathrm{id}_{\boldsymbol\Gamma}$ and
$fe=\mathrm{id}_{\boldsymbol\Delta}$. Hence $f$ is an isomorphism.
This shows that
$F_{\rm pro}\boldsymbol\Gamma\cong F_{\rm pro}\boldsymbol\Delta$
implies $\boldsymbol\Gamma\cong\boldsymbol\Delta$, and, taking
$\boldsymbol g=\boldsymbol 1$, that $f$ is an isomorphism whenever
$F_{\rm pro}(f)$ is. The converse implications hold for every
functor.

\smallskip\noindent
\underline{\emph{Step 4: onto and limit-onto systems}.} By
Theorem~\ref{intro:almost}, the homomorphism $F(p_{ii'})$ is
surjective if and only if $p_{ii'}$ is vertex-surjective. Hence
$\boldsymbol\Gamma$ is onto if and only if
$F_{\rm pro}\boldsymbol\Gamma$ is onto. Suppose now that
$\boldsymbol\Gamma$ is limit-onto, and let $i\in I$. Given a vertex
$v$ of $\Gamma_i$ and an element $a\in A$, choose a thread
$(v_k)_{k\in I}$ of $\boldsymbol\Gamma$ with $v_i=v$.
By~\eqref{eq:F-on-maps}, the elements $a_{v_k}\in F(\Gamma_k)$ form a
thread of $F_{\rm pro}\boldsymbol\Gamma$, whose $i$-th entry is
$a_v$. Thus the image of the $i$-th limit projection of
$F_{\rm pro}\boldsymbol\Gamma$, which is a subgroup of $F(\Gamma_i)$,
contains all the vertex groups; since these generate $F(\Gamma_i)$,
the projection is surjective. Hence $F_{\rm pro}\boldsymbol\Gamma$ is
limit-onto. Conversely, if $F_{\rm pro}\boldsymbol\Gamma$ is
limit-onto, then it is onto by Lemma~\ref{lem:onto-limit-onto}, hence
$\boldsymbol\Gamma$ is onto, and if $I$ has a countable cofinal
subset then $\boldsymbol\Gamma$ is limit-onto by the same lemma.
Finally, since the subcategories of limit-onto systems and of onto
towers are full, all the assertions proved above hold for the
restrictions of $F_{\rm pro}$ to them.
\end{proof}

We now identify the epimorphisms and the regular monomorphisms of
$\mathsf{Pro}\text{-}\mathsf{Graphs}$, and we show how $F_{\rm pro}$
acts on them. By Fact~\ref{pro:level-representation}(2) every
pro-morphism is given by a level map after source and target have
been replaced by isomorphic systems, as in
diagram~\eqref{diag:level-representation}; since the properties which
we consider are invariant under composition with isomorphisms, it is
enough to describe them for level maps.

\begin{lemma}\label{pro:epi-image-criterion}
\smallskip\noindent
Let $\mathsf C$ be one of the categories $\mathsf{Graphs}$ and
$\mathsf{Groups}$, let $\boldsymbol X=(X_i,p_{ii'},I)$ and
$\boldsymbol Y=(Y_i,q_{ii'},I)$ be inverse systems in $\mathsf C$
over the same index set, and let $f:\boldsymbol X\to\boldsymbol Y$ be
the pro-morphism given by a level map $(f_i:X_i\to Y_i)_{i\in I}$.
Then $f$ is an epimorphism of $\mathsf{Pro}\text{-}\mathsf C$ if and
only if for every $i\in I$ there is $i'\geq i$ such that
$q_{ii'}(Y_{i'})\subseteq f_i(X_i)$, where the images are those of
the sets of elements, that is, of the vertex sets when
$\mathsf C=\mathsf{Graphs}$. In particular, if the system
$\boldsymbol Y$ is onto, then $f$ is an epimorphism if and only if
every $f_i$ is onto.
\end{lemma}
\begin{proof}
\smallskip\noindent
For $\mathsf C=\mathsf{Groups}$ this is
\cite[Chapter~II, \S2.1, Theorem~3, pp.~109--111]{MardesicSegal1982}.
The proof for graphs is the same, with the doubles of
Definition~\ref{def:double}, which are illustrated in
Figure~\ref{fig:double}, in place of the auxiliary groups used there;
we give it. Suppose first that $f$ is an epimorphism, and fix
$i\in I$. Let $S=f_i(V(X_i))$, and let
$\iota^{Y_i,S}_0,\iota^{Y_i,S}_1:Y_i\to\mathrm D(Y_i,S)$ be the two
inclusions of $Y_i$ in its double along $S$. Then
$\iota^{Y_i,S}_0f_i=\iota^{Y_i,S}_1f_i$
by~\eqref{eq:double}, and hence, by~\eqref{eq:precompose},
\[
 [i,\iota^{Y_i,S}_0]\,f=[i,\iota^{Y_i,S}_0f_i]
 =[i,\iota^{Y_i,S}_1f_i]=[i,\iota^{Y_i,S}_1]\,f
\]
as pro-morphisms from $\boldsymbol X$ to the constant system
$c\,\mathrm D(Y_i,S)$. Since $f$ is an epimorphism,
$[i,\iota^{Y_i,S}_0]=[i,\iota^{Y_i,S}_1]$, which
by~\eqref{eq:single-target-pro-map} means that
$\iota^{Y_i,S}_0q_{ii'}=\iota^{Y_i,S}_1q_{ii'}$ for some $i'\geq i$.
By~\eqref{eq:double}, this says that
$q_{ii'}(V(Y_{i'}))\subseteq S$.

\smallskip\noindent
The converse implication is proved exactly as for groups in
\cite[Chapter~II, \S2.1, Theorem~3]{MardesicSegal1982}: the argument
given there only uses the fact that two arrows defined on $Y_i$ which
agree on $f_i(X_i)$ agree after composition with a bonding map
$q_{ii'}$ such that $q_{ii'}(Y_{i'})\subseteq f_i(X_i)$. The last
assertion of the lemma
follows, because $q_{ii'}(Y_{i'})=Y_i$ when $\boldsymbol Y$ is onto.
\end{proof}

The next lemma extends to pro-morphisms the induced image
factorization of Lemma~\ref{prop:graph-morphism-classes}. Its
statement is technical, but it is what allows us to speak of the
image of a pro-morphism of graphs, and it is used as follows. In
Proposition~\ref{pro:regular-monomorphisms} it gives the
pro-morphisms which $F_{\rm pro}$ sends to monomorphisms. It is also
used in the statement of Theorem~\ref{intro:topological} and in its
proof in Section~\ref{sec:topological}, where part~(2) gives the
closure of the image of the continuous homomorphism $\widehat F(f)$
and the characterization of the closed topological embeddings.

\begin{lemma}\label{pro:induced-image-factorization}
\smallskip\noindent
Let $f:\boldsymbol\Gamma\to\boldsymbol\Delta$ be a pro-morphism of
graphs.
\begin{enumerate}
\item There are an epimorphism $e$ and a regular monomorphism $m$ of
$\mathsf{Pro}\text{-}\mathsf{Graphs}$ such that $f=me$. Up to a
unique isomorphism, there is only one such factorization; we call it
the \emph{induced image factorization} of $f$.
\item If $f$ is given by a level map
$(f_i:\Gamma_i\to\Delta_i)_{i\in I}$, where
$\boldsymbol\Delta=(\Delta_i,q_{ii'},I)$, put
$S_i=f_i(V(\Gamma_i))$. Then the induced image
factorization of $f$ is obtained by applying
Lemma~\ref{prop:graph-morphism-classes} to every $f_i$: the terms of
the intermediate system $\boldsymbol\Theta$ are the induced subgraphs
$\Theta_i=\Delta_i[S_i]$, its bonding maps are the
restrictions of those of $\boldsymbol\Delta$, and $e$ and $m$ are
given by the level maps consisting of the vertex-surjective maps
$e_i:\Gamma_i\to\Theta_i$ defined by the maps $f_i$ and of the
inclusions $m_i:\Theta_i\to\Delta_i$, respectively. Moreover, the
doubles $\mathrm D_i=\mathrm D(\Delta_i,S_i)$ of
Definition~\ref{def:double} (see Figure~\ref{fig:double}), with the
maps $\mathrm D(q_{ii'})$ of~\eqref{eq:double-map} as bonding maps,
form an inverse system $\boldsymbol{\mathrm D}$ in $\mathsf{Graphs}$,
and $m$ is an equalizer of the two pro-morphisms
$t_0,t_1:\boldsymbol\Delta\to\boldsymbol{\mathrm D}$ given by the
level maps of the inclusions
$\iota^{\Delta_i,S_i}_0,\iota^{\Delta_i,S_i}_1:\Delta_i\to\mathrm D_i$.
\item The pro-morphism $f$ is a regular monomorphism if and only if
the epimorphism $e$ of its induced image factorization is an
isomorphism.
\end{enumerate}
\end{lemma}

We omit the proof, which is similar to the two proofs just given. The
uniqueness in (1) is Lemma~\ref{lem:epi-regular-mono}(3), and by
Fact~\ref{pro:level-representation}(2) the existence in (1) follows
from (2). In (2), $e$ is an epimorphism by
Lemma~\ref{pro:epi-image-criterion}, and the universal property of
$m$ is verified coordinate by coordinate, by means of
Lemma~\ref{lem:pro-hom}(2) and of the property~\eqref{eq:double} of
the doubles, as in the proofs of
Lemmas~\ref{prop:graph-morphism-classes}
and~\ref{pro:epi-image-criterion}. Finally, (3) follows from (1) and
from Lemma~\ref{lem:epi-regular-mono}(2).

\begin{fact}\label{pro:balanced-kernels}
\smallskip\noindent
The category $\mathsf{Pro}\text{-}\mathsf{Groups}$ is balanced
\cite[Chapter~II, \S2.2, Theorem~6, pp.~114--115]{MardesicSegal1982}.
Moreover, a pro-morphism of groups which is given by a level map of
injective homomorphisms is a monomorphism
\cite[Chapter~II, \S2.1, Corollary~1]{MardesicSegal1982}.
\end{fact}

The question whether an arrow which is both a monomorphism and an
epimorphism is an isomorphism is studied in \cite{DydakRuiz1999} for
pro-categories arising in homotopy theory, and monomorphisms and
epimorphisms in more general pro-categories are studied in
\cite{DydakRuiz2007}.

\begin{proposition}\label{pro:epimorphisms-preserved}
\label{pro:regular-monomorphisms}
\smallskip\noindent
Let $f$ be a pro-morphism of graphs. Then $F_{\rm pro}(f)$ is an
epimorphism of $\mathsf{Pro}\text{-}\mathsf{Groups}$ if and only if
$f$ is an epimorphism of $\mathsf{Pro}\text{-}\mathsf{Graphs}$, and
$F_{\rm pro}(f)$ is a monomorphism if and only if $f$ is a regular
monomorphism. In particular, if $f=me$ is the induced image
factorization of $f$, then $F_{\rm pro}(f)=F_{\rm pro}(m)F_{\rm pro}(e)$
is a factorization of $F_{\rm pro}(f)$ as an epimorphism followed by
a monomorphism.
\end{proposition}

We omit the proof, which is a routine verification. By
Fact~\ref{pro:level-representation}(2) one may assume that $f$ is
given by a level map. Then the assertion on epimorphisms follows from
the criterion of Lemma~\ref{pro:epi-image-criterion}, by means
of~\eqref{eq:image-of-F} and~\eqref{eq:support-inclusion}, and the
assertion on monomorphisms follows from
Lemma~\ref{pro:induced-image-factorization}, from
Fact~\ref{pro:balanced-kernels} and from Theorem~\ref{intro:pro}.

\subsection{Colimits, and comparison with Prze\'zdziecki's functor}\label{subsec:comparison}

In this subsection we prove that $F$ preserves all the colimits which
exist in $\mathsf{Graphs}$. This is Theorem~\ref{colim:all-colimits},
which also contains the corresponding assertion on $F_{\rm pro}$; of
the latter we only outline the proof, and for the construction of
limits and colimits in pro-categories in general we refer to
\cite{Isaksen2002}. Then we compare $F$ with Prze\'zdziecki's functor
$P$, which fails to preserve some colimits and some epimorphisms of
$\mathsf{Graphs}$ (Proposition~\ref{compare:old-surjections}). The
proof of Theorem~\ref{colim:all-colimits} needs a description of
\emph{all} the homomorphisms from a group $F(\Gamma)$ to an arbitrary
group $B$, which we now give (Theorem~\ref{colim:hom-description}).
It is expressed by means of a graph attached to $B$, which we first
define.

\begin{notation}\label{colim:linked-notation}
\smallskip\noindent
Let $B$ be a group. Recall that $A=\operatorname{Alt}_{601}$ is the
finite simple group of which the vertex groups are copies. In this
subsection we use $x$ for an element of $A$, since $a$ will denote a
map of graphs. For a vertex $v$ we write $x_v$ for the copy of $x$
in the vertex group $A_v$. Let $0$ and $1$ be the two vertices of
$K_2$, so that $F(K_2)$ is generated by the elements $x_0$ and $x_1$
with $x\in A$.
\begin{enumerate}
\item Two homomorphisms $\alpha,\beta:A\to B$ are \emph{linked} if
there is a homomorphism $F(K_2)\to B$ which sends $x_0$ to
$\alpha(x)$ and $x_1$ to $\beta(x)$, for every $x\in A$; in other
words, if the images under $\alpha$ and $\beta$ of the generators
satisfy in $B$ the four relators of an edge. This relation is
symmetric, because $K_2$ has an automorphism which exchanges its two
vertices.
\item $\mathrm R(A,B)$ is the graph whose vertices are the injective
homomorphisms $A\to B$, two of them being adjacent when they are
linked. It depends on $B$ and on the construction of
Section~\ref{sec:anthony}, that is, on the group $A$ and on the four
relators of an edge; it does not depend on any graph $\Gamma$.
\item $\mathcal C(A,B)$ is the set of those connected components of
$\mathrm R(A,B)$ which have at least two vertices.
\item For a graph $\Gamma$ in $\mathsf{Graphs}$, the symbol
$\coprod_{C\in\mathcal C(A,B)}
\operatorname{Hom}_{\mathsf{Graphs}}(\Gamma,C)$
denotes the disjoint union of the sets
$\operatorname{Hom}_{\mathsf{Graphs}}(\Gamma,C)$, for
$C\in\mathcal C(A,B)$: its elements are the maps of graphs from
$\Gamma$ to one of the components $C\in\mathcal C(A,B)$.
\end{enumerate}

\smallskip\noindent
The graph $\mathrm R(A,B)$ may be empty or disconnected, so that in
general it is not an object of $\mathsf{Graphs}$; this is why we use
its components. Since a graph $\Gamma$ in $\mathsf{Graphs}$ is
connected and has an edge, the disjoint union in (4) is nothing but the set of
all the maps of graphs from $\Gamma$ to $\mathrm R(A,B)$, sorted
according to the component which contains their image.
\end{notation}

\begin{lemma}\label{colim:phi-well-defined}
\smallskip\noindent
Let $B$ be a group.
\begin{enumerate}
\item An injective homomorphism $A\to B$ is linked neither to itself
nor to the trivial homomorphism. Hence $\mathrm R(A,B)$ is a simple
graph (which may be empty, for instance when $B$ has fewer elements
than $A$), and the members of $\mathcal C(A,B)$ are objects of
$\mathsf{Graphs}$.
\item Let $\Gamma$ be a graph in $\mathsf{Graphs}$ and let
$(\alpha_v)_{v\in V(\Gamma)}$ be a family of homomorphisms
$\alpha_v:A\to B$. There is a homomorphism $h:F(\Gamma)\to B$ such
that $h(x_v)=\alpha_v(x)$ for all $v\in V(\Gamma)$ and $x\in A$ if
and only if $\alpha_u$ and $\alpha_v$ are linked whenever $u$ and $v$
are adjacent in $\Gamma$; and such a homomorphism is unique.
\item In particular, if $a:\Gamma\to C$ is a map of graphs from a
graph $\Gamma$ in $\mathsf{Graphs}$ to a member $C$ of
$\mathcal C(A,B)$, then there is a unique homomorphism
\[
 \Phi_\Gamma(a):F(\Gamma)\longrightarrow B
 \qquad\text{such that}\qquad
 \Phi_\Gamma(a)(x_v)=a(v)(x)\quad(v\in V(\Gamma),\ x\in A),
\]
and $\Phi_\Gamma(a)$ is not trivial.
\end{enumerate}
\end{lemma}
\begin{proof}
\smallskip\noindent
(1) We use the fact that every homomorphism from $F(K_2)$ to $A$
is trivial (Fact~\ref{fact:EveryTrivial}; see also
Lemma~\ref{add:no-finite-image}). Let $\alpha:A\to B$ be an injective
homomorphism. If $\alpha$ were linked to itself, there
would be a homomorphism $F(K_2)\to B$ sending both $x_0$ and $x_1$ to
$\alpha(x)$, and its composite with the inverse of the isomorphism
$A\to\alpha(A)$ would be a nontrivial homomorphism $F(K_2)\to A$. If
$\alpha$ were linked to the trivial homomorphism, the corresponding
homomorphism $F(K_2)\to B$ would again have image $\alpha(A)\cong A$,
and we would conclude in the same way. Thus the adjacency relation of
$\mathrm R(A,B)$ is irreflexive, and we have seen that it is
symmetric. Hence $\mathrm R(A,B)$ is a simple graph, and its
connected components which have at least two vertices are objects of
$\mathsf{Graphs}$.

\smallskip\noindent
(2) By the presentation recalled at the beginning of this section,
$F(\Gamma)$ is the quotient of the free product of the vertex groups
$A_v$ by the four relators of each edge of $\Gamma$. The family
$(\alpha_v)_{v\in V(\Gamma)}$ defines a unique homomorphism from this
free product to $B$ which sends $x_v$ to $\alpha_v(x)$, and this
homomorphism factors through $F(\Gamma)$ if and only if it sends to
$1$ the four relators of every edge. Let $\{u,v\}$ be an edge of
$\Gamma$. There is a map of graphs $K_2\to\Gamma$ with
image $\{u,v\}$, and the four relators of this edge in $F(\Gamma)$
are the images of the four relators of $F(K_2)$. Hence the four
relators of $\{u,v\}$ are sent to $1$ if and only if there is a
homomorphism $F(K_2)\to B$ which sends $x_0$ to $\alpha_u(x)$ and
$x_1$ to $\alpha_v(x)$, that is, if and only if $\alpha_u$ and
$\alpha_v$ are linked. The homomorphism $h$ is unique because the
elements $x_v$ generate $F(\Gamma)$.

\smallskip\noindent
(3) The homomorphisms $a(v)$, for $v\in V(\Gamma)$, are vertices of
$\mathrm R(A,B)$, and $a(u)$ and $a(v)$ are adjacent in
$\mathrm R(A,B)$, that is, linked, whenever $u$ and $v$ are adjacent
in $\Gamma$. Hence (2) applies to the family
$(a(v))_{v\in V(\Gamma)}$. The homomorphism $\Phi_\Gamma(a)$ is not
trivial, because the homomorphisms $a(v)$ are injective.
\end{proof}

We can now describe all the homomorphisms from a group $F(\Gamma)$ to
an arbitrary group $B$.

\begin{theorem}\label{colim:hom-description}
\smallskip\noindent
Let $B$ be a group and let $\Gamma$ be a graph in $\mathsf{Graphs}$.
The map
\[
 \Phi_\Gamma:\{0\}\sqcup\coprod_{C\in\mathcal C(A,B)}
 \operatorname{Hom}_{\mathsf{Graphs}}(\Gamma,C)
 \longrightarrow\operatorname{Hom}_{\mathsf{Groups}}(F(\Gamma),B),
\]
which sends $0$ to the trivial homomorphism and a map of graphs
$a:\Gamma\to C$ to the homomorphism $\Phi_\Gamma(a)$ of
Lemma~\ref{colim:phi-well-defined}(3), is a bijection. In other
words, the nontrivial homomorphisms from $F(\Gamma)$ to $B$
correspond bijectively to the maps of graphs from $\Gamma$ to
$\mathrm R(A,B)$.
Moreover $\Phi_\Gamma(a)\,F(p)=\Phi_{\Gamma'}(ap)$ for every map of
graphs $p:\Gamma'\to\Gamma$.
\end{theorem}
\begin{proof}
\smallskip\noindent
Let $h:F(\Gamma)\to B$ be a homomorphism, and for $v\in V(\Gamma)$
let $\alpha_v:A\to B$ be the homomorphism $x\mapsto h(x_v)$. By
Lemma~\ref{colim:phi-well-defined}(2), $\alpha_u$ and $\alpha_v$ are
linked whenever $u$ and $v$ are adjacent.
Each $\alpha_v$ is either trivial or injective, because $A$ is
simple. By
Lemma~\ref{colim:phi-well-defined}(1) and by the symmetry of the
relation of being linked, for adjacent vertices $u,v$ the
homomorphism $\alpha_u$ is injective if and only if $\alpha_v$ is.
Since $\Gamma$ is connected, either all the $\alpha_v$ are trivial,
and then $h$ is trivial, because the elements $x_v$ generate
$F(\Gamma)$, or all of them are injective. Suppose now that all the
$\alpha_v$ are injective. Then they are vertices of
$\mathrm R(A,B)$, and $\alpha_u$ and $\alpha_v$ are adjacent in
$\mathrm R(A,B)$ whenever $u$ and $v$ are adjacent in $\Gamma$,
because they are linked. Thus $v\mapsto\alpha_v$ is a map of graphs
from $\Gamma$ to $\mathrm R(A,B)$; since
$\Gamma$ is connected and has an edge, its image is contained in a
unique connected component $C$ of $\mathrm R(A,B)$, which belongs to
$\mathcal C(A,B)$, and $h=\Phi_\Gamma(a)$ for the map of graphs
$a:\Gamma\to C$ which sends $v$ to $\alpha_v$. Hence $\Phi_\Gamma$ is
surjective. It is injective, because a homomorphism $\Phi_\Gamma(a)$
is not trivial and determines the homomorphisms $a(v)$, for
$v\in V(\Gamma)$, hence the component $C$ and the map $a$. The
last assertion holds because both sides send $x_{v'}$ to
$a(p(v'))(x)$, by~\eqref{eq:F-on-maps}.
\end{proof}

We now turn to colimits; the terminology, in particular that of
diagrams of connected shape, was fixed in
Subsection~\ref{subsec:categorical}. Before we prove that $F$
preserves colimits, we observe that in $\mathsf{Graphs}$ only the
diagrams of connected shape can have a colimit.

\begin{lemma}\label{colim:only-connected}
\smallskip\noindent
A diagram $D:J\to\mathsf{Graphs}$ whose shape $J$ is not connected
has no colimit in $\mathsf{Graphs}$. In particular, the category
$\mathsf{Graphs}$ has no initial object, and no two of its objects
have a coproduct.
\end{lemma}
\begin{proof}
\smallskip\noindent
If $J$ is empty, a colimit of $D$ would be an object $Q$ with exactly
one map of graphs into every graph of $\mathsf{Graphs}$; but
composing a map $Q\to K_2$ with the automorphism of $K_2$ which
exchanges its two vertices gives a different map. Suppose now that
$J$ is not empty and not connected, and that $D$ has a colimit cocone
$(\lambda_j:D(j)\to Q)_{j\in J}$. Choose two objects $j_0$ and $j_1$
of $J$ which are not joined by any zigzag of arrows, a vertex $a$ of
$Q$ in the image of $\lambda_{j_0}$ and a vertex $b$ of $Q$ in the
image of $\lambda_{j_1}$, and let $d$ be the distance between $a$ and
$b$ in $Q$. Let $Q'$ be the graph obtained from two disjoint copies
$Q_0$ and $Q_1$ of $Q$ by joining the copy $a_0$ of $a$ in $Q_0$ to
the copy $b_1$ of $b$ in $Q_1$ with a path of length $d+1$, all of
whose inner vertices are new; it is a graph in $\mathsf{Graphs}$, and
the distance between $a_0$ and $b_1$ in it is $d+1$. For $j\in J$,
let $u_j:D(j)\to Q'$ be the map $\lambda_j$ followed by the inclusion
of $Q_0$, if $j$ is joined to $j_0$ by a zigzag of arrows, and by the
inclusion of $Q_1$ otherwise. These maps form a cocone on $D$, so
that there is a map of graphs $u:Q\to Q'$ with $u\lambda_j=u_j$ for
every $j$. Then $u(a)=a_0$ and $u(b)=b_1$, which is impossible,
because a map of graphs does not increase distances. The last
assertion of the lemma is the case in which $J$ is empty, and the
case in which $J$ has two objects and no arrow other than the
identities.
\end{proof}

\begin{theorem}\label{colim:all-colimits}\label{pro:all-connected-colimits}
\smallskip\noindent
The functor $F$ preserves every colimit which exists in
$\mathsf{Graphs}$, and the functor $F_{\rm pro}$ preserves every
connected colimit which exists in
$\mathsf{Pro}\text{-}\mathsf{Graphs}$.
\end{theorem}
\begin{proof}
\smallskip\noindent
We prove the assertion on $F$; at the end of the proof we say how the
same argument gives the assertion on $F_{\rm pro}$. Let
$D:J\to\mathsf{Graphs}$ be a diagram which has a colimit in
$\mathsf{Graphs}$, and let $(\lambda_j:D(j)\to Q)_{j\in J}$ be a
colimit cocone of $D$. By Lemma~\ref{colim:only-connected}, the
category $J$ is connected. Since $F$ is a functor, the homomorphisms
$F(\lambda_j):F(D(j))\to F(Q)$ form a cocone on the diagram
$F\circ D$, and we have to prove that it is a colimit cocone in
$\mathsf{Groups}$. Thus let $B$ be a group and let
$(h_j:F(D(j))\to B)_{j\in J}$ be a cocone on $F\circ D$, that is, a
family of homomorphisms such that $h_kF(D(\alpha))=h_j$ for every
arrow $\alpha:j\to k$ of $J$. We have to prove that there is a unique
homomorphism $h:F(Q)\to B$ such that $hF(\lambda_j)=h_j$ for every
$j\in J$.

\smallskip\noindent
By Theorem~\ref{colim:hom-description}, each $h_j$ is either trivial
or equal to $\Phi_{D(j)}(s_j)$ for a unique member $C_j$ of
$\mathcal C(A,B)$ and a unique map of graphs $s_j:D(j)\to C_j$. Let
$\alpha:j\to k$ be an arrow of $J$. By the last assertion of the same
theorem, the equality $h_j=h_kF(D(\alpha))$ shows that $h_j$ is
trivial if and only if $h_k$ is, and that otherwise $C_j=C_k$ and
$s_j=s_kD(\alpha)$. Since $J$ is connected, there are two cases.
Either all the homomorphisms $h_j$ are trivial; then the trivial
homomorphism is the only homomorphism $h:F(Q)\to B$ such that
$hF(\lambda_j)=h_j$ for every $j$, because $J$ is not empty and a
nontrivial homomorphism $h'=\Phi_Q(s')$ satisfies
$h'F(\lambda_j)=\Phi_{D(j)}(s'\lambda_j)$, which is not trivial. Or
none of them is trivial; then the maps $s_j$ form a cocone on $D$
whose vertex is a single member $C$ of $\mathcal C(A,B)$, which is an
object of $\mathsf{Graphs}$ by Lemma~\ref{colim:phi-well-defined}(1),
so that there is a unique map of graphs $s:Q\to C$ with
$s\lambda_j=s_j$ for every $j$. In this case $h=\Phi_Q(s)$ satisfies
$hF(\lambda_j)=\Phi_{D(j)}(s\lambda_j)=h_j$ for every $j$, and it is
the only homomorphism with this property: such a homomorphism $h'$ is
not trivial, hence of the form $\Phi_Q(s')$ for a map of graphs $s'$
from $Q$ to a member $C'$ of $\mathcal C(A,B)$, and the injectivity
of the maps $\Phi_{D(j)}$ gives $C'=C$ and $s'\lambda_j=s_j$ for every
$j$, whence $s'=s$. Hence $(F(\lambda_j))_{j\in J}$ is a colimit
cocone, and the assertion on $F$ is proved.

\smallskip\noindent
The assertion on $F_{\rm pro}$ can be proved similarly, and we only
indicate what changes. For a diagram in
$\mathsf{Pro}\text{-}\mathsf{Graphs}$ the connectedness of the shape
is part of the hypothesis, so that Lemma~\ref{colim:only-connected}
is not needed. In place of Theorem~\ref{colim:hom-description} one
uses its analogue for inverse systems, which follows from it
by~\eqref{eq:single-target-pro-map} and~\eqref{eq:precompose}: for an
inverse system of graphs $\boldsymbol X=(X_i,p_{ii'},I)$ and a group
$B$, the nonzero pro-morphisms from $F_{\rm pro}\boldsymbol X$ to the
constant system $cB$ are the pro-morphisms $[i,\Phi_{X_i}(a)]$, where
$a$ is a map of graphs from a term $X_i$ to a member $C$ of
$\mathcal C(A,B)$, and they correspond bijectively to the
pro-morphisms $[i,a]$ from $\boldsymbol X$ to the constant systems
$cC$. With this
description, the argument given above shows that the image under
$F_{\rm pro}$ of a colimit cocone of connected shape has the
universal property of a colimit cocone with respect to the cocones
whose vertex is a constant system $cB$. The case of a cocone whose
vertex is an arbitrary inverse system of groups $\boldsymbol B$
follows by considering its composites with the projections of
$\boldsymbol B$, which are cocones with constant vertices, and by
Lemma~\ref{lem:pro-hom}(2).
\end{proof}

We now turn to the comparison with Prze\'zdziecki's functor
\cite{Prz2010}. We
describe only those features of his construction which are needed to
understand the differences, and refer to \cite{Prz2010} for the
details. The functor $P_{\rm m}$ of \cite[Section~4]{Prz2010} is
defined on the category $\mathsf{mGraphs}$ of directed multigraphs,
in which the vertices and the edges of a graph form two separate
sets; the edges of a multigraph are oriented, and we call them
\emph{arcs}. The group $P_{\rm m}(\Gamma)$ is the colimit of a graph of
groups which contains a distinguished group $M=P_{\rm m}(\varnothing)$,
one group $P_{0,v}$ for each vertex $v$ of $\Gamma$, and, for each
arc $e$ of $\Gamma$ from a vertex $v$ to a vertex $w$, a chain of
four groups $P_{1,e},\ldots,P_{4,e}$ which links $P_{0,v}$ to
$P_{0,w}$; it is studied by means of its action on the
corresponding Bass--Serre graph. Since every arc of $\Gamma$
contributes its own groups, a map of multigraphs induces a surjective
homomorphism only if it is onto arcs, and this is the origin of the
two limitations of the functor $P=P_{\rm m}I$ on simple graphs, where
$I:\mathsf{Graphs}\to\mathsf{mGraphs}$ replaces every edge by its two
oriented arcs. Both limitations are visible in the following example.

\begin{example}\label{ex:j}
\smallskip\noindent
Let $j:P_3\to K_3$ be the map from the path with vertices $0,1,2$ and
edges $\{0,1\}$, $\{1,2\}$ to the triangle on the same vertices which
is the identity on vertices; it is drawn in Figure~\ref{fig:j}. It is
an epimorphism of graphs, by
Lemma~\ref{prop:graph-morphism-classes}, although the edge $\{0,2\}$
of $K_3$ is not the image of an edge of $P_3$: the map $j$ is onto
vertices but not onto edges.

\begin{figure}[ht]
\centering
\begin{tikzpicture}[vertex/.style={circle,fill,inner sep=1.4pt}]
\node[vertex,label={left:$0$}] (a0) at (0,0) {};
\node[vertex,label={above:$1$}] (a1) at (0.9,1.3) {};
\node[vertex,label={right:$2$}] (a2) at (1.8,0) {};
\draw (a0)--(a1)--(a2);
\node at (0.9,-0.7) {$P_3$};
\draw[->] (2.9,0.6) -- node[above] {$j$} (4.3,0.6);
\node[vertex,label={left:$0$}] (b0) at (5.4,0) {};
\node[vertex,label={above:$1$}] (b1) at (6.3,1.3) {};
\node[vertex,label={right:$2$}] (b2) at (7.2,0) {};
\draw (b0)--(b1)--(b2)--(b0);
\node at (6.3,-0.7) {$K_3$};
\end{tikzpicture}
\caption{The map $j:P_3\to K_3$ of Example~\ref{ex:j}. It is the
identity on vertices, and the edge $\{0,2\}$ of $K_3$ is not the
image of an edge of $P_3$.}
\label{fig:j}
\end{figure}
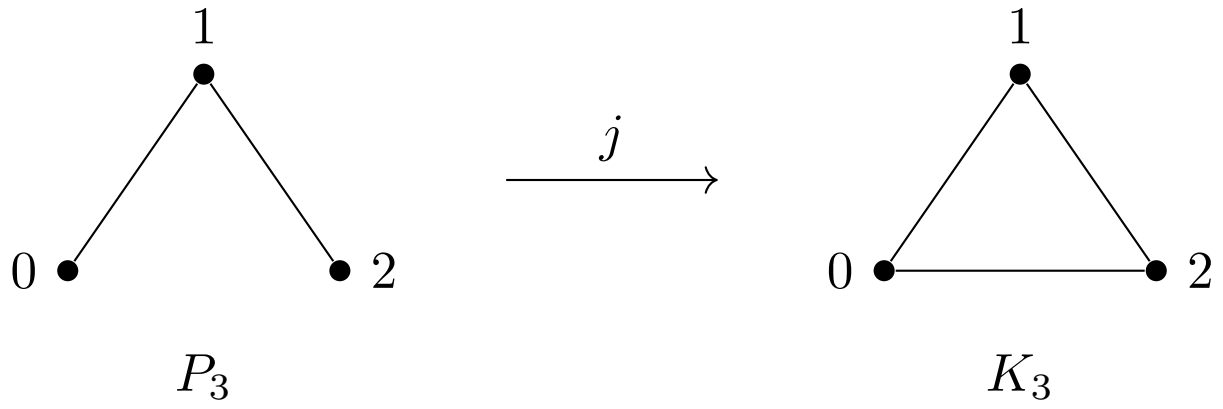

\smallskip\noindent
Consider now the pushout of $j$ along itself, that is, the colimit of
the diagram $K_3\xleftarrow{\ j\ }P_3\xrightarrow{\ j\ }K_3$. In
$\mathsf{Graphs}$ this pushout is the triangle $K_3$, with the two
identity maps: indeed, if $a,b:K_3\to X$ are maps of graphs with
$aj=bj$, then $a=b$, because $j$ is the identity on vertices, and
$a$ is the only map of graphs $u:K_3\to X$ with
$u\,\mathrm{id}_{K_3}=a$. In
$\mathsf{mGraphs}$ the situation is different. The multigraph
$I(K_3)$ has the vertices $0,1,2$ and six arcs, two for each edge of
$K_3$, and $I(j)$ is the inclusion of the sub-multigraph $I(P_3)$,
which has the same vertices and the four arcs which come from the
edges $\{0,1\}$ and $\{1,2\}$. Colimits of multigraphs are computed
separately on vertices and on arcs. Hence the pushout $Q_{\rm m}$ of
$I(j)$ along itself is obtained from two copies of $I(K_3)$ by
identifying the vertices and the arcs which come from $I(P_3)$: it
has the vertices $0,1,2$, the four arcs of $I(P_3)$, and \emph{two}
copies of each of the two arcs between $0$ and $2$, one from each
copy of $I(K_3)$. In other words, $Q_{\rm m}$ is the triangle in
which the edge $\{0,2\}$ is doubled; it is not of the form
$I(\Gamma)$ for a simple graph $\Gamma$. The map of multigraphs
$q:Q_{\rm m}\to I(K_3)$ which is the identity on each of the two
copies of $I(K_3)$ identifies the parallel arcs, and it is not an
isomorphism: the functor $I$ does not preserve the pushout of $j$
along itself. The two pushouts are compared in
Figure~\ref{fig:pushout-j}.

\begin{figure}[ht]
\centering
\begin{tikzpicture}[vertex/.style={circle,fill,inner sep=1.4pt}]
\node[vertex,label={left:$0$}] (a0) at (0,0) {};
\node[vertex,label={above:$1$}] (a1) at (0.9,1.3) {};
\node[vertex,label={right:$2$}] (a2) at (1.8,0) {};
\draw (a0)--(a1)--(a2);
\draw (a0) to[bend left=20] (a2);
\draw (a0) to[bend right=20] (a2);
\node at (0.9,-0.9) {$Q_{\rm m}$};
\draw[->] (2.9,0.6) -- node[above] {$q$} (4.3,0.6);
\node[vertex,label={left:$0$}] (b0) at (5.4,0) {};
\node[vertex,label={above:$1$}] (b1) at (6.3,1.3) {};
\node[vertex,label={right:$2$}] (b2) at (7.2,0) {};
\draw (b0)--(b1)--(b2)--(b0);
\node at (6.3,-0.9) {$I(K_3)$};
\end{tikzpicture}
\caption{The pushout of $j$ along itself. In $\mathsf{Graphs}$ it is
the triangle $K_3$, on the right. In $\mathsf{mGraphs}$ the pushout
of $I(j)$ along itself is the multigraph $Q_{\rm m}$, on the left,
and $q$ is the comparison map from $Q_{\rm m}$ to $I(K_3)$. Each line
stands for a pair of opposite arcs. The two parallel pairs between
$0$ and $2$ come from the two copies of $I(K_3)$, and $q$ identifies
them.}
\label{fig:pushout-j}
\end{figure}
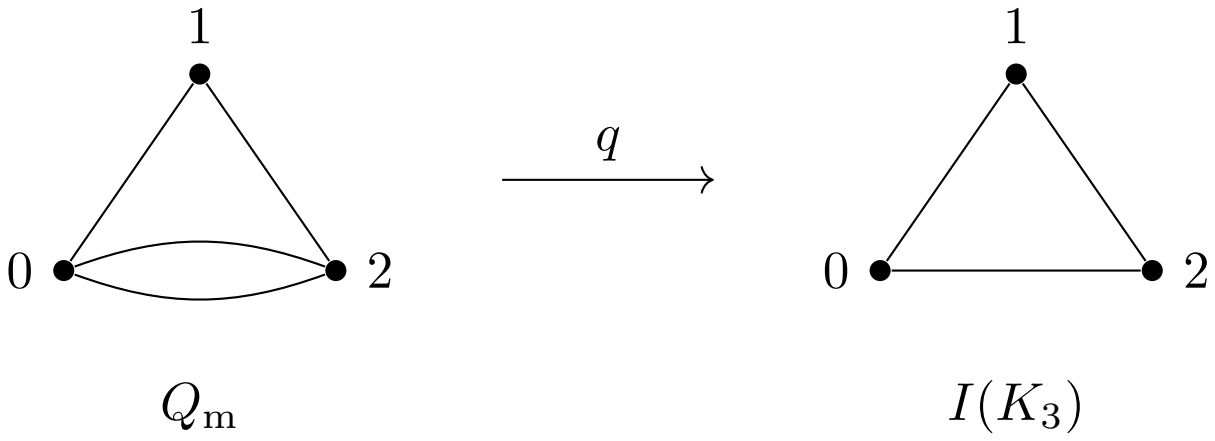
\end{example}

In the next proposition, we recall,
$I:\mathsf{Graphs}\to\mathsf{mGraphs}$ is the functor which replaces
every edge of a simple graph by its two oriented arcs, and
$P=P_{\rm m}I:\mathsf{Graphs}\to\mathsf{Groups}$ is the restriction
to simple graphs of Prze\'zdziecki's functor $P_{\rm m}$. The
diagram $K_3\xleftarrow{\ j\ }P_3\xrightarrow{\ j\ }K_3$ of
Example~\ref{ex:j} is a diagram of connected shape, in the sense of
Subsection~\ref{subsec:categorical}.

\begin{prop}\label{compare:old-surjections}\label{compare:old-colimit-criterion}
\smallskip\noindent
Let $P=P_{\rm m}I:\mathsf{Graphs}\to\mathsf{Groups}$ be the
restriction of Prze\'zdziecki's functor to simple graphs.
\begin{enumerate}
\item For a map of graphs $f$, the homomorphism $P(f)$ is surjective
if and only if $f$ is onto both vertices and edges. Hence $P$
reflects epimorphisms but does not preserve them: the map $j$ of
Example~\ref{ex:j}, drawn in Figure~\ref{fig:j}, is an epimorphism of
$\mathsf{Graphs}$, but the homomorphism $P(j)$ is not surjective.
\item Let $D:J\to\mathsf{Graphs}$ be a diagram of connected shape
which has a colimit in $\mathsf{Graphs}$. Then $P$ preserves this
colimit if and only if $I$ does. Hence $P$ does not preserve the
pushout of $j$ along itself.
\end{enumerate}
\end{prop}
\begin{proof}[Sketch of proof]
\smallskip\noindent
We use two properties of $P_{\rm m}$. It sends the inclusion of a
sub-multigraph to an injective homomorphism
\cite[Lemma~5.9]{Prz2010}, and it reflects isomorphisms: if
$P_{\rm m}(t)$ is an isomorphism, then its inverse restricts to the
identity on $M$, hence it is of the form $P_{\rm m}(t')$ for a unique
map of multigraphs $t'$ by \cite[Lemma~5.8]{Prz2010}, and the
uniqueness in the same lemma shows that $t'$ is an inverse of $t$.

\smallskip\noindent
(1) Let $f:\Gamma\to\Delta$ be a map of graphs. The images under
$I(f)$ of the vertices and of the arcs of $I(\Gamma)$ form a
sub-multigraph $\Theta$ of $I(\Delta)$, and $I(f)=me$, where
$e:I(\Gamma)\to\Theta$ is onto vertices and arcs and
$m:\Theta\to I(\Delta)$ is the inclusion. Thus
$P(f)=P_{\rm m}(m)P_{\rm m}(e)$, and we examine the two factors. The
homomorphism $P_{\rm m}(e)$ is surjective. Indeed, the group
$P_{\rm m}(\Theta)$ is generated by $M$ and by the groups attached to
the vertices and to the arcs of $\Theta$
\cite[proof of Lemma~5.10]{Prz2010}; and $P_{\rm m}(e)$ is the
identity on $M$ and maps the groups attached to a vertex or to an arc
of $I(\Gamma)$ isomorphically onto the groups attached to its image
\cite[Section~4]{Prz2010}. Since every vertex and every arc of
$\Theta$ is such an image, all these generating subgroups are
contained in the image of $P_{\rm m}(e)$. The homomorphism
$P_{\rm m}(m)$ is injective, by the first property recalled above.
It follows that the image of $P(f)$ is the image of $P_{\rm m}(m)$,
so that $P(f)$ is surjective if and only if the injective
homomorphism $P_{\rm m}(m)$ is surjective, that is, if and only if
$P_{\rm m}(m)$ is an isomorphism. Since $P_{\rm m}$ reflects
isomorphisms, and every functor preserves them, this happens if and
only if the inclusion $m$ is an isomorphism, that is, if and only if
$\Theta=I(\Delta)$. By the definition of $\Theta$, this means that
$I(f)$ is onto vertices and arcs. Finally, an arc $(u,v)$ of
$I(\Delta)$ is the image of an arc of $I(\Gamma)$ if and only if the
edge $\{u,v\}$ of $\Delta$ is the image of an edge of $\Gamma$; hence
$I(f)$ is onto vertices and arcs if and only if $f$ is onto vertices
and edges. This proves the first assertion of (1), and the
assertions on epimorphisms follow, since the edge $\{0,2\}$ of $K_3$
is not the image under $j$ of an edge of $P_3$.

\smallskip\noindent
(2) Let $(\lambda_j:D(j)\to Q)_{j\in J}$ be a colimit cocone of $D$
in $\mathsf{Graphs}$, and let
$(\kappa_j:I(D(j))\to Q_{\rm m})_{j\in J}$ be a colimit cocone of
$I\circ D$ in $\mathsf{mGraphs}$, where
colimits exist and are computed separately on vertices and on arcs.
The maps $I(\lambda_j)$ form a cocone on $I\circ D$, so that there is
a unique map of multigraphs $q:Q_{\rm m}\to I(Q)$ with
$q\kappa_j=I(\lambda_j)$ for every $j$; and $I$ preserves the colimit
of $D$ exactly when $q$ is an isomorphism. Since $P_{\rm m}$
preserves connected colimits \cite[Remark~4.4]{Prz2010}, the
homomorphisms $P_{\rm m}(\kappa_j)$ form a colimit cocone of the
diagram $P_{\rm m}\circ I\circ D=P\circ D$, with vertex
$P_{\rm m}(Q_{\rm m})$. Applying $P_{\rm m}$ to the equalities
$q\kappa_j=I(\lambda_j)$ we obtain
$P_{\rm m}(q)P_{\rm m}(\kappa_j)=P(\lambda_j)$ for every $j$. Thus
$P_{\rm m}(q)$ is the unique homomorphism through which the cocone
$(P(\lambda_j))_{j\in J}$ factors from the colimit cocone
$(P_{\rm m}(\kappa_j))_{j\in J}$. Now a cocone is a colimit cocone if
and only if the arrow through which it factors from a given colimit
cocone is an isomorphism. Hence $P$ preserves the colimit of $D$
exactly when $P_{\rm m}(q)$ is an isomorphism, that is, since
$P_{\rm m}$ reflects isomorphisms, exactly when $q$ is. For the
pushout of $j$ along itself, $Q_{\rm m}$ and $q$ are described in
Example~\ref{ex:j} and in Figure~\ref{fig:pushout-j}: each of the two
arcs between $0$ and $2$ occurs twice in $Q_{\rm m}$, and $q$ is not
injective on arcs.
\end{proof}

By Theorem~\ref{intro:almost}, the homomorphism $F(j)$ is surjective,
and by Theorem~\ref{colim:all-colimits} the functor $F$ preserves the
pushout of $j$ along itself. The map $j$ of Example~\ref{ex:j} also
shows that $P$ does not
carry induced image factorizations to factorizations of groups into a
surjection followed by an injection, since the induced image
factorization of $j$ is $j$ followed by an identity map. The
comparison is completed in Subsection~\ref{subsec:top-comparison},
where we show what happens after the passage to inverse limits.

\section{Applications to topological groups}\label{sec:topological}

\subsection{Inverse limits and continuous homomorphisms}

We prove Theorem~\ref{intro:topological}, the central result of the
paper. Recall that
$\widehat F=\varprojlim\circ F_{\rm pro}$: for a limit-onto inverse
system of graphs $\boldsymbol\Gamma=(\Gamma_i,p_{ii'},I)$, the group
$\widehat F(\boldsymbol\Gamma)$ is the inverse limit
$\varprojlim_iF(\Gamma_i)$ of the system
$F_{\rm pro}\boldsymbol\Gamma$, with the topology described in
Subsection~\ref{subsec:top-prelim}, and for a pro-morphism $f$ of graphs
the continuous homomorphism $\widehat F(f)$ is
$\varprojlim F_{\rm pro}(f)$.

\begin{proof}[Proof of Theorem~\ref{intro:topological}]
\smallskip\noindent
Let $\boldsymbol\Gamma=(\Gamma_i,p_{ii'},I)$ and
$\boldsymbol\Delta=(\Delta_j,q_{jj'},J)$ be limit-onto inverse
systems of graphs, let $f:\boldsymbol\Gamma\to\boldsymbol\Delta$ be a
pro-morphism, and put $G=\widehat F(\boldsymbol\Gamma)$ and
$H=\widehat F(\boldsymbol\Delta)$.

\smallskip\noindent
\underline{\emph{Step 1: the bijection and the isomorphisms}.} By
Theorem~\ref{intro:pro}, the functor $F_{\rm pro}$ restricts to a
faithful functor from $\mathsf{Pro}^{\circ}\text{-}\mathsf{Graphs}$
to $\mathsf{Pro}^{\circ}\text{-}\mathsf{Groups}$, and by
Proposition~\ref{intro:realization} the inverse limit is an
equivalence of categories from
$\mathsf{Pro}^{\circ}\text{-}\mathsf{Groups}$ to $\mathsf{PDGroups}$.
Hence their composite $\widehat F$ is a faithful functor with values
in $\mathsf{PDGroups}$, and the bijection of the statement is the
composite of the bijection of Theorem~\ref{intro:pro} with the
bijection $u\mapsto\varprojlim u$ from the set of pro-morphisms
$F_{\rm pro}\boldsymbol\Gamma\to F_{\rm pro}\boldsymbol\Delta$ onto
$\operatorname{Hom}_{\rm cont}(G,H)$. Indeed, the limit of the zero
pro-morphism is the trivial homomorphism, and for a thread
$g=(g_j)_{j\in J}$ of $F_{\rm pro}\boldsymbol\Delta$, that is, for an
element $g$ of $H$, the limit of $c_g$ is the map
$(h_j)_{j\in J}\mapsto(g_jh_jg_j^{-1})_{j\in J}$,
by~\eqref{eq:limit-of-promorphism}, which is the inner automorphism
$\operatorname{ad}_g$ of $H$; hence
$\varprojlim\bigl(c_gF_{\rm pro}(f)\bigr)
=\operatorname{ad}_g\widehat F(f)$. Finally, an equivalence of
categories preserves and reflects isomorphisms. Together with
Theorem~\ref{intro:pro} this shows that $G$ and $H$ are topologically
isomorphic if and only if $\boldsymbol\Gamma$ and $\boldsymbol\Delta$
are pro-isomorphic, and that $f$ is an isomorphism whenever
$\widehat F(f)$ is a topological isomorphism.

\smallskip\noindent
\underline{\emph{Reduction to level maps}.} The remaining assertions
on $f$ are invariant under composition with isomorphisms of systems
of graphs and with topological isomorphisms of groups. Hence, by
Fact~\ref{pro:level-representation}(2) and by the remark after
Definition~\ref{def:onto-systems}, we may assume that $I=J$ and that
$f$ is given by a level map $(f_i:\Gamma_i\to\Delta_i)_{i\in I}$. We
put $S_i=f_i(V(\Gamma_i))$ and use the notation of
Lemma~\ref{pro:induced-image-factorization}(2): the induced image
factorization $f=me$ through the system $\boldsymbol\Theta$ with
terms $\Theta_i=\Delta_i[S_i]$, the system $\boldsymbol{\mathrm D}$
of the doubles $\mathrm D_i=\mathrm D(\Delta_i,S_i)$, and the two
pro-morphisms $t_0,t_1:\boldsymbol\Delta\to\boldsymbol{\mathrm D}$
given by the inclusions
$\iota^{\Delta_i,S_i}_0,\iota^{\Delta_i,S_i}_1:\Delta_i\to\mathrm D_i$.
The systems $\boldsymbol\Theta$ and $\boldsymbol{\mathrm D}$ are
limit-onto: the level maps $(e_i)_{i\in I}$ and
$(\iota^{\Delta_i,S_i}_\varepsilon)_{i\in I}$, for
$\varepsilon\in\{0,1\}$, send threads to threads, and every vertex
of $\Theta_i$ is the image under $e_i$ of a vertex of $\Gamma_i$,
while every vertex of $\mathrm D_i$ is the image under
$\iota^{\Delta_i,S_i}_0$ or $\iota^{\Delta_i,S_i}_1$ of a vertex of
$\Delta_i$.

\smallskip\noindent
\underline{\emph{Step 2: epimorphisms and dense image}.} By
Proposition~\ref{intro:realization}, $\widehat F(f)$ has dense image
if and only if every homomorphism $F(f_i)$ is surjective, that is, by
Theorem~\ref{intro:almost}, if and only if every $f_i$ is
vertex-surjective. The system $\boldsymbol\Delta$ is onto, by
Lemma~\ref{lem:onto-limit-onto}; hence, by the last assertion of
Lemma~\ref{pro:epi-image-criterion}, this holds if and only if $f$ is
an epimorphism of $\mathsf{Pro}\text{-}\mathsf{Graphs}$. Such an $f$
is also an epimorphism of the full subcategory
$\mathsf{Pro}^{\circ}\text{-}\mathsf{Graphs}$. Conversely, let $f$ be
an epimorphism of $\mathsf{Pro}^{\circ}\text{-}\mathsf{Graphs}$. We
have $t_0f=t_1f$ by~\eqref{eq:double}, and $\boldsymbol{\mathrm D}$
is limit-onto; hence $t_0=t_1$. Comparing the $i$-th coordinates,
which are $[i,\iota^{\Delta_i,S_i}_0]$ and
$[i,\iota^{\Delta_i,S_i}_1]$, we find $i'\geq i$ with
$\iota^{\Delta_i,S_i}_0q_{ii'}=\iota^{\Delta_i,S_i}_1q_{ii'}$, that
is, with $q_{ii'}(V(\Delta_{i'}))\subseteq S_i$. Since $q_{ii'}$ is
vertex-surjective, $S_i=V(\Delta_i)$, and every $f_i$ is
vertex-surjective.

\smallskip\noindent
\underline{\emph{Step 3: regular monomorphisms and closed embeddings}.}
By Lemma~\ref{pro:induced-image-factorization}(2), $e$ is an
epimorphism and $m$ is an equalizer of $t_0$ and $t_1$ in
$\mathsf{Pro}\text{-}\mathsf{Graphs}$, hence also in the full
subcategory $\mathsf{Pro}^{\circ}\text{-}\mathsf{Graphs}$, to which
all the systems involved belong. By
Lemma~\ref{lem:epi-regular-mono}(2), in either category $f$ is a
regular monomorphism if and only if $e$ is an isomorphism; in
particular the two categories have the same regular monomorphisms
between limit-onto systems. By Claim~\ref{add:support}, each
homomorphism $F(m_i):F(\Theta_i)\to F(\Delta_i)$ is injective, with
image the subgroup $A_{S_i}$ generated by the vertex groups at the
vertices in $S_i$. Hence, by~\eqref{eq:limit-of-promorphism},
$\widehat F(m)$ is injective, with image the subgroup
\[
 K=\{(h_i)_{i\in I}\in H:\ h_i\in A_{S_i}\text{ for every }i\in I\}
\]
of $H$: if $(h_i)_{i\in I}$ belongs to $K$, then the elements
$F(m_i)^{-1}(h_i)$ form a thread of $F_{\rm pro}\boldsymbol\Theta$.
The subgroup $K$ is closed in $H$, and
by~\eqref{eq:limit-topology} $\widehat F(m)$ is a homeomorphism onto
$K$, since it maps the basic open set of the threads with a
prescribed entry $x_i$ at one index onto the set of the elements of
$K$ with entry $F(m_i)(x_i)$ at that index. Thus $\widehat F(m)$ is a
closed topological embedding with image $K$. Since $\widehat F(e)$
has dense image by Step~2, $K$ is the closure of the image of
$\widehat F(f)=\widehat F(m)\widehat F(e)$. This proves the assertion
on the induced image factorization, in which the intermediate system
is understood to be limit-onto, as $\boldsymbol\Theta$ is. It follows
that $\widehat F(f)$ is a closed topological embedding if and only if
$\widehat F(e)$ is a topological isomorphism: if $\widehat F(f)$ is a
closed topological embedding, then its image is $K$, and
$\widehat F(e)$ is the composite of the homeomorphism $\widehat F(f)$
from $G$ onto $K$ with the inverse of the homeomorphism
$\widehat F(m)$ from $\widehat F(\boldsymbol\Theta)$ onto $K$; the
converse is clear. By Step~1, this holds if and only if $e$ is an
isomorphism, that is, if and only if $f$ is a regular monomorphism.

\smallskip\noindent
\underline{\emph{Step 4: centre and commutators}.} Every group
$F(\Gamma_i)$ is centreless and perfect, by
Lemma~\ref{add:no-finite-image}, and every limit projection
$\pi_i:G\to F(\Gamma_i)$ is surjective. Hence, if $z$ is a central
element of $G$, then $\pi_i(z)$ is central in $F(\Gamma_i)$, hence
trivial, for every $i$; thus $z=1$. For the same reason
$\pi_i([G,G])=[F(\Gamma_i),F(\Gamma_i)]=F(\Gamma_i)$ for every $i$,
so that $[G,G]$ meets every nonempty basic open set $\pi_i^{-1}(y)$
of $G$, by~\eqref{eq:limit-topology}; that is, $[G,G]$ is dense in
$G$.
\end{proof}

\begin{remark}\label{top:discrete-values}
\smallskip\noindent
For a limit-onto inverse system of graphs $\boldsymbol\Gamma$, the
group $\widehat F(\boldsymbol\Gamma)$ is discrete if and only if
$\boldsymbol\Gamma$ is pro-isomorphic to a constant system. Indeed,
$\widehat F(c\Gamma)=F(\Gamma)$ is discrete for every graph $\Gamma$.
Conversely, if $G=\widehat F(\boldsymbol\Gamma)$ is discrete, then
the kernel of some limit projection $\pi_i:G\to F(\Gamma_i)$ is
trivial, because these kernels form a neighbourhood basis of the
identity; then $\pi_i$ is a topological isomorphism from $G$ onto
$F(\Gamma_i)=\widehat F(c\Gamma_i)$, and $\boldsymbol\Gamma$ is
pro-isomorphic to $c\Gamma_i$ by Theorem~\ref{intro:topological}.
Moreover, if $\boldsymbol\Gamma$ is an onto tower of countable
graphs, then $F_{\rm pro}\boldsymbol\Gamma$ is an onto tower of
countable groups, so that $\widehat F(\boldsymbol\Gamma)$ is
procountable.
\end{remark}

\subsection{Comparison with Prze\'zdziecki's realization}\label{subsec:top-comparison}

We now complete the comparison of
Subsection~\ref{subsec:comparison}, by passing to topological groups.
The topological realization of Prze\'zdziecki's functor $P$ is
defined exactly as that of $F$. Let
$P_{\rm pro}:\mathsf{Pro}\text{-}\mathsf{Graphs}\to
\mathsf{Pro}\text{-}\mathsf{Groups}$ be the functor induced by $P$
(Fact~\ref{lem:pro-functor}), and put $
 \widehat P=\varprojlim\circ P_{\rm pro}:
 \mathsf{Pro}^{\circ}\text{-}\mathsf{Graphs}\longrightarrow
 \mathsf{TopGroups}$.
Thus, for a limit-onto inverse system of graphs
$\boldsymbol\Gamma=(\Gamma_i,p_{ii'},I)$, the group
$\widehat P(\boldsymbol\Gamma)$ is the inverse limit
$\varprojlim_iP(\Gamma_i)$, with the topology described in
Subsection~\ref{subsec:top-prelim}, and for a pro-morphism $f$ of
graphs the continuous homomorphism $\widehat P(f)$ is
$\varprojlim P_{\rm pro}(f)$. For a map of graphs
$h:\Gamma\to\Delta$ we write $ch:c\Gamma\to c\Delta$ for the
corresponding pro-morphism between the constant systems; then
$\widehat P(ch)$ is the homomorphism $P(h)$ between the discrete
groups $P(\Gamma)$ and $P(\Delta)$, and similarly
$\widehat F(ch)=F(h)$, by Fact~\ref{lem:pro-functor}. Hence on
constant systems $\widehat P$ is just $P$. On the systems which are
not constant, however, $\widehat P$ loses the three basic properties
(i)--(iii) of $\widehat F$ listed in the introduction: detecting
isomorphisms, detecting constant systems (see
Remark~\ref{top:discrete-values}), and being almost full. The next
proposition shows this on a single tower. The same tower shows that in
Theorem~\ref{intro:topological} dense image cannot be replaced by
surjectivity, nor closed topological embedding by injectivity.

\begin{prop}\label{top:old-limit-forgets} There are an
onto tower $\boldsymbol\Gamma$ of countable graphs, a countable graph
$R$ and an epimorphism $u:cR\to\boldsymbol\Gamma$ of
$\mathsf{Pro}\text{-}\mathsf{Graphs}$ which is not an isomorphism,
such that the following hold.
\begin{enumerate}
\item The continuous homomorphism
$\widehat P(u):P(R)\to\widehat P(\boldsymbol\Gamma)$, which is the
one induced by the homomorphisms $P(u_n)$, where $u_n:R\to\Gamma_n$
are the coordinate maps of $u$, is a topological isomorphism.
Consequently: $\widehat P(u)$ is a topological isomorphism although
$u$ is not an isomorphism; the groups $\widehat P(cR)$ and
$\widehat P(\boldsymbol\Gamma)$ are topologically isomorphic although
$cR$ and $\boldsymbol\Gamma$ are not pro-isomorphic; and
$\widehat P(\boldsymbol\Gamma)$ is discrete although
$\boldsymbol\Gamma$ is not pro-isomorphic to a constant system.
\item The group
$\widehat F(\boldsymbol\Gamma)$ is not discrete, and the continuous
homomorphism $\widehat F(u):F(R)\to\widehat F(\boldsymbol\Gamma)$ is
injective and has dense image, but it is neither surjective nor a
topological embedding; in particular, it is not a topological
isomorphism.
\item There is no pro-morphism from $\boldsymbol\Gamma$ to $cR$.
Hence the functor $\widehat P$ is not almost full: the topological
isomorphism
$\widehat P(u)^{-1}:\widehat P(\boldsymbol\Gamma)\to\widehat P(cR)$
is a nontrivial continuous homomorphism which is not of the form
$\operatorname{ad}_g\circ\widehat P(f)$ for a pro-morphism
$f:\boldsymbol\Gamma\to cR$. In contrast, the only continuous
homomorphism from $\widehat F(\boldsymbol\Gamma)$ to
$\widehat F(cR)=F(R)$ is the trivial one.
\end{enumerate}
\end{prop}
\begin{proof}
\smallskip\noindent
Let $R$ be the ray, that is, the graph with vertex set $\mathbb N$
and edges $\{k,k+1\}$ for $k\in\mathbb N$, and let $\Gamma_n$ be the
graph obtained from $R$ by adding the edges $\{0,k\}$ for all
$k\geq n+2$. The identity of $\mathbb N$ is a vertex-surjective map
of graphs $\Gamma_{n+1}\to\Gamma_n$, and also $u_n:R\to\Gamma_n$.
With the first maps as bonding maps we obtain an onto tower
$\boldsymbol\Gamma$ of countable graphs, and the maps $u_n$ are the
coordinate maps of a pro-morphism $u:cR\to\boldsymbol\Gamma$. It is
not an isomorphism: an inverse would be of the form $[n,v]$ for a map of
graphs $v:\Gamma_n\to R$ with $vu_n=\mathrm{id}_R$, by
Lemma~\ref{lem:pro-hom}(3); but then $v$ would be the identity on
vertices, which is impossible because $\{0,n+2\}$ is an edge of
$\Gamma_n$ and not of $R$.

\smallskip\noindent
(1) By~\eqref{eq:limit-of-promorphism}, the homomorphism
$\widehat P(u)$ sends an element $x$ of $P(R)$ to the thread
$(P(u_n)(x))_{n\in\mathbb N}$. By \cite[Lemma~5.9]{Prz2010}, the homomorphisms induced by the
inclusions of graphs $R\subseteq\Gamma_{n+1}\subseteq\Gamma_n$
identify $P(R)$ and the groups $P(\Gamma_n)$ with a decreasing
sequence of subgroups of $P(\Gamma_0)$. The inverse limit of such a
sequence is its intersection, with the topology induced by the
discrete group $P(\Gamma_0)$, which is discrete. Hence we have to
prove that the intersection of the subgroups $P(\Gamma_n)$ is $P(R)$.
Let $h$ belong to this intersection. By \cite[Lemma~5.10]{Prz2010},
$h$ belongs to $P(\Gamma_0[S])$ for some finite initial segment $S$
of $\mathbb N$, and by \cite[Lemma~6.2]{Prz2010}
$P(\Gamma_0[S])\cap P(\Gamma_n)=P(\Gamma_n[S])$ for every $n$. If $n$
is larger than all the elements of $S$, then
$\Gamma_n[S]=R[S]$, because every added edge of $\Gamma_n$ has an
endpoint outside $S$. Hence $h\in P(R[S])\subseteq P(R)$. Under
these identifications $\widehat P(u)$ is the identity of $P(R)$, so
that it is a topological isomorphism. The three consequences listed
in (1) are proved after (2).

\smallskip\noindent
(2) Let $G=\widehat F(\boldsymbol\Gamma)$. For every $n$ the bonding
homomorphism $F(\Gamma_{n+1})\to F(\Gamma_n)$ is surjective and not
injective, by Theorem~\ref{intro:almost}, since the bonding map of
graphs is vertex-surjective and is not an induced embedding. A
nontrivial element of its kernel is the $(n+1)$-th entry of a thread,
which is a nontrivial element of the kernel of the limit projection
$G\to F(\Gamma_n)$. Since these kernels form a neighbourhood basis
of the identity, $G$ is not discrete. Being a Polish group which is
not discrete, $G$ is uncountable, by the Baire category theorem,
whereas $F(R)$ is countable; hence $\widehat F(u)$ is not surjective.
It has dense image by Proposition~\ref{intro:realization}, because
the homomorphisms $F(u_n)$ are surjective; hence $u$ is an
epimorphism, by Theorem~\ref{intro:topological}. To see that
$\widehat F(u)$ is injective, let $x\neq1$ be an
element of $F(R)$, and choose a finite initial segment $S$ of
$\mathbb N$ such that $x$ belongs to the subgroup $A_S$ of $F(R)$.
For $n$ larger than all the elements of $S$ we have
$R[S]=\Gamma_n[S]$, and by Claim~\ref{add:support} the homomorphisms
induced by the inclusions of this induced subgraph into $R$ and into
$\Gamma_n$ are injective. Hence $F(u_n)$ is injective on $A_S$, and
the $n$-th entry $F(u_n)(x)$ of $\widehat F(u)(x)$ is not trivial.
Finally, $F(R)$ is discrete, and the image of $\widehat F(u)$ is
not: every neighbourhood of the identity of $G$ contains the kernel
of a limit projection $G\to F(\Gamma_n)$, whose preimage under
$\widehat F(u)$ is the kernel of $F(u_n)$, and this kernel is not
trivial because $u_n$ is not an induced embedding. Hence
$\widehat F(u)$ is not a topological embedding.

\smallskip\noindent
We now prove the three consequences listed in (1). The first one
holds because $u$ is not an isomorphism, and the second and the
third because $\widehat P(cR)=P(R)$ is discrete and
$\boldsymbol\Gamma$ is not pro-isomorphic to a constant system, in
particular not to $cR$: indeed $\widehat F(\boldsymbol\Gamma)$ is
not discrete, by (2), and Remark~\ref{top:discrete-values} applies.

\smallskip\noindent
(3) A pro-morphism from $\boldsymbol\Gamma$ to the constant system
$cR$ is of the form $[n,v]$ for a map of graphs $v:\Gamma_n\to R$
(Subsection~\ref{subsec:pro-prelim}). There is no such map. Indeed,
let $k\geq n+2$ be even. Since $\{0,k\}$ is an edge of $\Gamma_n$,
the vertices $0,1,\ldots,k$ form a cycle of odd length $k+1$ in
$\Gamma_n$, and a map of graphs would send it to a loop of odd
length in $R$. But $R$ has no loops of odd length, because the two
endpoints of each of its edges have different parities. Hence there
is no pro-morphism from $\boldsymbol\Gamma$ to $cR$, and in
particular $\widehat P(u)^{-1}$ is not of the form
$\operatorname{ad}_g\circ\widehat P(f)$. It is not the trivial
homomorphism either, because it is an isomorphism onto $P(R)$ and
the group $P(R)$ is not trivial: the functor $P$ is faithful, and
$R$ has an endomorphism different from the identity, for instance
the map $k\mapsto k+1$. Finally, by the bijection of
Theorem~\ref{intro:topological}, the continuous homomorphisms from
$\widehat F(\boldsymbol\Gamma)$ to $\widehat F(cR)$ are the trivial
one and those of the form $\operatorname{ad}_g\circ\widehat F(f)$
for a pro-morphism $f:\boldsymbol\Gamma\to cR$, and there is no such
$f$.
\end{proof}

\section{Applications to descriptive set theory}\label{sec:dst}

In this section we prove Theorems~\ref{intro:dst-epi}
and~\ref{intro:dst-nontrivial}. All graphs and groups are countable,
and no topology on the groups is involved. We keep the notation of
the previous sections: graphs are denoted by $\Gamma,\Delta$, and $F$
is the functor of Theorem~\ref{intro:almost}. The trees of the family
$\mathbb T$ introduced below are denoted by $S,T$.

\subsection{Borel coding and invariant universality}
Both theorems are obtained by transferring
to groups, by means of the functor $F$, a known universality result
for graphs, which we now recall. Let $\sqsubseteq$ denote induced
embeddability between graphs: $\Gamma\sqsubseteq\Delta$ if there is
an induced embedding of $\Gamma$ into $\Delta$. Louveau and Rosendal
proved that $\sqsubseteq$ is a universal analytic quasi-order already
on countable trees \cite[Theorem~3.1]{LR}. Our proofs rest on a
refinement of this result, due to Camerlo, Marcone and Motto Ros. In
\cite[Section~3]{CamerloMarconeMottoRos2013} they introduced a Borel
set of trees on $\omega$, which we denote by $\mathbb T$, as a test
family for invariant universality: a quasi-order is invariantly
universal as soon as $\sqsubseteq$ on $\mathbb T$ can be reduced to
it in a sufficiently controlled way (Fact~\ref{dst:criterion} below).
The family $\mathbb T$ is instrumental to our proofs in exactly this
way: the groups which prove the two theorems are the images under $F$
of graphs constructed from the trees in $\mathbb T$. We need the
following properties of $\mathbb T$, for which we refer to
\cite[Section~3, in particular Corollaries~3.2
and~3.4]{CamerloMarconeMottoRos2013}. It is a Borel subset of the
space of graphs on $\omega$, and its members are countably infinite
trees. Each tree in
$\mathbb T$ is rigid, that is, it has no automorphism other than the
identity, and distinct trees in $\mathbb T$ are not isomorphic.
Moreover, the restriction of $\sqsubseteq$ to $\mathbb T$ is still a
universal analytic quasi-order. To transfer the universality of $\sqsubseteq$ on $\mathbb T$ to an
invariant universality result for groups we use the following fact.
Besides a reduction of $\sqsubseteq$ on $\mathbb T$ to the relation
between groups under consideration, it requires a control on the
automorphism groups of the groups constructed: they have to depend on
the tree in an Effros Borel way.

\begin{fact}[{\cite[Theorem~4.2 and Claim~4.2.1]{CamerloMarconeMottoRos2013}}]\label{dst:criterion}
\smallskip\noindent
Let $\mathbb X$ be an isomorphism-invariant Borel class of groups on
$\omega$, and let $Q$ be an analytic quasi-order on $\mathbb X$ which
contains the isomorphism relation. Suppose that a Borel map
$T\mapsto M_T$ from $\mathbb T$ to $\mathbb X$ satisfies the following
three hypotheses.
\begin{enumerate}[label=\textup{(\alph*)},ref=\alph*]
\item\label{dst:criterion-reduction} For all $S,T\in\mathbb T$, we
have $S\sqsubseteq T$ if and only if $M_S\,Q\,M_T$.
\item\label{dst:criterion-iso} The groups $M_S$ and $M_T$ are not
isomorphic for distinct $S,T\in\mathbb T$.
\item\label{dst:criterion-aut} The map $T\mapsto\operatorname{Aut}(M_T)$
from $\mathbb T$ to $\mathcal F(S_\infty)$ is Effros Borel.
\end{enumerate}

\smallskip\noindent
Then the following conclusions hold.
\begin{enumerate}
\item\label{dst:criterion-borel} The class of groups on $\omega$
which are isomorphic to $M_T$ for some $T\in\mathbb T$ is Borel.
\item\label{dst:criterion-universal} The quasi-order $Q$ is invariantly
universal with respect to isomorphism.
\end{enumerate}
\end{fact}

We now make the functor $F$ into a Borel map, to which the fact will
be applied. The connected graphs on $\omega$
form a Borel subset of the space of graphs on $\omega$, and they
belong to $\mathsf{Graphs}$. For such a graph $\Gamma$ the group
$F(\Gamma)$ is countably infinite (Lemma~\ref{add:no-finite-image}),
and we identify it with a group on $\omega$, as follows. The group
$F(\Gamma)$ is generated by the elements $a_v$, with
$v\in\omega$ and $a\in A$. We fix once and for all an enumeration of
the finite words in these generators, which does not depend on
$\Gamma$. For a given $\Gamma$, we keep the words which are not equal
in $F(\Gamma)$ to any earlier word of the enumeration, and we identify
the $k$-th of them with $k\in\omega$; the product of two of them is
the kept word which is equal in $F(\Gamma)$ to their concatenation.
From now on $F(\Gamma)$ denotes the group on $\omega$ which we obtain
in this way, and $F$ also denotes the resulting map from the space of
connected graphs on $\omega$ to the space of groups on $\omega$. 

\begin{lemma}\label{lem:borel-group-code}\label{lem:aut-transfer}
\smallskip\noindent
The map $F$ just defined has the following properties.
\begin{enumerate}
\item The map $\Gamma\mapsto F(\Gamma)$ from the space of connected
graphs on $\omega$ to the space of groups on $\omega$ is Borel.
\item If $T\mapsto\Gamma_T$ is a Borel map from a standard Borel
space to the space of connected graphs on $\omega$ such that the map
$T\mapsto\operatorname{Aut}(\Gamma_T)$ into $\mathcal F(S_\infty)$ is
Effros Borel, then the map
$T\mapsto\operatorname{Aut}(F(\Gamma_T))$ into $\mathcal F(S_\infty)$
is Effros Borel.
\end{enumerate}
\end{lemma}
\begin{proof}
\smallskip\noindent
(1) A word represents the identity of $F(\Gamma)$ if
and only if, in the free group on the generators, it is a product of
conjugates of defining relators and of their inverses. The relators
of the vertex groups do not depend on $\Gamma$, and the four relators
of a pair $\{u,v\}$ belong to the presentation exactly when $u$ and
$v$ are adjacent in $\Gamma$. Since there are countably many such
products, and each of them involves finitely many pairs, the set of
the pairs $(\Gamma,w)$ such that the word $w$ represents the identity
of $F(\Gamma)$ is Borel. Hence it is a Borel condition on $\Gamma$
that two given words are equal in $F(\Gamma)$. It follows that the
set of the words which are kept, their numbering and the
multiplication table of the group $F(\Gamma)$ on $\omega$ depend on
$\Gamma$ in a Borel way.

\smallskip\noindent
(2) Write $G_T=F(\Gamma_T)$. By Theorem~\ref{intro:almost}, the
automorphisms of $G_T$ are the maps
$\operatorname{ad}_g\circ F(\alpha)$, where $g\in G_T$ and $\alpha$
is a map of graphs from $\Gamma_T$ to itself which is both
vertex-surjective and an induced embedding, that is, an element of
$\operatorname{Aut}(\Gamma_T)$. Recall that the
elements $a_v$, with $v\in\omega$ and $a\in A$, are the generators
of the group $G_T$. The
automorphism $F(\alpha)$ sends
the element represented by a word to the element represented by the
word in which each letter $a_v$ is replaced by $a_{\alpha(v)}$. Hence
the image of a given element under
$\operatorname{ad}_g\circ F(\alpha)$ depends only on $g$ and on the
values of $\alpha$ at the finitely many vertices which occur in the
word of that element. Let now $s$ be a finite injective partial map
from $\omega$ to $\omega$. By what we have said, some automorphism of
$G_T$ extends $s$ if and only if there are an element $g\in\omega$
and a finite injective partial map $p$ from $\omega$ to $\omega$,
defined at all the vertices which occur in the words of the elements
of the domain of $s$, with the following two properties: some
automorphism of $\Gamma_T$ extends $p$; and
$\operatorname{ad}_g\circ F(\alpha)$ extends $s$ for the
automorphisms $\alpha$ of $\Gamma_T$ which extend $p$. For fixed $p$
and $s$, the requirement on the domain of $p$ is Borel in $T$, since
by (1) the kept words representing the elements of the domain of $s$
depend on $T$ in a Borel way. For fixed $g$, $p$ and $s$, the first
property is a Borel condition on $T$ by the assumption on
$\operatorname{Aut}(\Gamma_T)$. The second one is a
Borel condition on $T$ by (1), because it says that finitely many
words, which are determined by $g$, $p$, $s$ and the kept words of
$\Gamma_T$, represent prescribed elements of $F(\Gamma_T)$.
Since
there are countably many pairs $(g,p)$, the set of all $T$ such that
some automorphism of $G_T$ extends $s$ is Borel. The argument is the
same as in
\cite[Proposition~3.6 and Corollary~3.7]{CalderoniMottoRos2018}.
\end{proof}

We now prove Theorem~\ref{intro:dst-epi}.

\begin{proof}[Proof of Theorem~\ref{intro:dst-epi}]
\smallskip\noindent
We use the continuous map $\Gamma\mapsto\Gamma^*$ of
\cite[Theorem~1]{Cam05}, in the form described in
\cite[Section~5.1]{CamerloMarconeMottoRos2013}; it associates with
every graph $\Gamma$ on $\omega$ a graph $\Gamma^*$ on $\omega$. The
graph $\Gamma^*$ is connected: it is made up of connected blocks
indexed by the finite sequences, and the block of each nonempty
sequence is joined by an edge to the block of its immediate
predecessor. We need three properties of this map. By
\cite[Theorem~1]{Cam05} and by
\cite[Lemma~5.1]{CamerloMarconeMottoRos2013}, respectively, for all
graphs $\Gamma,\Delta$ on $\omega$ we have
\begin{equation}\label{dst:graph-epi}
 \Gamma\sqsubseteq\Delta \quad\Longleftrightarrow\quad
 \Delta^*\twoheadrightarrow\Gamma^*,
 \qquad
 \Gamma\cong\Delta\ \Longleftrightarrow\ \Gamma^*\cong\Delta^*,
\end{equation}
where $\Delta^*\twoheadrightarrow\Gamma^*$ means that there is a
vertex-surjective map of graphs from $\Delta^*$ to $\Gamma^*$.
Moreover, the map $T\mapsto\operatorname{Aut}(T^*)$ from $\mathbb T$
to $\mathcal F(S_\infty)$ is Effros Borel: this is shown in the proof
of \cite[Theorem~5.6]{CamerloMarconeMottoRos2013}, by means of
Lemmas~5.3 and~5.5 of that paper.

\smallskip\noindent
Let $\mathbb X$ be the class of the perfect groups on $\omega$, and
let $Q$ be the relation on $\mathbb X$ defined by $G\,Q\,H$ if there
is a surjective homomorphism $H\to G$. The class $\mathbb X$ is
closed under isomorphism, and it is Borel, since a group is perfect
when each of its elements is a finite product of commutators. The
relation $Q$ is a quasi-order which contains the isomorphism
relation, and it is analytic, since being a surjective homomorphism
is a Borel condition on a function in $\omega^\omega$. For
$T\in\mathbb T$ put $M_T=F(T^*)$. By
Lemma~\ref{lem:borel-group-code}(1) this is a Borel map from
$\mathbb T$ to the space of groups on $\omega$, and its values are
perfect by Lemma~\ref{add:no-finite-image}. We verify the three
hypotheses of Fact~\ref{dst:criterion}. For (\ref{dst:criterion-reduction}), let
$S,T\in\mathbb T$. By Theorem~\ref{intro:almost}, there is a
surjective homomorphism from $F(T^*)$ to $F(S^*)$ if and only if
there is a vertex-surjective map of graphs from $T^*$ to $S^*$:
such a map $f$ gives the surjective homomorphism $F(f)$, and
conversely a surjective homomorphism is not trivial, hence of the
form $\operatorname{ad}_gF(f)$ with $f$ vertex-surjective.
By~\eqref{dst:graph-epi}, the second condition holds if and only if
$S\sqsubseteq T$. For (\ref{dst:criterion-iso}), if $M_S\cong M_T$, then $S^*\cong T^*$ by
Theorem~\ref{intro:almost}, hence $S\cong T$
by~\eqref{dst:graph-epi}, and $S=T$ because distinct trees in
$\mathbb T$ are not isomorphic. Finally, (\ref{dst:criterion-aut}) follows from
Lemma~\ref{lem:borel-group-code}(2), applied to the continuous map
$T\mapsto T^*$ and to the third property recalled above. Hence $Q$
is invariantly universal with respect to isomorphism, by
conclusion~(\ref{dst:criterion-universal}) of Fact~\ref{dst:criterion}. The relation with the
reverse orientation is the converse of $Q$. It is invariantly
universal as well: given an analytic quasi-order $R$, apply what we
have proved to the converse of $R$, and observe that a Borel
reduction between two relations is also a Borel reduction between
their converses.
\end{proof}

\subsection{Encoding induced embeddings by graph homomorphisms}

\begin{figure}[ht]
\centering
\begin{tikzpicture}[vertex/.style={circle,fill,inner sep=1.4pt},
  port/.style={circle,draw,fill=white,inner sep=1.4pt}]
\draw (0,0) circle (3);
\foreach \i in {0,...,62}
  \node[vertex] (c\i) at ({-90+(52.5-\i)*(360/63)}:3) {};
\node[vertex,label={above left:$b_0$}] (b0) at (0,0) {};
\node[vertex] (s2) at (84.29:1.5) {};
\node[vertex] (s3a) at (-30:1) {};
\node[vertex] (s3b) at (-30:2) {};
\draw (b0)-- node[above left] {$P_{01}$} (c0);
\draw (b0)--(s2)--(c22);
\draw (b0)--(s3a)--(s3b)--(c42);
\node[right] at (84.29:2.25) {$P_{02}$};
\node[above right] at (-30:1.5) {$P_{03}$};
\foreach \i in {9,10,31,32}
  \node[port] at (c\i) {};
\node at (210:3.4) {$b_1$};
\node at (84.29:3.4) {$b_2$};
\node at (-30:3.4) {$b_3$};
\node at (161:3.45) {$p_0$};
\node at (150.4:3.45) {$p_1$};
\node at (35.2:3.45) {$q_0$};
\node at (24.8:3.45) {$q_1$};
\node at (118:3.5) {$P_{12}$};
\node at (58:3.5) {$P_{23}$};
\node at (-90:3.4) {$P_{31}$};
\end{tikzpicture}
\caption{The graph $\Theta$. The paths $P_{01}$, $P_{02}$ and
$P_{03}$, with $1$, $2$ and $3$ edges, join $b_0$ to $b_1$, $b_2$ and
$b_3$; the paths $P_{12}$, $P_{23}$ and $P_{31}$, with $22$, $20$ and
$21$ edges, form the outer cycle. The vertices $p_0,p_1$ of $P_{12}$
and $q_0,q_1$ of $P_{23}$ are drawn as empty circles.}
\label{fig:theta}
\end{figure}
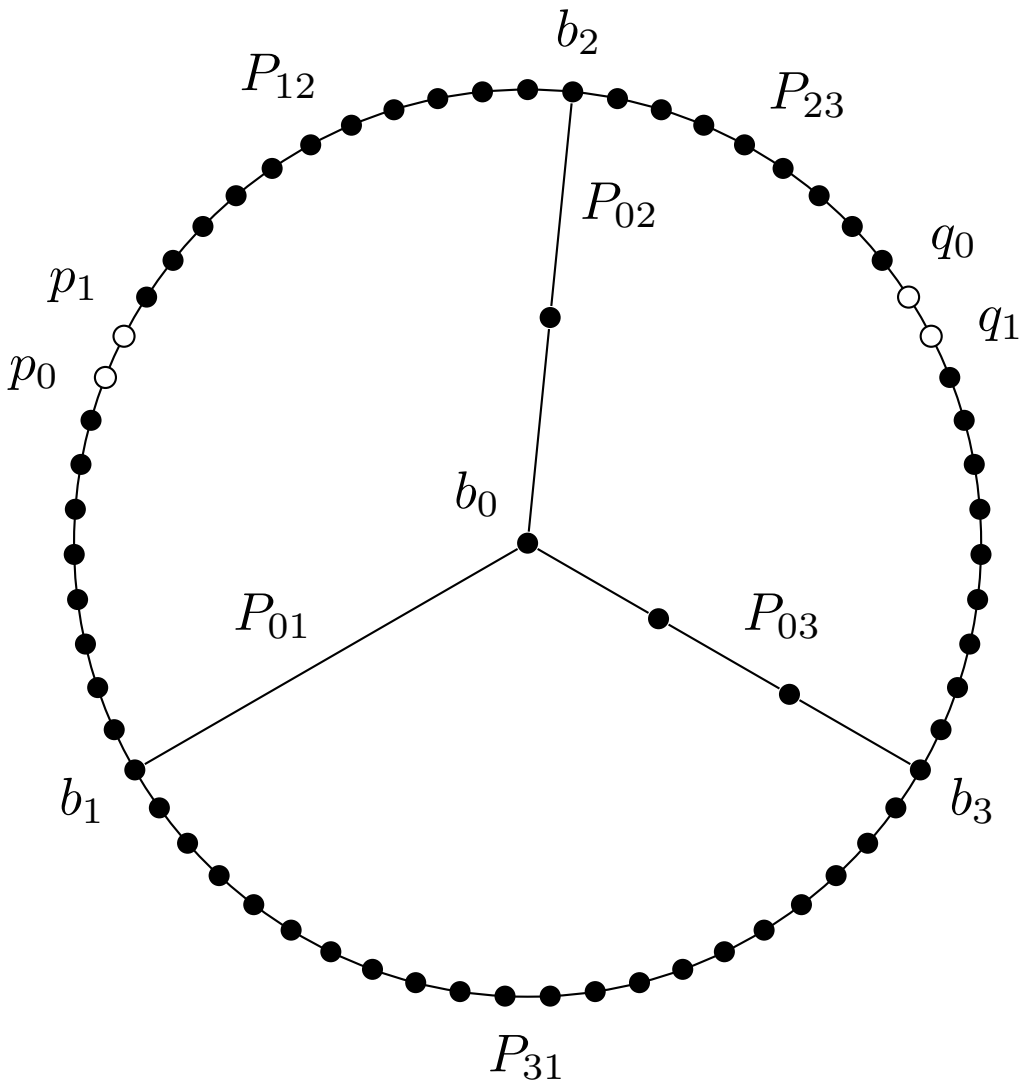

For graphs $\Gamma,\Delta$ in $\mathsf{Graphs}$,
Theorem~\ref{intro:almost} shows that there is a nontrivial
homomorphism from $F(\Gamma)$ to $F(\Delta)$ if and only if there is
a map of graphs from $\Gamma$ to $\Delta$. The relation defined by
the existence of a map of graphs is a universal analytic quasi-order
on the countable graphs, and already on the connected ones
\cite[Theorem~3.5 and Remark~3.6]{LR}. Hence, by
Lemma~\ref{lem:borel-group-code}(1), every analytic quasi-order is
Borel reducible to the relation defined on the space of groups on
$\omega$ by the existence of a nontrivial homomorphism.
Theorem~\ref{intro:dst-nontrivial} asserts more, namely invariant
universality. In order to apply Fact~\ref{dst:criterion} we need
connected graphs, indexed by the trees of $\mathbb T$, whose
automorphism groups we control, and such that the existence of a map
of graphs between two of them is equivalent to the relation
$\sqsubseteq$ between the corresponding trees. We construct such
graphs with one more property:
\emph{every} map of graphs between them is an induced embedding, so
that the nontrivial homomorphisms between the corresponding groups
are all injective. We obtain them by attaching to every ordered pair
of distinct vertices of a given graph a copy of a fixed finite rigid
graph, in one of two ways, according to whether the two vertices are
adjacent or not. The finite graph is the following; it is drawn in
Figure~\ref{fig:theta}. Let $\Theta$ be
the graph obtained from $K_4$, with vertices $b_0,b_1,b_2,b_3$, by
replacing its edges $b_0b_1$, $b_0b_2$, $b_0b_3$, $b_1b_2$, $b_2b_3$
and $b_3b_1$ by paths $P_{01}$, $P_{02}$, $P_{03}$, $P_{12}$,
$P_{23}$ and $P_{31}$ of lengths $1$, $2$, $3$, $22$, $20$ and $21$,
respectively. Let $p_0,p_1$ be the vertices of $P_{12}$ at distance
$9$ and $10$ from $b_1$ along this path, and let $q_0,q_1$ be the
vertices of $P_{23}$ at distance $9$ and $10$ from $b_2$ along this
path.

\begin{lemma}\label{lem:finite-gadget-rigidity}
\smallskip\noindent
The identity is the only map of graphs from $\Theta$ to itself. The
shortest cycles of $\Theta$ have length $25$, every vertex of
$\Theta$ lies on a cycle of length $25$, and the distance in $\Theta$
between $p_i$ and $q_j$ is at least $21$, for all $i,j\in\{0,1\}$.
\end{lemma}
\begin{proof}
\smallskip\noindent
With these lengths, $\Theta$ is the graph $H^{10}$ of
\cite[Section~3]{KnauerPuig2025}, and the first assertion is
\cite[Lemma~3.2]{KnauerPuig2025}. A cycle of $\Theta$ is the
subdivision of a triangle or of a cycle of length four of $K_4$. The
three triangles through $b_0$ give cycles of length $1+22+2$,
$2+20+3$ and $1+21+3$, that is, of length $25$, and together they
contain all the six paths; the fourth triangle gives a cycle of
length $63$, and the three cycles of length four give cycles of
length $44$, $46$ and $48$. Finally, a path from $p_i$ to $q_j$
leaves $P_{12}$ through $b_1$, after at least $9$ edges, or through
$b_2$, after at least $12$ edges, and it enters $P_{23}$ through
$b_2$, at least $9$ edges before $q_j$, or through $b_3$, at least
$10$ edges before $q_j$. If it leaves $P_{12}$ through $b_2$, its
length is at least $12+9$. If it leaves $P_{12}$ through $b_1$, it
needs at least $3$ more edges to reach $b_2$ or $b_3$, and its length
is at least $9+3+9$.
\end{proof}

We now define the graph $J(\Gamma)$. We give the definition for an
arbitrary graph $\Gamma$ with at least two vertices, so that it can
be illustrated by a finite example; in the applications $\Gamma$ will
be a graph on $\omega$.

\begin{figure}[ht]
\centering
\begin{tikzpicture}[vertex/.style={circle,fill,inner sep=1.4pt},
  port/.style={circle,draw,fill=white,inner sep=1.4pt}]
\node[vertex,label={left:$x$}] (xa) at (0,0) {};
\node[vertex,label={right:$y$}] (ya) at (4.4,0) {};
\draw[dashed,rounded corners=5pt] (0.9,-0.85) rectangle (3.5,0.85);
\node[port,label={right:$p_0^{x,y}$}] (p0a) at (1.25,0.4) {};
\node[port,label={right:$p_1^{x,y}$}] (p1a) at (1.25,-0.4) {};
\node[port,label={left:$q_0^{x,y}$}] (q0a) at (3.15,0.4) {};
\node[port,label={left:$q_1^{x,y}$}] (q1a) at (3.15,-0.4) {};
\draw (xa)--(p0a);
\draw (ya)--(q0a);
\node at (2.2,1.2) {$\Theta_{x,y}$};
\node at (2.2,-1.4) {$c_\Gamma(x,y)=0$};
\node[vertex,label={left:$x$}] (xb) at (6.2,0) {};
\node[vertex,label={right:$y$}] (yb) at (10.6,0) {};
\draw[dashed,rounded corners=5pt] (7.1,-0.85) rectangle (9.7,0.85);
\node[port,label={right:$p_0^{x,y}$}] (p0b) at (7.45,0.4) {};
\node[port,label={right:$p_1^{x,y}$}] (p1b) at (7.45,-0.4) {};
\node[port,label={left:$q_0^{x,y}$}] (q0b) at (9.35,0.4) {};
\node[port,label={left:$q_1^{x,y}$}] (q1b) at (9.35,-0.4) {};
\draw (xb)--(p1b);
\draw (yb)--(q1b);
\node at (8.4,1.2) {$\Theta_{x,y}$};
\node at (8.4,-1.4) {$c_\Gamma(x,y)=1$};
\end{tikzpicture}
\caption{The two edges which attach the copy $\Theta_{x,y}$ of
$\Theta$ to the original vertices $x$ and $y$ in
Definition~\ref{def:J}, when $x$ and $y$ are adjacent in $\Gamma$
(left) and when they are not (right). The dashed line encloses the
copy $\Theta_{x,y}$; only its vertices $p_0^{x,y}$, $p_1^{x,y}$,
$q_0^{x,y}$ and $q_1^{x,y}$ are drawn, as empty circles, and its
edges are not drawn.}
\label{fig:attach}
\end{figure}
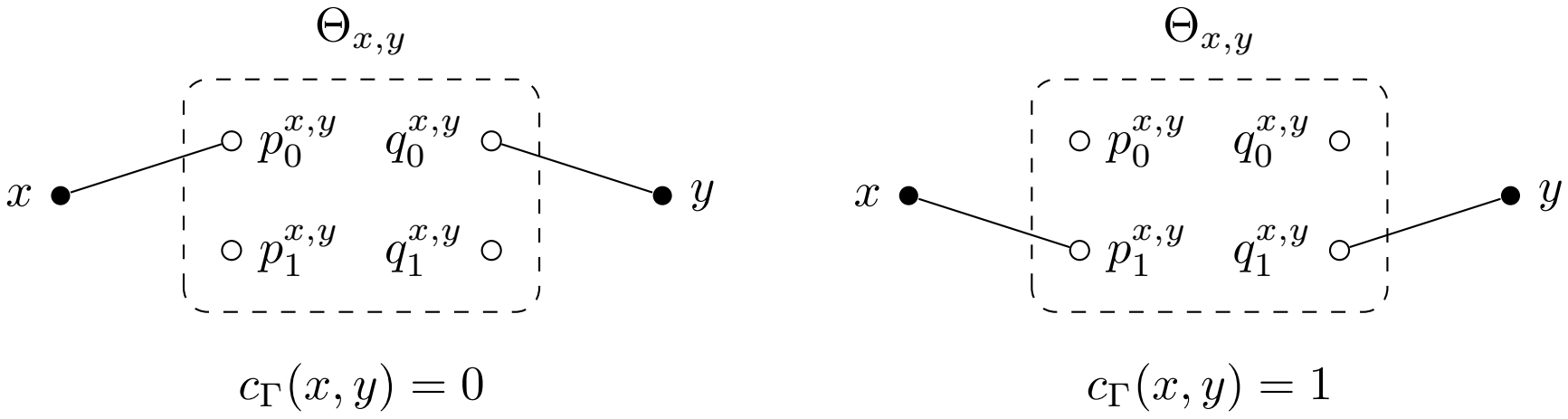

\begin{definition}\label{def:J}
\smallskip\noindent
Let $\Gamma$ be a graph with at least two vertices. For distinct
vertices $x,y$ of $\Gamma$ we put $c_\Gamma(x,y)=0$ if $x$ and $y$ are
adjacent in $\Gamma$, and $c_\Gamma(x,y)=1$ otherwise. This is only a
notation: the number $c_\Gamma(x,y)$ records whether $x$ and $y$ are
adjacent in $\Gamma$, and $c_\Gamma(x,y)=c_\Gamma(y,x)$. The graph
$J(\Gamma)$ is defined as follows.
\begin{enumerate}
\item Every vertex of $\Gamma$ is a vertex of $J(\Gamma)$. We call
these vertices the \emph{original vertices} of $J(\Gamma)$.
\item For every ordered pair $(x,y)$ of distinct vertices of
$\Gamma$, the graph $J(\Gamma)$ contains a copy $\Theta_{x,y}$ of the
graph $\Theta$, with all its vertices and all its edges. The vertices
of these copies are new vertices: the copies are disjoint from each
other and from the set of the original vertices. We write $z^{x,y}$
for the copy in $\Theta_{x,y}$ of a vertex $z$ of $\Theta$; in
particular, $p_0^{x,y}$, $p_1^{x,y}$, $q_0^{x,y}$ and $q_1^{x,y}$ are
the copies in $\Theta_{x,y}$ of the vertices $p_0$, $p_1$, $q_0$ and
$q_1$ of $\Theta$.
\item For every ordered pair $(x,y)$ of distinct vertices of
$\Gamma$, the copy $\Theta_{x,y}$ is attached to the original
vertices $x$ and $y$ by two edges, which depend on the number
$i=c_\Gamma(x,y)$: one of them joins $x$ to $p_i^{x,y}$, and the
other one joins $y$ to $q_i^{x,y}$. Thus $x$ is joined to
$p_0^{x,y}$ and $y$ to $q_0^{x,y}$ if $x$ and $y$ are adjacent in
$\Gamma$, while $x$ is joined to $p_1^{x,y}$ and $y$ to $q_1^{x,y}$
if they are not; see Figure~\ref{fig:attach}.
\end{enumerate}

\smallskip\noindent
The graph $J(\Gamma)$ has no other vertices and no other edges. In
particular, the edges of $\Gamma$ are not edges of $J(\Gamma)$:
whether two vertices $x$ and $y$ are adjacent in $\Gamma$ is recorded
only by the vertices of $\Theta_{x,y}$ and of $\Theta_{y,x}$ to which
$x$ and $y$ are joined.
\end{definition}

Thus the construction of $J(\Gamma)$ is an adaptation of the \v{s}\'{\i}p product of
\cite[Section~3]{KnauerPuig2025} applied to the complete loopless
digraph on the vertices of $\Gamma$, with each arc $(x,y)$ coloured
by $c_\Gamma(x,y)$. In Lemma~\ref{lem:hom-embedding-gadget} we adapt
the proofs of their Lemmas~3.4 and~3.5 to maps between countably
infinite graphs.

\begin{example}\label{ex:JK3}
\smallskip\noindent
Let $\Gamma=K_3$ be the triangle with vertices $0,1,2$. The graph
$J(K_3)$ is drawn schematically in Figure~\ref{fig:JK3}. Its original
vertices are $0$, $1$ and $2$. There are six ordered pairs of
distinct vertices of $K_3$, namely $(0,1)$, $(1,0)$, $(1,2)$,
$(2,1)$, $(0,2)$ and $(2,0)$; accordingly, $J(K_3)$ contains six
pairwise disjoint copies of $\Theta$, namely $\Theta_{0,1}$,
$\Theta_{1,0}$, $\Theta_{1,2}$, $\Theta_{2,1}$, $\Theta_{0,2}$ and
$\Theta_{2,0}$. Any two vertices of $K_3$ are adjacent, so that
$c_{K_3}(x,y)=0$ for each of the six pairs $(x,y)$, and the copy
$\Theta_{x,y}$ is attached by the edge which joins $x$ to
$p_0^{x,y}$ and by the edge which joins $y$ to $q_0^{x,y}$. For
instance, the vertex $0$ is adjacent in $J(K_3)$ to exactly four
vertices, namely $p_0^{0,1}$, $q_0^{1,0}$, $p_0^{0,2}$ and
$q_0^{2,0}$. Since $\Theta$ has $67$ vertices and $69$ edges, the
graph $J(K_3)$ has $3+6\cdot 67=405$ vertices and
$6\cdot 69+12=426$ edges.

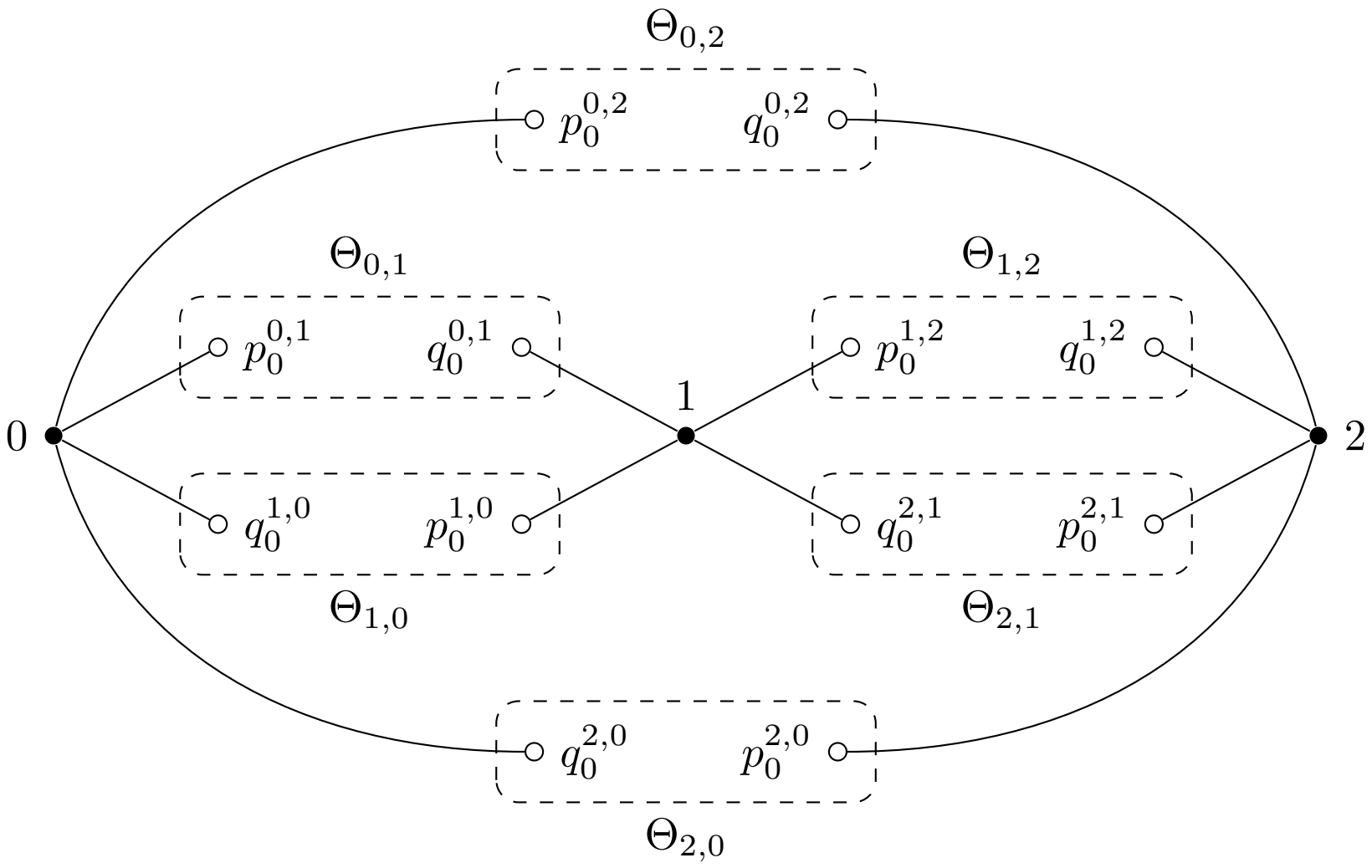
\begin{figure}[ht]
\centering
\begin{tikzpicture}[vertex/.style={circle,fill,inner sep=1.4pt},
  port/.style={circle,draw,fill=white,inner sep=1.4pt}]
\node[vertex,label={left:$0$}] (v0) at (0,0) {};
\node[vertex,label={above:$1$}] (v1) at (5,0) {};
\node[vertex,label={right:$2$}] (v2) at (10,0) {};
\draw[dashed,rounded corners=5pt] (1,0.3) rectangle (4,1.1);
\node[port,label={right:$p_0^{0,1}$}] (p01) at (1.3,0.7) {};
\node[port,label={left:$q_0^{0,1}$}] (q01) at (3.7,0.7) {};
\draw (v0)--(p01);
\draw (v1)--(q01);
\node at (2.5,1.4) {$\Theta_{0,1}$};
\draw[dashed,rounded corners=5pt] (1,-1.1) rectangle (4,-0.3);
\node[port,label={right:$q_0^{1,0}$}] (q10) at (1.3,-0.7) {};
\node[port,label={left:$p_0^{1,0}$}] (p10) at (3.7,-0.7) {};
\draw (v0)--(q10);
\draw (v1)--(p10);
\node at (2.5,-1.4) {$\Theta_{1,0}$};
\draw[dashed,rounded corners=5pt] (6,0.3) rectangle (9,1.1);
\node[port,label={right:$p_0^{1,2}$}] (p12) at (6.3,0.7) {};
\node[port,label={left:$q_0^{1,2}$}] (q12) at (8.7,0.7) {};
\draw (v1)--(p12);
\draw (v2)--(q12);
\node at (7.5,1.4) {$\Theta_{1,2}$};
\draw[dashed,rounded corners=5pt] (6,-1.1) rectangle (9,-0.3);
\node[port,label={right:$q_0^{2,1}$}] (q21) at (6.3,-0.7) {};
\node[port,label={left:$p_0^{2,1}$}] (p21) at (8.7,-0.7) {};
\draw (v1)--(q21);
\draw (v2)--(p21);
\node at (7.5,-1.4) {$\Theta_{2,1}$};
\draw[dashed,rounded corners=5pt] (3.5,2.1) rectangle (6.5,2.9);
\node[port,label={right:$p_0^{0,2}$}] (p02) at (3.8,2.5) {};
\node[port,label={left:$q_0^{0,2}$}] (q02) at (6.2,2.5) {};
\draw (v0) to[out=75,in=180] (p02);
\draw (v2) to[out=105,in=0] (q02);
\node at (5,3.2) {$\Theta_{0,2}$};
\draw[dashed,rounded corners=5pt] (3.5,-2.9) rectangle (6.5,-2.1);
\node[port,label={right:$q_0^{2,0}$}] (q20) at (3.8,-2.5) {};
\node[port,label={left:$p_0^{2,0}$}] (p20) at (6.2,-2.5) {};
\draw (v0) to[out=-75,in=180] (q20);
\draw (v2) to[out=-105,in=0] (p20);
\node at (5,-3.2) {$\Theta_{2,0}$};
\end{tikzpicture}
\caption{The graph $J(K_3)$ of Example~\ref{ex:JK3}, drawn
schematically. The black vertices $0,1,2$ are the original vertices.
Each dashed line encloses one of the six copies $\Theta_{x,y}$ of
$\Theta$; only its vertices $p_0^{x,y}$ and $q_0^{x,y}$ are drawn, as
empty circles, and its edges are not drawn. The twelve edges which
are drawn are those of Definition~\ref{def:J}(3).}
\label{fig:JK3}
\end{figure}

\smallskip\noindent
The vertices $0$, $1$ and $2$ are pairwise nonadjacent in $J(K_3)$,
because the edges of $K_3$ are not edges of $J(K_3)$. Nevertheless
$J(K_3)$ is connected. Indeed, each copy $\Theta_{x,y}$ is connected,
since $\Theta$ is, and it is joined by an edge to $x$ and by an edge
to $y$. Hence every vertex of a copy is joined by a path to an
original vertex, and any two original vertices are joined by a path
through a copy: for instance, we go from $0$ to $1$ by passing from
$0$ to $p_0^{0,1}$, then from $p_0^{0,1}$ to $q_0^{0,1}$ inside the
copy $\Theta_{0,1}$, and then from $q_0^{0,1}$ to $1$.

\smallskip\noindent
Let now $\Gamma$ be the path $P_3$ with the same vertices $0,1,2$ and
with the edges $\{0,1\}$ and $\{1,2\}$. The graph $J(P_3)$ has the
same vertices as $J(K_3)$, and the same six copies of $\Theta$, but
now $c_{P_3}(0,2)=c_{P_3}(2,0)=1$. Hence the copies $\Theta_{0,2}$
and $\Theta_{2,0}$ are attached in the other way: the vertex $0$ is
joined to $p_1^{0,2}$ and to $q_1^{2,0}$, and the vertex $2$ is
joined to $q_1^{0,2}$ and to $p_1^{2,0}$. This is the only difference
between $J(P_3)$ and $J(K_3)$.
\end{example}

We record the properties of $J(\Gamma)$ which are used below; they
follow at once from Definition~\ref{def:J}. The original vertices are
pairwise nonadjacent, and there are no edges between two different
copies of $\Theta$. Each copy $\Theta_{x,y}$ is joined to the rest of
the graph by two edges only: with $i=c_\Gamma(x,y)$, they join
$p_i^{x,y}$ to $x$ and $q_i^{x,y}$ to $y$. Consequently, if $x$ and
$y$ are distinct original vertices and $i=c_\Gamma(x,y)$, then $x$ is
adjacent to exactly one vertex of $\Theta_{x,y}$, namely $p_i^{x,y}$,
and to exactly one vertex of $\Theta_{y,x}$, namely $q_i^{y,x}$. The
graph $J(\Gamma)$ is connected, whether or not $\Gamma$ is: as in
Example~\ref{ex:JK3}, each copy of $\Theta$ is connected and is
joined by an edge to an original vertex, and any two distinct
original vertices $x$ and $y$ are joined by a path which goes from
$x$ to $p_i^{x,y}$, then inside $\Theta_{x,y}$ to $q_i^{x,y}$, and
then to $y$. Hence $J(\Gamma)$ belongs to $\mathsf{Graphs}$. Let now
$\Gamma$ be a graph on $\omega$. The vertex set of $J(\Gamma)$ is
countably infinite and does not depend on $\Gamma$: its elements are
the elements of $\omega$ and the vertices $z^{x,y}$, where $z$ is a
vertex of $\Theta$ and $(x,y)$ is an ordered pair of distinct
elements of $\omega$. We fix once and for all an enumeration of this
set, and by means of it we regard $J(\Gamma)$ as a graph on $\omega$.
The adjacency in $J(\Gamma)$ of two given vertices depends on at most
one edge of $\Gamma$: the edges of the copies of $\Theta$ do not
depend on $\Gamma$, and whether $x$ is joined to $p_i^{x,y}$, or $y$
to $q_i^{x,y}$, depends only on whether $x$ and $y$ are adjacent in
$\Gamma$. Hence $J$ is a continuous map from the space of graphs on
$\omega$ to the space of connected graphs on $\omega$.

\begin{lemma}\label{lem:hom-embedding-gadget}
\smallskip\noindent
Let $\Gamma$ and $\Delta$ be graphs on $\omega$. Every induced
embedding $f:\Gamma\to\Delta$ extends to an induced embedding
$J(f):J(\Gamma)\to J(\Delta)$, which sends $z^{x,y}$ to
$z^{f(x),f(y)}$. Conversely, every map of graphs from $J(\Gamma)$ to
$J(\Delta)$ is of the form $J(f)$ for a unique induced embedding
$f:\Gamma\to\Delta$. Moreover $J(\mathrm{id})=\mathrm{id}$ and
$J(f'f)=J(f')J(f)$.
\end{lemma}
\begin{proof}
\smallskip\noindent
Let $f:\Gamma\to\Delta$ be an induced embedding. Then
$c_\Delta(f(x),f(y))=c_\Gamma(x,y)$ for all $x\neq y$. Hence the map
$J(f)$ of the statement sends the copies of $\Theta$ injectively to
copies of $\Theta$, isomorphically on each of them, and it preserves
and reflects the edges between the original vertices and the copies.
Thus $J(f)$ is an induced embedding, and the last assertion of the
lemma is clear from the definition.

\smallskip\noindent
Conversely, let $h:J(\Gamma)\to J(\Delta)$ be a map of graphs. We
first show that $h$ maps every copy of $\Theta$ in $J(\Gamma)$ onto a
copy of $\Theta$ in $J(\Delta)$, as the identity of $\Theta$.
Consider a cycle of $J(\Delta)$ which passes through an original
vertex. Each copy of $\Theta$ is joined to the rest of the graph by
two edges only, at a vertex $p_i$ and at a vertex $q_i$, so that
between two consecutive original vertices the cycle crosses a copy of
$\Theta$ from one of these two vertices to the other; by
Lemma~\ref{lem:finite-gadget-rigidity} this takes at least $1+21+1$
edges, and it happens at least twice. Hence the cycles of
$J(\Delta)$ of length at most $25$ are the cycles of length $25$
inside the copies of $\Theta$. Now $h$ maps a cycle of length $25$ of
$J(\Gamma)$ to a closed path of length $25$ of $J(\Delta)$. A closed
path of odd length contains a cycle of odd length, and here this
cycle must have length $25$; hence the image is a cycle of length
$25$, contained in a copy of $\Theta$. Since every vertex of a copy
$\Theta_{x,y}$ lies on such a cycle, $h$ maps $\Theta_{x,y}$ into the
union of the copies of $\Theta$ in $J(\Delta)$; since
$\Theta_{x,y}$ is connected and there are no edges between different
copies, it is mapped into a single copy. By
Lemma~\ref{lem:finite-gadget-rigidity}, the resulting map from
$\Theta$ to $\Theta$ is the identity.

\smallskip\noindent
Next, $h$ maps original vertices to original vertices. Indeed, let
$x$ be an original vertex of $J(\Gamma)$ and choose another original
vertex $y$. Then $x$ is adjacent to a vertex $p_i^{x,y}$ and to a
vertex $q_{i'}^{y,x}$, whose images are, by what we have proved, a
vertex of the form $p_i$ and a vertex of the form $q_{i'}$ in copies
of $\Theta$. If $h(x)$ were a vertex of a copy of $\Theta$, these two
images would lie in the same copy and would be at distance at most
$2$ in it, contradicting Lemma~\ref{lem:finite-gadget-rigidity}. Let
$f$ be the restriction of $h$ to the original vertices. Let $x\neq y$
be original vertices of $J(\Gamma)$, let $i=c_\Gamma(x,y)$, and let
$\Theta_{x',y'}$ be the copy onto which $h$ maps $\Theta_{x,y}$. The
vertex $p_i^{x',y'}$ is adjacent to the original vertex $f(x)$, and
$q_i^{x',y'}$ to $f(y)$. By the definition of $J(\Delta)$, this
means that $c_\Delta(x',y')=i$, that $x'=f(x)$ and that $y'=f(y)$. In
particular $f(x)\neq f(y)$ and $c_\Delta(f(x),f(y))=c_\Gamma(x,y)$.
Hence $f$ is an induced embedding of $\Gamma$ into $\Delta$, and
$h=J(f)$. The uniqueness of $f$ is clear.
\end{proof}

We now prove Theorem~\ref{intro:dst-nontrivial}.

\begin{proof}[Proof of Theorem~\ref{intro:dst-nontrivial}]
\smallskip\noindent
We use the continuous map $\Gamma\mapsto J(\Gamma)$ of
Definition~\ref{def:J}; it associates with every graph $\Gamma$ on
$\omega$ a connected graph $J(\Gamma)$ on $\omega$. We need three
properties of this map, which follow from
Lemma~\ref{lem:hom-embedding-gadget}. Let $S,T\in\mathbb T$. First,
the maps of graphs from $J(S)$ to $J(T)$ are the maps $J(f)$, where
$f$ is an induced embedding of $S$ into $T$, and all of them are
induced embeddings; in particular, there is a map of graphs from
$J(S)$ to $J(T)$ if and only if $S\sqsubseteq T$. Second, if
$J(S)\cong J(T)$, then $S=T$. Indeed, by the lemma an isomorphism
from $J(S)$ to $J(T)$ and its inverse are of the form $J(f)$ and
$J(f')$ for induced embeddings $f:S\to T$ and $f':T\to S$. Since
$J(f'f)=J(f')J(f)$ is the identity of $J(S)$, that is,
$J(\mathrm{id})$, the uniqueness assertion of the lemma gives
$f'f=\mathrm{id}$, and similarly $ff'=\mathrm{id}$. Hence
$S\cong T$, and therefore $S=T$, because distinct trees in
$\mathbb T$ are not isomorphic. Third, the only automorphism of
$J(T)$ is the identity: by the same argument, applied to $S=T$, an
automorphism of $J(T)$ is of the form $J(f)$ for an automorphism $f$
of $T$, and $f$ is the identity because $T$ is rigid. Hence the map
$T\mapsto\operatorname{Aut}(J(T))$ from $\mathbb T$ to
$\mathcal F(S_\infty)$ is constant, and in particular it is Effros
Borel.

\smallskip\noindent
For $T\in\mathbb T$ put $M_T=F(J(T))$, and let $\mathbb K$ be the
class of all groups on $\omega$ isomorphic to some $M_T$. We first
apply Fact~\ref{dst:criterion} to embeddability on the space of all
groups on $\omega$ to show that $\mathbb K$ is Borel. This gives us a
standard Borel space on which to apply the fact to the relation of
the theorem, the existence of a nontrivial homomorphism.

\smallskip\noindent
For the first application, embeddability is an analytic quasi-order
containing isomorphism, since being an injective homomorphism is a
Borel condition on a function in $\omega^\omega$. The map
$T\mapsto M_T$ is Borel by the continuity of $J$ and
Lemma~\ref{lem:borel-group-code}(1). We verify the hypotheses of
Fact~\ref{dst:criterion}. For (\ref{dst:criterion-reduction}), let
$S,T\in\mathbb T$. By Theorem~\ref{intro:almost}, every nontrivial
homomorphism $M_S\to M_T$ is of the form $\operatorname{ad}_gF(h)$
for a map of graphs $h:J(S)\to J(T)$. By the first property of $J$
above, $h=J(f)$ for an induced embedding $f:S\to T$, and $h$ is
itself an induced embedding. Hence $\operatorname{ad}_gF(h)$ is
injective by the same theorem. Conversely, each induced embedding
$f:S\to T$ gives an injective homomorphism $F(J(f)):M_S\to M_T$.
Since $M_S$ is infinite by Lemma~\ref{add:no-finite-image}, such a
homomorphism is nontrivial. Thus every nontrivial homomorphism
$M_S\to M_T$ is injective, and we have
\begin{equation}\label{dst:nontrivial-reduction}
 S\sqsubseteq T\quad\Longleftrightarrow\quad
 \text{there is a nontrivial homomorphism } M_S\to M_T .
\end{equation}
The right-hand side is equivalent to the existence of an embedding
$M_S\to M_T$, as required for (\ref{dst:criterion-reduction}).
For (\ref{dst:criterion-iso}), if $M_S\cong M_T$, then
$J(S)\cong J(T)$ by Theorem~\ref{intro:almost}, so $S=T$ by the
second property of $J$. Finally, (\ref{dst:criterion-aut}) follows
from Lemma~\ref{lem:borel-group-code}(2) and the third property of
$J$. Conclusion~(\ref{dst:criterion-borel}) of
Fact~\ref{dst:criterion} now gives that $\mathbb K$ is Borel.

\smallskip\noindent
For the second application, take $\mathbb X=\mathbb K$ and let
$G\,Q\,H$ mean that there is a nontrivial homomorphism $G\to H$.
Every member of $\mathbb K$ is isomorphic to some $M_T$, so the
calculation above shows that on $\mathbb K$ a homomorphism is
nontrivial if and only if it is injective. Hence $Q$ coincides with
embeddability on $\mathbb K$ and is an analytic quasi-order
containing isomorphism. The same Borel map $T\mapsto M_T$ now takes
values in $\mathbb K$. By~\eqref{dst:nontrivial-reduction} it
satisfies hypothesis~(\ref{dst:criterion-reduction}) for $Q$.
Hypotheses~(\ref{dst:criterion-iso}) and~(\ref{dst:criterion-aut})
concern only the groups $M_T$ and their automorphisms, so the
verification above applies. Conclusion~(\ref{dst:criterion-universal})
of Fact~\ref{dst:criterion} gives the invariant universality of $Q$
on $\mathbb K$.

\smallskip\noindent
It remains to check the asserted properties of the groups in
$\mathbb K$. Each $M_T$ is countably infinite, perfect and centreless
by Lemma~\ref{add:no-finite-image} and the countability of $J(T)$.
By Theorem~\ref{intro:almost}, every automorphism of $M_T$ has the form
$\operatorname{ad}_gF(\alpha)$ for an automorphism $\alpha$ of $J(T)$.
By the third property of $J$, $\alpha$ is the identity. Thus every
automorphism of $M_T$ is inner, and $M_T$ is complete.
\end{proof}


\begin{thebibliography}{99}
\bibitem{ArtinMazur1969}
M. Artin and B. Mazur. \emph{Etale Homotopy}. Lecture Notes in
Mathematics 100, Springer, 1969.

\bibitem{Bergman2011}
G. M. Bergman. Some empty inverse limits. Author manuscript, 2011,
\url{https://math.berkeley.edu/~gbergman/papers/unpub/emptylim.pdf}.

\bibitem{Borceux1994}
F. Borceux. \emph{Handbook of Categorical Algebra 1. Basic Category
Theory}. Encyclopedia of Mathematics and its Applications 50,
Cambridge University Press, 1994.

\bibitem{CalderoniMottoRos2018}
F. Calderoni and L. Motto Ros. Universality of group embeddability.
\emph{Proc. Amer. Math. Soc.} \textbf{146} (2018), 1765--1780.

\bibitem{Cam05}
R. Camerlo. Universal analytic preorders arising from surjective
functions. \emph{Fund. Math.} \textbf{187} (2005), 193--212.

\bibitem{CamerloMarconeMottoRos2013}
R. Camerlo, A. Marcone and L. Motto Ros. Invariantly universal analytic
quasi-orders. \emph{Trans. Amer. Math. Soc.} \textbf{365} (2013), 1901--1931.

\bibitem{MR771819}
D. J. Collins and J. Perraud. Cohomology and finite subgroups of small
cancellation quotients of free products. \emph{Math. Proc. Cambridge
Philos. Soc.} \textbf{97} (1985), 243--259.

\bibitem{DaiDengShiWuYang2026}
X. Dai, W. Deng, Y. Shi, T. Wu and Y. Yang. Topological isomorphism of
procountable groups is universal analytic. Preprint, 2026,
arXiv:2609.20890.

\bibitem{DydakRuiz1999}
J. Dydak and F. R. Ruiz del Portal.
Bimorphisms in pro-homotopy and proper homotopy.
\emph{Fund. Math.} \textbf{160} (1999), 269--286.

\bibitem{DydakRuiz2007}
J. Dydak and F. R. Ruiz del Portal.
Monomorphisms and epimorphisms in pro-categories.
\emph{Topology Appl.} \textbf{154} (2007), 2204--2222.

\bibitem{Fawcett1977}
B. Fawcett. A canonical factorization for graph homomorphisms.
\emph{Canad. J. Math.} \textbf{29} (1977), 738--743.

\bibitem{Gao2009}
S. Gao. \emph{Invariant Descriptive Set Theory}. Pure and Applied
Mathematics 293, CRC Press, 2009.

\bibitem{GaoHeNiesPaolini2026}
S. Gao, J. He, A. Nies and G. Paolini.
Classification of Polish ultrametric spaces and non-Archimedean Polish groups. Preprint, 2026, arXiv:2512.12256.

\bibitem{GaoLiNiesPaolini2026}
S. Gao, F. Li, A. Nies and G. Paolini. The epimorphism relation among
countable groups is a complete analytic quasi-order.
\emph{Bull. Lond. Math. Soc.} \textbf{58} (2026), e70375.

\bibitem{GobelPrz2014}
R. G\"obel and A. J. Prze\'zdziecki.
An axiomatic construction of an almost full embedding of the
category of graphs into the category of $R$-objects.
\emph{J. Pure Appl. Algebra} \textbf{218} (2014), 208--217.

\bibitem{Grothendieck1960}
A. Grothendieck. Technique de descente et th\'eor\`emes d'existence en
g\'eom\'etrie alg\'ebrique II. \emph{S\'eminaire Bourbaki}, 12e
ann\'ee (1959--60), expos\'e 195.

\bibitem{HigmanStone1954}
G. Higman and A. H. Stone. On inverse systems with trivial limits.
\emph{J. London Math. Soc.} \textbf{29} (1954), 233--236.

\bibitem{Isaksen2002}
D. C. Isaksen. Calculating limits and colimits in pro-categories.
\emph{Fund. Math.} \textbf{175} (2002), 175--194.

\bibitem{Kechris1995}
A. S. Kechris. \emph{Classical Descriptive Set Theory}. Graduate Texts
in Mathematics 156, Springer, 1995.

\bibitem{KnauerPuig2025}
K. Knauer and G. Puig i Surroca. On endomorphism universality of sparse
graph classes. \emph{J. Graph Theory} \textbf{110} (2025), 223--244.

\bibitem{LR}
A. Louveau and C. Rosendal. Complete analytic equivalence relations.
\emph{Trans. Amer. Math. Soc.} \textbf{357} (2005), 4839--4866.

\bibitem{MR1812024}
R. C. Lyndon and P. E. Schupp. \emph{Combinatorial Group Theory}.
Classics in Mathematics, Springer, 2001; reprint of the 1977 edition.

\bibitem{MacLane1998}
S. Mac Lane. \emph{Categories for the Working Mathematician}. 2nd ed.,
Graduate Texts in Mathematics 5, Springer, 1998.

\bibitem{MardesicSegal1982}
S. Marde\v{s}i\'c and J. Segal. \emph{Shape Theory: The Inverse System
Approach}. North-Holland Mathematical Library 26, North-Holland, 1982.

\bibitem{MR1888425}
J. P. McCammond and D. T. Wise. Fans and ladders in small cancellation
theory. \emph{Proc. London Math. Soc.} (3) \textbf{84} (2002), 599--644.

\bibitem{McRaePlessasRafferty2012}
G. McRae, D. Plessas and L. Rafferty. On the concrete categories of
graphs. Preprint, 2012, arXiv:1211.6715.

\bibitem{MegrelishviliShlossberg2013}
M. Megrelishvili and M. Shlossberg.
Free non-archimedean topological groups.
\emph{Comment. Math. Univ. Carolin.} \textbf{54} (2013), 273--312.

\bibitem{Prz2010}
A. J. Prze\'zdziecki. An ``almost'' full embedding of the category of
graphs into the category of groups. \emph{Adv. Math.} \textbf{225}
(2010), 1893--1913.

\bibitem{Prz2014}
A. J. Prze\'zdziecki. An almost full embedding of the category of graphs
into the category of abelian groups. \emph{Adv. Math.} \textbf{257}
(2014), 527--545.

\end{thebibliography}
\end{document}